\documentclass[11pt,a4paper]{article}

\usepackage[T1]{fontenc}
\usepackage[utf8]{inputenc}
\usepackage{lmodern}
\usepackage[margin=1in]{geometry}
\usepackage{amsmath,amssymb,amsthm,mathtools}
\usepackage{booktabs,array}
\usepackage{graphicx}
\usepackage{enumitem}
\usepackage{xcolor}
\IfFileExists{algorithm.sty}{\usepackage{algorithm}}{%
  \usepackage{float}
  \floatstyle{ruled}\newfloat{algorithm}{htbp}{loa}\floatname{algorithm}{Algorithm}
}
\usepackage[round,authoryear]{natbib}
\usepackage[hidelinks]{hyperref}
\usepackage{microtype}

\newif\ifdraftnotes
\draftnotestrue  

\newcommand{\E}{\mathbb{E}}
\newcommand{\EX}{\mathbb{E}_X}
\newcommand{\EYX}{\mathbb{E}_{Y\mid X,z}}
\newcommand{\Var}{\mathrm{Var}}
\newcommand{\R}{\mathbb{R}}
\newcommand{\cZ}{\mathcal{Z}}
\newcommand{\Hs}{H^\star}
\newcommand{\hs}{h^\star}
\newcommand{\fs}{f^\star}
\newcommand{\zs}{z^\star}
\newcommand{\ths}{\theta^*}
\newcommand{\Dth}{\nabla \theta^*}

\newcommand{\zS}{z_S}
\newcommand{\zB}{z_B}
\newcommand{\thh}{\hat\theta}
\newcommand{\fh}{\hat f}
\newcommand{\Ph}{\hat\Phi}
\newcommand{\se}{\widehat{\mathrm{se}}}
\newcommand{\tr}{\mathrm{tr}}
\newcommand{\T}{\top}
\DeclareMathOperator*{\argmax}{arg\,max}
\DeclareMathOperator*{\argmin}{arg\,min}
\newcommand{\norm}[1]{\lVert #1\rVert}
\newcommand{\abs}[1]{\lvert #1\rvert}
\newcommand{\PP}{\mathbb{P}}       
\newcommand{\cB}{\mathcal{B}}      
\newcommand{\cC}{\mathcal{C}}      
\newcommand{\cP}{\mathcal{P}}      
\newcommand{\cE}{\mathcal{E}}      
\newcommand{\cG}{\mathcal{G}}      
\newcommand{\sI}{\mathsf{I}}       
\newcommand{\st}{\mathrm{s}}       
\newcommand{\Ih}{I_h}        
\newcommand{\Ihat}{\hat I}       
\newcommand{\Shat}{\hat\Sigma}     
\newcommand{\sth}{\hat\sigma_\theta}   
\newcommand{\tht}{\tilde\theta}      
\newcommand{\rhoh}{\hat\rho}       
\newcommand{\kLa}{\kappa_{L1}}     
\newcommand{\kLb}{\kappa_{L2}}     
\newcommand{\kug}{\kappa_{ug\theta}}   
\newcommand{\kLth}{\kappa_{L\theta}}   
\newcommand{\kLD}{\kappa_{LD\theta}}   
\newcommand{\kLphi}{\kappa_{L\phi}}    
\newcommand{\kfcd}{\kappa_{\mathrm{fcd}}}  
\newcommand{\kLH}{\kappa_{LH}}     
\newcommand{\keth}{\kappa_{e\theta}}   
\newcommand{\kep}{\kappa_{ep}}     
\newcommand{\keJ}{\kappa_{eJ}}     
\newcommand{\ketil}{\kappa_{e\tilde\theta}}  
\newcommand{\kef}{\kappa_{ef}}     
\newcommand{\keg}{\kappa_{eg}}     
\newcommand{\kePhi}{\kappa_{e\Phi}}    
\newcommand{\ksuc}{\kappa_{\mathrm{suc}}}  
\newcommand{\ksi}{\kappa_{si}}     
\newcommand{\klD}{\kappa_{l\Delta}}    

\newtheorem{proposition}{Proposition}
\newtheorem{lemma}{Lemma}
\newtheorem{theorem}{Theorem}
\newtheorem{corollary}{Corollary}
\theoremstyle{definition}
\newtheorem{definition}{Definition}
\newenvironment{idea}{\begin{proof}[Idea of the proof]}{\end{proof}}

\newcommand{\figorbox}[2][\linewidth]{%
  \IfFileExists{#2}{\includegraphics[width=#1]{#2}}%
  {\fbox{\parbox{0.9\linewidth}{\centering\vspace{2em}Figure file \texttt{\detokenize{#2}} not found\vspace{2em}}}}}

\setlist{itemsep=2pt,topsep=4pt}

\title{Decision-Dependent Calibration of Digital Twins:\\
A Bilevel Formulation and a Trust-Region Method}

\author{Sara Shashaani\thanks{Edward P.\ Fitts Department of
Industrial and Systems Engineering, North Carolina State University, Raleigh, NC, USA.
Email: sshasha2@ncsu.edu}
\and
Yunsoo Ha\thanks{Corresponding author. Department of Civil \&  Environmental Engineering, Cornell University, Ithaca, NY, USA. Email: yh2429@cornell.edu}
}
\date{}

\begin{document}
\maketitle

\begin{abstract}
A digital twin is calibrated on data that the real system has produced under decisions that the digital twin itself recommended. We ask whether it matters at which decision a digital twin is calibrated, and whether the optimizer should anticipate that a new decision changes the calibrated digital twin. We write the problem as a stochastic bilevel program in which calibration is the lower level. The lower level can be sampled only at decisions implemented on the real system. For a correctly specified digital twin, the usual calibrate-then-optimize loop works well. For a misspecified one, the loop can settle at an inferior decision, whereas the bilevel solution is the best decision when the digital twin is \emph{mean-consistent}, i.e.,  when  calibration at a decision reproduces the mean output at that decision. We propose a trust-region method with adaptive sampling whose subproblem model is the digital twin with a locally interpolated calibrated parameter, and prove almost-sure convergence to a first-order stationary point under accuracy conditions on the calibration estimates and the digital twin objective. In a numerical experiment for a smoothed newsvendor digital twin with misspecification, we show the usual loop loses 18\% of the attainable profit; the proposed method is within about 3\% of optimal profit after 1,000 real observations.
\end{abstract}


\section{Introduction}\label{sec:intro}

A digital twin is a simulation model of one specific system that is kept in step with that system through data and is used to choose its decisions \citep{nasem2024digitaltwins,kapteyn2021probabilistic}. Keeping it in step is called calibration: the unknown parameters of the model are fitted to the inputs and outputs that the system records. Choosing an optimal decision is done on the calibrated model. In an operational setting, calibration and decision-making both are simulation optimization procedures and run in a loop. The digital twin is calibrated on recent data, it recommends a decision, the system operates under that decision and produces new data, and the digital twin is calibrated again.

This loop has a feature that calibration methods do not usually model. The data on which the digital twin is calibrated were produced under decisions that the digital twin itself recommended. If the digital twin described the system correctly, this would not matter, because the same parameter would fit best at every decision. A digital twin is rarely correct. It leaves mechanisms out, and the parameter that best makes up for what is left out can depend on where the system is operated. The calibrated digital twin is then a function of the decision, and two questions arise: (1) Does it matter at which decision a digital twin is calibrated? And (2) should the optimizer anticipate that a new decision will change the calibrated digital twin?

A newsvendor example shows that both answers can be yes. Take a digital twin of an inventory system that has the right sales mechanism and two unknown prices, but omits a penalty that the real system pays for unmet demand. Calibrated on data from a small order, where demand often goes unmet, the digital twin absorbs the penalty into distorted prices. Calibrated on data from a large order, it recovers the true prices. The usual loop, which calibrates and then optimizes with the parameter frozen, settles at an order where the digital twin fits its own data and recommends no change. In our example this order loses 18.3\% of the best attainable expected profit. Importantly, this  is not due to an estimation error, and more data at the same order do not remove it.

We write the coupling between calibration and decision-making as a stochastic bilevel program. The lower level is calibration at a given decision, and we call its solution as a function of the decision the \emph{response map}. The upper level maximizes the objective of the digital twin evaluated along the response map. This separates three decisions that are easily confused: the \emph{oracle} decision, which maximizes the true objective; the \emph{decision-optimal} point, which solves the bilevel problem; and a \emph{decision-stable} point, which is the usual sequential loop. A preliminary version of this framework was presented at the 2026 I-SIM Workshop on Simulation at the Age of Digital Twins and AI. In the current work, we highlight a crucial distinction: what sets the problem apart from the bilevel problems in the literature is access. The digital twin can be simulated at any decision at low cost. The calibration loss is an expectation over real outputs, and real outputs exist only at decisions that have been implemented. Each new decision at which the lower level is sampled is a period of real operation and takes the cost of implementation.

The contributions of the paper are the following.
\begin{itemize}
  \item We state decision-dependent calibration as a bilevel problem, define the three reference decisions, and set out what a digital twin can and cannot evaluate (Section~\ref{sec:setting}).
  \item For a correct digital twin the sequential and bilevel calibration give the same solution  (Proposition~\ref{prop:collapse}). For a misspecified digital twin, the bilevel objective equals the true objective if the calibration is \emph{mean-consistent}---if the digital twin calibrated at a decision reproduces the mean output at that decision (which occurs in calibration via least squares with a model that can shift its output by a constant or in root-finding on the mean discrepancy)---
  (Proposition~\ref{prop:consistency}). 
  Without mean consistency the bilevel solution has no such guarantee (Section~\ref{sec:structure}).
  \item We propose a stochastic trust-region method in the ASTRO-DF family \citep{shashaani2018astrodf,ha2025complexity} whose model is the digital twin with the calibrated parameter interpolated across a few implemented decisions (we test this against ignoring the digital-twin and using an interpolation-only model). Sample sizes are set adaptively from the standard error of the calibration estimate, and counted in \emph{real} observations (Section~\ref{sec:algorithm}).
  \item We show the iterates of the proposed algorithm converge almost surely to a first-order stationary point of the bilevel objective, and of the true objective if we have (i) mean consistency and (ii) eventually accurate calibration estimates and the pooled digital twin objective. Under the sampling rule of the algorithm, we prove both parts of~(ii) for the smoothed newsvendor, and the part on calibration estimates for every digital twin that is linear in the parameter. We also show that the digital twin acts as a control variate: 
  the variance of the function estimate is that of the sample mean of the outputs, reduced by the share of the output variance that the calibrated digital twin explains (Section~\ref{sec:convergence}).
  \item We conduct numerical experiments with the newsvendor problem and show that with a correct newsvendor digital twin, a sequential method and a method that learns the response map perform nearly the same. With the misspecified digital twin, the sequential loop loses about 20\% of the attainable profit while the proposed trust-region method has a mean optimality gap of 3.2\% after 1,000 real observations and 0.7\% after 50,000. To test how the digital twin contributes here, we show that, averaged over all epochs of operation, a twin-free trust-region method under the same rules  loses 14.5\% and 15.8\% against 2.5\% and 3.4\% when using the digital twin within the trust-region algorithm 
  (Section~\ref{sec:experiments}). The gain has a price: with a small budget, exploration cost about five percentage points of profit, and it paid off only when the misspecification was large enough.
\end{itemize}

Section~\ref{sec:related} places the work among calibration, bilevel optimization, integrated estimation and optimization, learning from decision-dependent data, and stochastic trust-region methods. Section~\ref{sec:discussion} discusses the design of the implemented decisions, extensions and limitations, and Section~\ref{sec:conclusion} concludes. Proofs are provided in the appendices.

\section{Related work}\label{sec:related} In this section we review the existing body of knowledge and in each category we point out new challenges introduced when using these methodologies for digital twins.

\paragraph{Calibration of simulation models and digital twins.} Static calibration fits one parameter to all available data, in the Bayesian tradition of \citet{kennedy2001bayesian} or as frequentist calibration \citep{tuo2015efficient,wong2017frequentist}. For streaming data, persistent methods recalibrate on a recent window \citep{hernandez2021dynamic,sun2025calibration}, predictive methods calibrate against a forecast of the next epoch \citep{dai2018another,sisson2026probabilistic}, filtering methods update a posterior recursively \citep{yang2021identification,menner2023automated,ward2021continuous}, and first-order methods take stochastic gradient steps on the discrepancy \citep{liu2022parameter,lanconelli2024maximum}. Metamodel-based calibration replaces the simulator by an emulator and designs runs sequentially \citep{ranjan2008sequential,ankenman2010stochastic,surer2024sequential}. Recent work calibrates stochastic simulators by root-finding on the mean discrepancy \citep{jeon2025dynamic} and decides which part of a stream to calibrate on \citep{surer2025camp}. In all of these the decision is absent or fixed. To the best of our knowledge, frameworks that place calibration and decision in one loop \citep{kapteyn2021probabilistic,nasem2024digitaltwins} do not say how the two computations should be coupled.

\paragraph{Bilevel optimization.} The stochastic theory for a nonconvex upper level and a strongly convex lower level starts with \citet{ghadimi2018approximation}, who use implicit differentiation. \citet{ji2021bilevel} sharpens the complexity and proves that bilevel problems are harder than min--max problems with the same conditioning. Value-function and penalty methods avoid second derivatives \citep{kwon2023fully}, and \citet{aghasi2025fully} give a fully zeroth-order method based on Gaussian smoothing. \citet{conn2012bilevel} study bilevel derivative-free optimization with trust regions for deterministic problems. The common feature of all of these studies is that they sample the lower-level objective wherever the algorithm asks. For a digital twin, each new upper-level point at which the calibration loss is sampled is a period of real operation and decision implementation.

\paragraph{Integrated estimation and optimization.} Decision-focused learning trains a predictor for the quality of the decisions it induces \citep{elmachtoub2022smart,sadana2025survey}. \citet{qi2023integrated} estimate a conditional distribution with a training objective aligned to the downstream problem and prove consistency and generalization bounds. Their experiments, and the analysis of \citet{elmachtoub2023estimate}, draw the same line as our Propositions~\ref{prop:collapse} and~\ref{prop:consistency}: when the model class is well-specified, estimate-then-optimize is as good or better, and when it is misspecified, the integrated approach wins. Two differences matter here. First, in that literature the cost function is known and only an exogenous quantity is uncertain, so the cost of a decision that was never taken can be computed from past data whereas in a digital twin the unknown sits inside the cost function. Second, the predictor is commonly a flexible statistical model that can be retrained against decision loss, while a digital twin is a mechanistic simulator in which only changing the parameter has little to no cost.

\paragraph{Decision-dependent data.} Performative prediction \citep{perdomo2020performative} studies learning when the deployed model changes the data distribution and separates stable points, i.e., the fixed points of retraining, from optimal points. Our decision-stable and decision-optimal points are the counterparts for a digital twin. In revenue management, \citet{cooper2006models} show that a misspecified model re-estimated on data generated by its own controls can induce  bias and drive decisions away from the optimum.

\vspace{1em}

Next, we review existing work related to decision-making in a newsvendor problem which is the example we use to investigate the benefits of decision-dependent calibration.

\paragraph{Censored demand.} In settings where the unmet demand is lost (not recorded), the order amount decides what is observed. This is an important example where, beyond optimizing the objective function, the choice of decision also helps to learn more about the unknowns in the objective function. \citet{huh2009nonparametric} give nonparametric ordering policies that use sales data only for calibration of a newsvendor model. \citet{besbes2013implications} compare what can be achieved with and without censoring and show that the role of exploration differs between continuous and discrete demand. \citet{besbes2022exploration} ask how much is lost by ignoring the effect of the order on what is learned. \citet{lugosi2024hardness} drop the assumptions of independence and stationarity, and \citet{chen2025learning} detect changes in demand and restart. Closest to our setting, \citet{xia2026constrained} optimize a simulation model whose input model is estimated online from sales that the decision censors, with regime switching. They add a chance constraint on the decision, $\PP(X\le z)\ge\epsilon$ in their notation with $X$ the demand, which requires that demand stays below the order $z$ with at least a set probability, so that enough sales stay uncensored. In all of these the demand model is nonparametric or of the correct family. The order then changes how much the data say about a fixed target. This is decision-dependent \emph{observability}, and it is a question of input modeling, not model discrepancy. In a misspecified demand distribution family $\PP_X$ (in this paper's scope), the order changes the target itself. For example, an exponential demand model with rate $\theta$, calibrated by likelihood on the sales $\min(X,z)$, converges to the rate $\PP_X(z)/\E[\min(X,z)]$, which moves with $z$ when the true demand is not exponential. This is a decision-dependent \emph{calibration target}, and it is the subject of this paper. We separate decision-dependent identifiability and misspecification. A constraint that keeps the data informative addresses the first. It does not address the second, because the target still moves with the order inside the feasible set. 


\vspace{1em}

Lastly, we review an optimization framework whose goal is maximum sample-efficiency, which is particularly suitable in the digital twin setting as samples there are observations following real implemented decisions.

\paragraph{Stochastic trust-region methods.} ASTRO-DF \citep{shashaani2018astrodf} is a derivative-free trust-region method that chooses the sample size at each visited point adaptively, by balancing the standard error of the estimate against a power of the trust-region radius, and converges almost surely to a first-order stationary point. \citet{ha2024iteration} prove an almost-sure iteration complexity of $O(\epsilon^{-2})$, and \citet{ha2025complexity,amici2026stratified} study how common random numbers and stratified sampling change the sample complexity of this family. STORM \citep{chen2018stochastic,blanchet2019convergence} analyzes trust regions with probabilistically accurate models. \citet{dzahini2026sample,shashaani2026partII} combine adaptive sampling with models in random subspaces, which is relevant for high-dimensional decisions. Our proposed algorithm is in this family. But the main difference is that  the model (forming the trust-region subproblem) is a simulator with an interpolated calibrated parameter; unlike the typical settings, here the standard error of the calibrated parameter drives the sample size, and crucially common random numbers and stratified sampling are not available on the real observations. 

\section{Setting and notation}\label{sec:setting}
We consider a system operated over epochs $t=1,2,\dots$. An epoch is one operating period, such as a day. In each epoch the system runs under one decision $z$, receives an input $X$, and returns an output $Y$, which is also the performance measure (profit, power, cost). Unless stated otherwise an epoch yields one input--output pair. The digital twin has the same inputs and decision and an unknown parameter $\theta$.

\subsection{Real system and digital twin}\label{sec:notation}
Throughout the paper, we use capital letters for single realizations, 
and $f$ is the mean over inputs, which is the objective (Table~\ref{tab:notation}).

\begin{table}[ht]
\centering
\caption{Notation for the real system and the digital twin.}\label{tab:notation}
\begin{tabular}{@{}lll@{}}
\toprule
Level & Real system & Digital twin\\
\midrule
One realization & $Y=\Hs(x,z,\varepsilon)$ & $H(x,z,\theta,\xi)$\\
Mean given the input $x$ & $\hs(x,z)=\E_\varepsilon[\Hs(x,z,\varepsilon)]$ &
 $h(x,z,\theta)=\E_\xi[H(x,z,\theta,\xi)]$\\
Mean over $X$: the objective & $\fs(z)=\EX[\hs(X,z)]$ & $f(z,\theta)=\EX[h(X,z,\theta)]$\\
\bottomrule
\end{tabular}
\end{table}

We assume the decision $z$ lies in a compact set $\cZ\subset\R^d$, the parameter $\theta$ in $\Theta\subset\R^p$, and for simplicity $x\in\R,y\in\R$ (input and output are univariate).  Three conventions hold throughout. First, the input is exogenous: the law of $X$ may change over time, but it does not depend on $z$; for example, demand does not depend on how much we order (customers are memoryless). Second, the output depends on the decision, and for this reason we write every expectation over data as $\EX\big[\EYX[\,\cdot\,]\big]$, where the outer expectation never involves $z$ and the inner one, which averages over $\varepsilon$, does. This split of the law of the data into the law of the input and the conditional law of the output given the input follows \citet{jeon2025dynamic}. 
Third, $\varepsilon$ is the real randomness that $X$ does not explain, such as lost stock or a customer changing their mind. It averages out in $\hs$, and with squared loss all results depend on the real system through $\hs$ only.

The digital twin mean function $h$ can be evaluated exactly for a deterministic twin or by enough replications for a stochastic one. Calibrating a stochastic twin on single replications adds a variance term that depends on $\theta$; nested simulation or root-finding on the mean discrepancy removes it \citep{jeon2026root} but in this paper we assume the main source of stochasticity in the digital twin, as in the newsvendor model, is $X$ and hence we have access to  $h(\cdot,z,\theta)$.

\paragraph{Notation.} Deterministic quantities are in lower case and random quantities in upper case. In particular, the decisions, sample sizes and models generated by the algorithm of Section~\ref{sec:algorithm} are random and are written $Z_k^j$, $N_k^j$, $M_k$ and $G_k$. Estimates of expected quantities carry a hat. The index $t$ counts epochs (which produce samples for estimation), $k$ counts iterations of the algorithm, and $j$ counts the design decisions of an iteration; the superscript $0$ marks the incumbent solution and the superscript $\st$ marks the candidate solution. Constants are signified with $\kappa$ and a subscript that names their role: $L$ for a Lipschitz constant, $u$ and $l$ for an upper and a lower bound, and $e$ for an error bound. Vectors are columns. For a vector, $\norm{\cdot}$ is the Euclidean norm; for a matrix it is the spectral norm, and $\norm{\cdot}_F$ is the Frobenius norm. $\sI_p$ is the identity matrix of order $p$, $e_j$ the $j$-th unit vector of $\R^d$, and $\cB(z;\Delta)$ the closed ball of center $z$ and radius $\Delta$. We write $(y)^+=\max\{y,0\}$, and $\wedge$ and $\vee$ for minimum and maximum. For a function of $(z,\theta)$, $\nabla_z$ and $\nabla_\theta$ are the partial gradients and $\nabla$ is the full gradient; $\nabla^2_{\theta\theta}$ is the Hessian in $\theta$, a $p\times p$ matrix, and $\nabla^2_{\theta z}$ is the Jacobian of $\nabla_\theta$ with respect to $z$, a $p\times d$ matrix.

\subsection{Calibration at a decision}\label{sec:calibration}

With a loss $\ell$ (the squared error $\ell(a,y)=\tfrac12(a-y)^2$ unless stated otherwise) the calibration objective at decision $z$ and its minimizer are 
\begin{equation}\label{eq:g}
  g(z,\theta)=\EX\Big[\EYX\big[\ell\big(h(X,z,\theta),\,Y\big)\big]\Big],
  \qquad
  \ths(z)\in\argmin_{\theta\in\Theta}\; g(z,\theta).
\end{equation}
The map $z\mapsto\ths(z)$ answers the question: if we operated at $z$, which parameter would fit best there? We call it the \emph{response map}. With squared loss,
\begin{equation}\label{eq:gsq}
  g(z,\theta)=\tfrac12\,\EX\Big[\big(h(X,z,\theta)-\hs(X,z)\big)^2\Big]
  +\tfrac12\,\EX\big[\Var(Y\mid X,z)\big],
\end{equation}
and the second term does not involve $\theta$. The decision enters $g$ twice: through the digital twin, which we can simulate at any $z$, and through the real response $\hs(\cdot,z)$, which only the real system can generate. We use one parameter $\ths(z)$ for all inputs. Calibrating separately for each input, with the minimization inside $\EX$, gives a contextual variant $\ths(z,x)$ that we briefly mention in Section~\ref{sec:discussion}.

\subsection{Sequential and bilevel coupling}\label{sec:coupling} We formulate two approaches to calibration and decision-making in a setting where the stream of data changes over epochs $t=1,2,\cdots$. The first handles calibration before decision-making in a sequential manner, whereas the second attempts to do both simultaneously.

\paragraph{Sequential.} Calibrate at the decision at play, then freeze the parameter and optimize:
\begin{equation}\label{eq:seq}
  \theta_t=\ths(z_{t-1}),\qquad z_t\in\argmax_{z\in\cZ}\; f(z,\theta_t).
\end{equation}
In a stationary environment a limit of this loop is a fixed point, which we call
\emph{decision-stable}:
\begin{equation}\label{eq:zs}
  \zS\in\argmax_{z\in\cZ}\; f\big(z,\,\ths(\zS)\big).
\end{equation}

\paragraph{Bilevel.} Let the optimizer anticipate the response of calibration:
\begin{equation}\label{eq:zb}
  \zB\in\argmax_{z\in\cZ}\; f\big(z,\,\ths(z)\big).
\end{equation}
We call $\zB$ \emph{decision-optimal}. Three decisions should be kept apart (Table~\ref{tab:decisions}).

\begin{table}[ht]
\centering
\caption{The three reference decisions.}\label{tab:decisions}
\begin{tabular}{@{}p{0.21\linewidth}p{0.38\linewidth}p{0.35\linewidth}@{}}
\toprule
Decision & Definition & computable? \\
\midrule
Oracle $\zs$ & maximizes the true objective $\fs(z)$ & no; it needs $\hs$\\
Decision-optimal $\zB$ & maximizes $f(z,\ths(z))$ &
 with bilevel if $\ths(\cdot)$ can be learned\\
Decision-stable $\zS$ & fixed point of calibrate-then-optimize &
 with sequential loop\\
\bottomrule
\end{tabular}
\end{table}

At $\zS$, the digital twin is calibrated on data generated at $\zS$ and recommends $\zS$. We evaluate a decision by the share of the oracle's objective that it loses, $\frac{\fs(\zs)-\fs(z)}{\fs(\zs)}$. We call it the \emph{optimality gap} of $z$; in the newsvendor experiments of Section~\ref{sec:experiments} it is the profit gap.

\paragraph{Small example} To see that the three decisions can differ, consider a small example without randomness that can be checked by hand. Suppose the real output is a concave response minus a quadratic cost, $\hs(z)=(z-z^2/2)-z^2/2=z-z^2$ on $\cZ=[0.1,1]$, so that the oracle decision is $\zs=1/2$, whereas the digital twin takes the response to be linear with an unknown slope, $h(z,\theta)=\theta z-z^2/2$. Calibration at $z$ then matches the two outputs exactly with $\ths(z)=1-z/2$, and the digital twin frozen at $\theta$ recommends $z=\theta$. The sequential loop is therefore $z_t=1-z_{t-1}/2$, which converges to $\zS=2/3$. There the digital twin reproduces the real output without error and recommends no change, yet the decision loses $11\%$ of the oracle's objective. The bilevel objective, on the other hand, is $f(z,\ths(z))=(1-z/2)z-z^2/2=z-z^2$, which is the true objective, so that $\zB=\zs=1/2$.

\subsection{What a digital twin can evaluate}\label{sec:access}

An important challenge for using bilevel methods in the context of digital twins is that often bilevel methods assume the lower-level objective $g(z,\theta)$ can be sampled at any $z$. For a digital twin it cannot. This is because while the digital twin output $h(x,z,\theta)$ and objective $f(z,\theta)$ can be evaluated at any $x,z$ cheaply and with control over randomness of $X$ (hence reproducible), the real-world output can only be observed after implementing a decision $z$ and without control over the randomness of $X$ (which means things like common random numbers or alike variance reductions are unavailable). When we need multiple observations at a fixed decision to estimate $g$, we need to wait for multiple epochs to record the real system's performance under that decision. And calibration loss at an unimplemented decision is simply not available.
Moreover, past observations of the real system can only be scored at the decision that was implemented when collecting them. A metamodel of such stream of data can learn a response map that shows how one should expect the calibrated parameter to change as a function of the decision; yet accurate learning of such a metamodel for new decisions has a real cost.


\section{When sequential and bilevel calibration differ}\label{sec:structure}

Formulations \eqref{eq:zs} and \eqref{eq:zb} agree for a correct digital twin but they differ for a wrong one. This section states when, why, and by how much, when the loss is squared error and the environment is stationary. See Appendix~\ref{app:proofs} for proofs. 

\subsection{What the sequential loop drops}\label{sec:hypergradient}

Suppose $\ths(z)=\argmin_{\theta\in\Theta}\; g(z,\theta)$ ($g$ has a unique minimizer) and define the bilevel objective as $\phi(z):=f(z,\ths(z))$. Its derivative has two parts:
\begin{equation}\label{eq:hypergrad}
  \nabla\phi(z)=\underbrace{\nabla_z f\big(z,\ths(z)\big)}_{\text{direct effect}}
  +\underbrace{\Dth(z)^{\T}\,\nabla_\theta f\big(z,\ths(z)\big)}_{\text{effect through calibration}}.
\end{equation}
The sequential loop keeps the first part and drops the second. The Jacobian $\Dth(z)$ of the response map follows from the condition that the calibration gradient vanishes at $\ths(z)$ for every $z$ (implicit function theorem):
\begin{equation}\label{eq:ift}
  \Dth(z)=-\big[\nabla^2_{\theta\theta}\,g\big]^{-1}\,\nabla^2_{\theta z}\,g,
  \qquad\text{evaluated at }(z,\ths(z)).
\end{equation}
The matrix that is inverted is the information matrix of calibration at $z$; it is invertible exactly when $\theta$ is identifiable at $z$. In the example of Section~\ref{sec:coupling}, the direct effect is $\ths(z)-z=1-3z/2$ and the effect through calibration is $\Dth(z)\,z=-z/2$; the sequential loop sets the first to zero and stops at $2/3$, whereas their sum $1-2z$ vanishes at $1/2$.

The cross-derivative $\nabla^2_{\theta z}g$ in~\eqref{eq:ift} has two parts (Proposition~\ref{prop:anatomy} in Appendix~\ref{app:proofs}). One is a residual of the digital twin that does not average out. The other is the \emph{sensitivity mismatch} $\nabla_z h-\nabla_z\hs$: the digital twin and the system disagree about what a small change of decision does to the output. If at $z$ the digital twin matches the real mean output and its sensitivity to $z$, both parts vanish and the two formulations agree there. (In the same example the digital twin has no residual at any $z$, and the whole difference comes from the sensitivity mismatch, which equals $z/2$.) Note that the term $\nabla_z\hs$ is the real system's response to a change of decision, which cannot be revealed with more simulation; it can be only learned from real outputs at different implemented decisions.

\subsection{A correct digital twin does not benefit from a  bilevel framework}\label{sec:collapse}

\begin{proposition}[Collapse]\label{prop:collapse}
Suppose there is $\theta_0\in\Theta$ with $h(x,z,\theta_0)=\hs(x,z)$ for all $x$ and all $z\in\cZ$. Then $\theta_0$ minimizes $g(z,\cdot)$ for every $z$, and $\phi(z)=\fs(z)$ for every $z\in\cZ$, so the decision-optimal points are the oracle decisions. On the set of decisions at which $\theta_0$ is the unique minimizer, $\ths(z)=\theta_0$, and on the interior of that set $\Dth(z)=0$. If $\theta_0$ is the unique minimizer at an oracle decision $\zs$, then $\zs$ is also decision-stable, so that $\zS=\zB=\zs$.
\end{proposition}

With a correct twin, the best-fitting parameter is the same wherever we operate. Calibration does not respond to the decision, so there is nothing for the optimizer to anticipate, and the sequential loop is as good as the bilevel one. The proposition is about the population problem and assumes identifiability. With limited data, how well $\theta_0$ is learned still depends on which decisions were implemented; Section~\ref{sec:discussion} returns to this as a question of experimental design.

\subsection{When the bilevel solution is the true optimal solution}\label{sec:consistency}

We introduce a property for digital twins that helps identify the cases where the bilevel solution is optimal. This property requires that while the calibrated digital twin may not produce the same output as the real system for a given $X$, in expectation (averaging over all $X$), the two outputs will match.

\begin{definition}[Mean consistency]\label{def:mc}
Calibration is \emph{mean-consistent} if, for every $z$, the digital twin calibrated at $z$ reproduces the mean output at $z$: $f\big(z,\ths(z)\big)=\fs(z)$.
\end{definition}

\begin{proposition}[Decision consistency under misspecification]\label{prop:consistency}
If calibration is mean-consistent, then $\phi=\fs$ on $\cZ$ and every decision-optimal point is an oracle decision, without a requirement on the correctness of the digital twin. Mean consistency holds in either of the following  cases:
\begin{enumerate}[label=(\alph*)]
  \item Calibration is the squared loss minimization, $\ths(z)$ is an interior minimizer, and for each $z$ there exists a direction $u(z)$ such that $\nabla_\theta h(x,z,\theta)^{\T}u(z)=1$ for all $x$ and all $\theta$. In other words, at a fixed decision the digital twin can shift its output by a constant (Section~\ref{sec:newsvendor} checks this for the newsvendor). 
  \item Calibration is the mean-discrepancy root-finding problem $\EX\big[\EYX[h(X,z,\theta)-Y]\big]=0$.
\end{enumerate}
\end{proposition}

This result is remarkable in that the calibrated parameter may be wrong as a description of the system, and the digital twin calibrated at $z$ still predicts the average output at that same $z$ correctly. The mechanism is the one by which regression residuals average to zero when the model has an intercept. 
Without mean consistency we have no general guarantee that $\zB$ is better than $\zS$ on the real system. Table~\ref{tab:regimes} summarizes the three regimes.

\begin{table}[ht]
\centering
\caption{What each coupling finds.}\label{tab:regimes}
\begin{tabular}{@{}lll@{}}
\toprule
Digital twin & Sequential loop & Bilevel\\
\midrule
Correct & finds $\zs$ & finds $\zs$\\
Wrong, mean-consistent calibration & may settle at $\zS$, generally not $\zs$ & finds $\zs$\\
Wrong, calibration not mean-consistent & may settle at $\zS$ & no guarantee\\
\bottomrule
\end{tabular}
\end{table}

\paragraph{How far the stable point can be from the optimal.}\label{sec:distance} The sequential approach is a contraction when the response map changes slowly with the decision. In that case, it converges linearly (fast) to a unique decision-stable point $\zS$. Is that a good enough decision? The distance $\norm{\zS-\zB}$ is at most a constant times $\norm{\ths(\zB)-\theta^\dagger}$, where $\theta^\dagger$ is a parameter for which the frozen digital twin would choose $\zB$ (Proposition~\ref{prop:distance} in Appendix~\ref{app:proofs}). The stable and optimal decisions are close when the parameter calibrated at $\zB$ is close to one that would make the digital twin (calibrated at $\theta^\dagger$) choose $\zB$. 

\subsection{The newsvendor digital twin}\label{sec:newsvendor}
We now work through one example with numbers to show where the oracle, decision-stable and decision-optimal decisions of Section~\ref{sec:coupling} fall when the digital twin is wrong, and why the calibrated parameter moves with the decision. We use the same example in the experiments of Section~\ref{sec:experiments}.

In a newsvendor problem, a retailer orders a quantity $z$ of a product before seeing the demand $x$. Each unit costs $c$, a unit that is sold brings the selling price $s$, and a unit that is left over brings the salvage price $v$. Hence, the decision is the order quantity, the input is the demand, and the output is the profit. For example, with $c=5$, $s=9$ and $v=1$, an order of $0.20$ that meets a demand of $0.15$ sells $0.15$ units, leaves $0.05$, and earns $9(0.15)+1(0.05)-5(0.20)=0.40$. In the textbook version of this problem the quantity sold is $\min(x,z)$, which has a kink at $x=z$. Since the convergence analysis of Section~\ref{sec:convergence} needs a digital twin that is differentiable in the decision (Assumption~\ref{A2}), we round the kink over a narrow band of half-width $\tau>0$ and, for $z>\tau$, let the quantity sold be
\[
 q_\tau(x,z)=\min(x,z)-\frac{\big((\tau-|x-z|)^+\big)^2}{4\tau}.
\]
Outside the band $|x-z|<\tau$ this is $\min(x,z)$; inside the band, sales fall short of $\min(x,z)$ by at most $\tau/4$, that is, a little stock is left while a little demand is unmet, as happens when the stock is spread over several stores. We use $\tau=0.01$ with a mean demand of about $0.2$, so the change is at most $0.0025$ units. The same sales function governs the real system and the digital twin, and $\tau$ is fixed (not estimated).

In the digital twin, the unit cost $c$ is known but the two prices $\theta=(s,v)$ are not, and they are calibrated from the observed demands and profits. The digital twin computes the profit as
\begin{equation}\label{eq:nv}
 h(x,z,\theta)=s\,q_\tau(x,z)+v\big(z-q_\tau(x,z)\big)-cz .
\end{equation}
that is, the selling price times the units sold, plus the salvage price times the units left, minus the cost of the order. Note that the digital twin is linear in the two prices, so calibrating it with squared loss is a linear regression: the observed profit, with the known cost $cz$ added back, is regressed on two explanatory variables, the units sold and the units left, and the two fitted coefficients are the calibrated prices. We call the vector of these two variables the \emph{regressors} and write $\alpha_1(x,z)=\big(q_\tau(x,z),\,z-q_\tau(x,z)\big)^{\T}$, so that $h(x,z,\theta)=\alpha_1(x,z)^{\T}\theta+\alpha_0(z)$ with $\alpha_0(z)=-cz$.

Three facts about this regression are worth noting (see Appendix~\ref{app:nv} for details). First, how well the prices can be learned depends on the order. The salvage price can be learned only from epochs in which stock is left; if the order is small, demand almost always exceeds it, nothing is left, and the data say almost nothing about $v$. With the demand law used below and $z=0.05$, for example, demand exceeds $z+\tau=0.06$ in $93\%$ of epochs, and with $n$ independent observations at $z$ the regression cannot separate the two prices at all with probability $(1-\PP_X(z+\tau))^n$, the probability that no stock is left in any of the $n$ epochs. Second, calibration is mean-consistent. Since units sold and units left always add up to the order $z$, raising both prices by $1/z$ raises the predicted profit by exactly one whatever the demand, that is, $\alpha_1(x,z)^{\T}u(z)=1$ for every $x$ with $u(z)=(1/z,1/z)^{\T}$. This is condition~(a) of Proposition~\ref{prop:consistency}, so the digital twin calibrated at $z$ predicts the mean profit at $z$ correctly, even when it is wrong. Third, a correct newsvendor twin needs no bilevel treatment: if the real profit follows~\eqref{eq:nv} with fixed prices $\theta_0$, then $\ths(z)=\theta_0$ at every order in $\cZ$ by Proposition~\ref{prop:collapse}, because leftover stock and unmet demand both occur with positive probability at every order. Cases~1--4 of Section~\ref{sec:experiments} are of this kind within each stationary period.

Now suppose that the real system also pays a penalty $b$ for each unit of demand that is not met, for example the cost of an emergency shipment. With true prices $(s,v)$ the real profit is
\begin{equation}\label{eq:nvreal}
 \Hs(x,z)=s\,q_\tau(x,z)+v\big(z-q_\tau(x,z)\big)-cz-b\big(x-q_\tau(x,z)\big).
\end{equation}
whereas the digital twin~\eqref{eq:nv} has no penalty term and is therefore misspecified. We take $c=5$, true prices $(s,v)=(9,1)$, penalty $b=4$, the Weibull demand distribution $\PP_X(x)=1-\exp(-20x^2)$, written Weibull$(2,20)$, whose mean is about $0.2$, $\tau=0.01$, and orders in $\cZ=[0.05,0.80]$; we refer to this setting as Case~5 in Section~\ref{sec:experiments}. All numbers in the remainder of this section are population values computed by numerical integration, hence without sampling error.

\begin{figure}[ht]
\centering
\includegraphics[width=.87\linewidth]{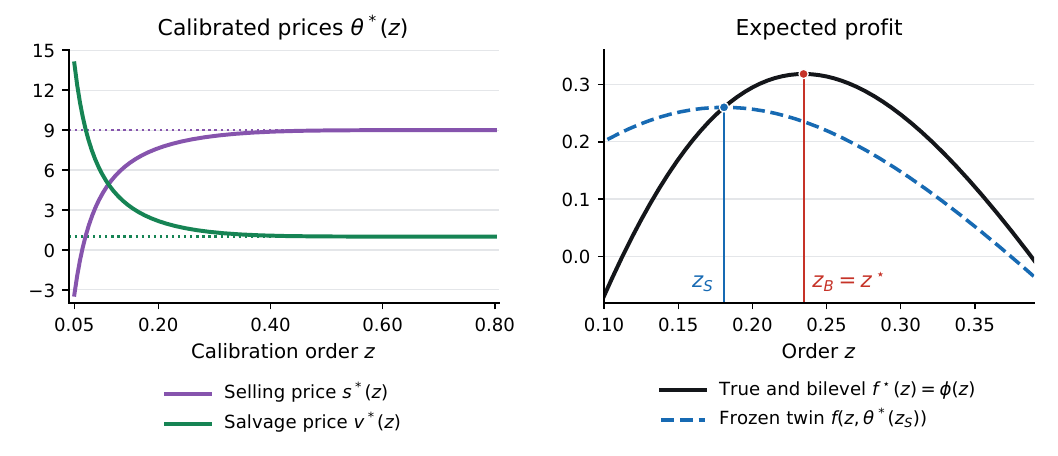}
\caption{Population results for the smoothed newsvendor with Weibull$(2,20)$ demand and $b=4$. The dotted lines on the left mark the true prices $(9,1)$. On the right, the frozen twin peaks at $\zS$ and agrees with the true objective there. Recalibration at each order recovers the true profit curve, which peaks at $\zB=\zs$.}
\label{fig:population}
\end{figure}

Although the true prices are fixed at $(9,1)$, the prices that fit best depend on the order at which the data were collected (Table~\ref{tab:response} and the left panel of Figure~\ref{fig:population}). This is because the digital twin has to account for the penalty with the only two quantities it has. At a large order such as $0.80$, demand is almost never unmet, the penalty is almost never paid, and the calibrated prices are the true ones. At the small order $0.05$, on the other hand, demand exceeds the order in $95\%$ of epochs; the mean unmet demand is $0.149$, so the penalty costs $4(0.149)=0.596$ per epoch and the mean profit is $-0.403$, although nearly every unit is sold at a price above its cost. A twin without a penalty can match a loss on units that are sold only with a selling price below the cost: if every unit were sold, $(s-5)(0.05)=-0.403$ would give $s=-3.06$, and least squares gives $-3.35$. These prices are a poor description of the system, yet the digital twin with these prices reproduces the mean profit at $0.05$ exactly, which is mean consistency at work.

\begin{table}[ht]
\centering
\caption{Population least-squares prices at five calibration orders for the misspecified newsvendor twin (Case~5 of Section~\ref{sec:experiments}). The system charges a penalty of $b=4$ per unit of unmet demand, which the digital twin omits. The true prices are $(9,1)$.} 
\label{tab:response}\par\vspace{3pt}
\begin{tabular}{@{}lrrrrr@{}}
\toprule
Order quantity $z$ & 0.05 & 0.20 & 0.35 & 0.55 & 0.80\\
\midrule
Calibrated selling price $s^*(z)$ & $-3.35$ & $7.64$ & $8.76$ & $8.99$ & $9.00$\\
Calibrated salvage price $v^*(z)$ & $14.01$ & $2.17$ & $1.16$ & $1.00$ & $1.00$\\
\bottomrule
\end{tabular}
\end{table}

To see where the sequential loop settles, we start at the order $0.5$. Stockouts are rare there, so calibration returns prices close to the truth, $(8.98,1.01)$, and with these prices the digital twin recommends the order $0.1860$. At $0.1860$ stockouts are common; recalibrating there gives the prices $(7.41,2.40)$, with which the digital twin recommends $0.1811$. One more round gives $0.1808$, and the loop settles at the decision-stable order $\zS=0.1808$ with prices $(7.31,2.49)$. At $\zS$ the digital twin predicts the observed mean profit, $0.2602$, and with its own prices it finds no better order, so nothing in the data collected at $\zS$ signals a problem (Figure~\ref{fig:population}, right panel). However, the true profit is still rising at $\zS$, at a rate of $2.24$ per unit ordered: the oracle order is $\zs=0.2345$ with profit $0.3184$, and the sequential loop loses $18.30\%$ of the attainable profit. The frozen twin misses this gain because, with its prices held fixed, it cannot see that a larger order would reduce the penalty. Recalibrating at each order removes the loss. Because calibration is mean-consistent, the digital twin recalibrated at an order predicts the true mean profit at that order, so comparing orders through their recalibrated twins is the same as comparing their true profits; that is, $\phi=\fs$ and the decision-optimal order is the oracle order, $\zB=\zs=0.2345$ (in our computation the absolute difference between $\phi$ and $\fs$ is below $10^{-12}$ at 751 equally spaced orders in $\cZ$).

The loss of the sequential loop grows quickly with the penalty that the digital twin omits: it is $1.02\%$, $4.17\%$, $18.30\%$ and $52.54\%$ of the oracle profit for $b=1$, $2$, $4$ and $6$, about four times larger each time a small penalty doubles. For $b=8$ the loop does not settle at all. From $0.5$ it moves to $0.186$ and then to $0.161$, where the calibrated selling price, $4.74$, is below the cost; the digital twin then sees no profit in selling and recommends the smallest order, $0.05$. At $0.05$ the calibrated salvage price, $27.0$, is above the cost, so the digital twin sees a profit in leftover stock and recommends the largest order, $0.80$. At $0.80$ the calibrated prices are the true ones, the digital twin recommends $0.186$, and the cycle starts again. In other words, with a strongly misspecified twin a decision-stable point need not be reached. Note that the contraction condition of Section~\ref{sec:consistency} cannot hold here: when the calibrated selling price is below the calibrated salvage price, the profit of the frozen twin is convex in the order and its maximizer jumps between the two ends of $\cZ$ as the prices change, so the recommended order is not a Lipschitz function of the prices.

Lastly, we note that the curve $\phi$ in Figure~\ref{fig:population} was drawn with the population response map $\ths(z)$ at every order. In practice, $\ths(z)$ can be estimated only at orders that are implemented, each for enough epochs to calibrate, and every epoch at a poor order costs profit. The algorithm of the next section works under this restriction: it implements a few orders near the current one, calibrates at each, interpolates the calibrated prices between them, and uses the digital twin with the interpolated prices as a local model of $\phi$.

\section{A trust-region method with a locally calibrated digital twin}\label{sec:algorithm}

The algorithm maximizes $\phi(z)=f(z,\ths(z))$ when $\ths(z)$ can be estimated only at decisions that are implemented. It is a stochastic trust-region method in the ASTRO-DF family. Its model is the digital twin with an interpolated calibrated parameter, and its sample sizes are counted in real observations. Two counters must be kept apart. An \emph{epoch} $t$ is one operating period of the real system and yields one observation $(X_t,Y_t)$. An \emph{iteration} $k$ is one pass of the algorithm; it implements several decisions, each for many epochs.

\subsection{Ingredients}\label{sec:ingredients}

The algorithm has three ingredients: a calibration estimate at each implemented decision, a pooled estimate of the digital twin objective, and a function estimate that combines the two. We start with calibration. Estimating $\ths(z)$ requires several observations at the same decision $z$, so the system must be operated at $z$ for several epochs, for example several days at the same order quantity. When the algorithm implements $z$ it does so for a block of consecutive epochs, and $\cE(z,n)$ denotes the set of the first $n$ epochs of that block. The calibration estimate after $n$ epochs is
\begin{equation}\label{eq:thetahat}
  \thh(z,n)\in\argmin_{\theta\in\Theta}\;\frac1n\sum_{t\in\cE(z,n)}\ell\big(h(X_t,z,\theta),\,Y_t\big).
\end{equation}
With squared loss, write $\hat r_t=Y_t-h(X_t,z,\thh(z,n))$ for the fitted residual of epoch $t$ and $\nabla_\theta h_t=\nabla_\theta h(X_t,z,\thh(z,n))$ for the gradient of the digital twin at the estimate. The sample information matrix and the sample second-moment matrix of the scores are
\[
  \Ihat(z,n)=\frac1n\sum_{t\in\cE(z,n)}\nabla_\theta h_t\,\nabla_\theta h_t^{\T},\qquad \Shat(z,n)=\frac1n\sum_{t\in\cE(z,n)}\hat r_t^{\,2}\,\nabla_\theta h_t\,\nabla_\theta h_t^{\T},
\]
and the estimated standard error of the calibration estimate is
\begin{equation}\label{eq:se}
  \se(z,n)=\frac{\sth(z,n)}{\sqrt n},\qquad \sth^2(z,n)=\tr\big(\Ihat(z,n)^{-1}\,\Shat(z,n)\,\Ihat(z,n)^{-1}\big),
\end{equation}
with $\sth(z,n)=+\infty$ when $\Ihat(z,n)$ is singular. This is the usual sandwich form, valid when the digital twin is wrong. When the digital twin is linear in the parameter, $$h(x,z,\theta)=\alpha_1(x,z)^{\T}\theta+\alpha_0(x,z),$$ the gradient is $\nabla_\theta h_t=\alpha_1(X_t,z),$  the matrix $$\Ihat(z,n)=\frac1n\sum_{t\in\cE(z,n)}\alpha_1(X_t,z)\,\alpha_1(X_t,z)^{\T}$$ does not depend on the estimate, and, if $\Ihat(z,n)$ is invertible and the unconstrained least-squares fit belongs to $\Theta$, the solution of~\eqref{eq:thetahat} is
\begin{equation}\label{eq:ls}
  \thh(z,n)=\Ihat(z,n)^{-1}\,\frac1n\sum_{t\in\cE(z,n)}\alpha_1(X_t,z)\,\big(Y_t-\alpha_0(X_t,z)\big).
\end{equation}

Next, we estimate the digital twin objective by pooling inputs. Because the input is exogenous, the inputs of all epochs so far are draws from the same law, whatever decisions were in force. Let $W_k$ be the number of epochs completed when the design decisions of iteration $k$ have been sampled (step~1 of Algorithm~\ref{alg:tr}). The digital twin objective is estimated by averaging the digital twin over these $W_k$ inputs:
\begin{equation}\label{eq:fhat}
  \fh_k(z,\theta)=\frac{1}{W_k}\sum_{t=1}^{W_k}h(X_t,z,\theta),\qquad z\in\cZ,\ \theta\in\Theta .
\end{equation}
Here $(z,\theta)$ is any pair, implemented or not: what is pooled is the inputs, not the decisions. So $\fh_k$ is an explicit function. Evaluating it at one pair costs $W_k$ runs of the digital twin and no real observation. Its gradients $\nabla_z\fh_k$ and $\nabla_\theta\fh_k$ are the averages of $\nabla_z h$ and $\nabla_\theta h$ over the same inputs. They are available in closed form when the digital twin is, as in the newsvendor of Section~\ref{sec:newsvendor} with fixed $\tau>0$, and otherwise by automatic differentiation or by finite differences of the digital twin on the same inputs. The same inputs are used for every $z$ and $\theta$, so differences of $\fh_k$ across decisions are computed with common random numbers. This is available on the digital twin side only.

Finally, the estimate of $\phi$ at a decision $z$ that is implemented for $n$ epochs in iteration $k$ is the pooled digital twin objective at the parameter calibrated there, $\fh_k\big(z,\thh(z,n)\big)$.

\subsection{The algorithm}\label{sec:alg}

Algorithm~\ref{alg:tr} lists the steps. Its parameters are the initial decision $z_0\in\cZ$ and radius $\Delta_0\le\Delta_{\max}$; a success threshold $\eta_1\in(0,1)$; a criticality constant $\eta_2>0$; expansion and contraction factors $\gamma_1>1>\gamma_2>0$; sampling constants $\kappa_s>0$ and $\sigma_0>0$; and the sample-size inflation $\lambda_k=\lambda_0(\log(k+2))^{1+\epsilon_\lambda}$ with $\lambda_0>0$ and $\epsilon_\lambda\in(0,1)$. The incumbent of iteration $k$ is $Z_k^0$, with $Z_0^0=z_0$; the other design decisions are $Z_k^1,\dots,Z_k^d$; the candidate is $Z_k^{\st}$. The trust region is the closed ball $\cB(Z_k^0;\Delta_k)$.

\begin{algorithm}[ht]
\caption{Trust-region method with a locally calibrated digital twin}\label{alg:tr}
\textbf{At iteration $k$}, with incumbent $Z_k^0$ and radius $\Delta_k$:
\begin{enumerate}[leftmargin=2em,itemsep=3pt]
  \item \textbf{Implement and calibrate.} For $j=0,1,\dots,d$, operate the system at $Z_k^j=Z_k^0+\Delta_k e_j$ for $N_k^j$ epochs, where $N_k^j$ is given by the sampling rule~\eqref{eq:sampling}, and set $\thh_k^j=\thh(Z_k^j,N_k^j)$. 
  \item \textbf{Interpolate the response map.} Let $J_k\in\R^{p\times d}$ be the matrix whose $j$-th column is $(\thh_k^j-\thh_k^0)/\Delta_k$, and set $\tht_k(z)=\thh_k^0+J_k(z-Z_k^0)$, so that $\tht_k(Z_k^j)=\thh_k^j$ for $j=0,1,\dots,d$.
  \item \textbf{Find a candidate.} Define the model and its gradient at the incumbent,
  \[ M_k(z)=\fh_k\big(z,\,\tht_k(z)\big),\qquad G_k=\nabla M_k(Z_k^0)=\nabla_z\fh_k(Z_k^0,\thh_k^0)+J_k^{\T}\,\nabla_\theta\fh_k(Z_k^0,\thh_k^0). \]
  Compute a candidate $Z_k^{\st}\in\cB(Z_k^0;\Delta_k)$ that increases the model by at least a fixed fraction of the Cauchy increase (Assumption~\ref{A6}).
  \item \textbf{Evaluate the candidate.} Operate the system at $Z_k^{\st}$ for $N_k^{\st}$ epochs, with $N_k^{\st}$ given by~\eqref{eq:sampling}, and set $\thh_k^{\st}=\thh(Z_k^{\st},N_k^{\st})$. Compute the function estimates $\Ph_k^0=\fh_k(Z_k^0,\thh_k^0)$ and $\Ph_k^{\st}=\fh_k(Z_k^{\st},\thh_k^{\st})$.
  \item \textbf{Update.} Compute
  \[ \rhoh_k=\frac{\Ph_k^{\st}-\Ph_k^0}{M_k(Z_k^{\st})-M_k(Z_k^0)} . \] If $\rhoh_k\ge\eta_1$ and $\Delta_k\le\eta_2\norm{G_k}$, the iteration is successful: set $Z_{k+1}^0=Z_k^{\st}$ and $\Delta_{k+1}=\min\{\gamma_1\Delta_k,\Delta_{\max}\}$. Otherwise it is unsuccessful: set $Z_{k+1}^0=Z_k^0$ and $\Delta_{k+1}=\gamma_2\Delta_k$.
\end{enumerate}
\end{algorithm}

The sample sizes in steps~1 and~4 follow an adaptive sampling rule. At a decision $z$ implemented in iteration $k$, the number of epochs is
\begin{equation}\label{eq:sampling}
  N=\min\Big\{\,n\ge1\;:\;\frac{\sigma_0\vee\sth(z,n)}{\sqrt n}\le\frac{\kappa_s\,\Delta_k^2}{\sqrt{\lambda_k}}\,\Big\},
\end{equation}
and $N_k^j$ and $N_k^{\st}$ are the values of $N$ at $z=Z_k^j$ and $z=Z_k^{\st}$. Sampling continues until the standard error~\eqref{eq:se} of the calibration estimate is small relative to the square of the radius. The guard $\sigma_0$ prevents an early stop when the standard error is underestimated. Since $\sigma_0\vee\sth(z,n)\ge\sigma_0$, it gives the floor
\begin{equation}\label{eq:floor}
  N\ \ge\ n_k:=\Big\lceil\frac{\sigma_0^2\,\lambda_k}{\kappa_s^2\,\Delta_k^4}\Big\rceil ,
\end{equation}
which is known before the first epoch of iteration $k$. Far from a stationary point the radius is large and few epochs are needed. Near one the radius shrinks and the requirement grows like $\Delta_k^{-4}$. This is the rule of ASTRO-DF \citep{shashaani2018astrodf}, written with the guard and the inflation of \citet{shashaani2026partII}, with two changes. The standard error is that of the calibration estimate. And the threshold is in $\Delta_k^2$: with coupled simulation outputs it can be relaxed to $\Delta_k$ \citep{ha2025complexity}, but real outputs at different decisions come from different epochs and cannot be generated with common random numbers. This has a price. For a fixed residual variance, halving the radius multiplies the required number of epochs by sixteen, not by four: if 40 epochs are enough at radius $0.08$, then 640 are needed at $0.04$ and 10{,}240 at $0.02$. Sections~\ref{sec:exp-tr} and~\ref{sec:nocrn} return to this cost.

Regarding the subproblem in step~3, the model $M_k$ is an explicit function of $z$: it is the pooled digital twin objective~\eqref{eq:fhat} with the parameter moved along the interpolated response map. Step~3 is therefore a deterministic optimization of a computable function over the trust region, and any solver can be used. A line search along $G_k$ already gives the increase that the analysis needs (Section~\ref{sec:assumptions}). In one dimension a search over a grid in the trust region is enough.

To see what the model does in one iteration, take the misspecified newsvendor of Section~\ref{sec:newsvendor} and start at the decision-stable order $0.1808$, where the sequential loop stays. Let the radius be $0.04$ and ignore sampling error. The design orders are $0.1808$ and $0.2208$, and calibration at these two orders gives the prices $(7.31,2.49)$ and $(7.93,1.90)$. Between the two orders the calibrated selling price rises and the calibrated salvage price falls, at the rates $15.3$ and $-14.9$ per unit ordered; these two rates form the matrix $J_k$. With the prices frozen at $(7.31,2.49)$ the digital twin has slope zero at $0.1808$ and recommends staying there. With the prices moving along the interpolated response map, the model $M_k$ has slope $1.77$ at $0.1808$, where the true slope is $2.24$, and its maximizer in the trust region is $0.2208$. The true profit at $0.2208$ is $0.3149$, which is $1.12\%$ below the oracle profit, against $18.30\%$ at $0.1808$. A second iteration from $0.2208$ gives the order $0.2322$, which is $0.03\%$ below the oracle profit. With data, each of these calibrations takes many epochs, and the sampling rule decides how many.

We close this section with a few remarks.\label{sec:remarks} The gradient $G_k$ is an estimate of the hypergradient in~\eqref{eq:hypergrad}. Simulation supplies $\nabla_z\fh_k$ and $\nabla_\theta\fh_k$ using the pooled inputs, and the observed outputs enter the gradient calculation through $\thh_k^0$ and $J_k$, the estimates of $\ths(Z_k^0)$ and $\Dth(Z_k^0)$. Hence, the method is derivative-free only where it has to be. The direct effect in~\eqref{eq:hypergrad} is computed from the pathwise gradients of the digital twin, as in first-order ASTRO \citep{ha2025complexity}. The effect through calibration needs $\Dth$, which by~\eqref{eq:ift} and Proposition~\ref{prop:anatomy} involves $\nabla_z\hs$, the sensitivity of the real system to the decision. Since the real system returns outputs but no derivatives, and two decisions cannot be tried on the same input, this Jacobian can only be estimated by differencing calibration estimates across implemented decisions. The model construction connects our algorithm to two known methods. With $J_k=0$, that is, with a first-order step that uses the pathwise gradient of the digital twin alone, the subproblem corresponds to the optimization step of the sequential loop restricted to the trust region, which leads to the decision-stable point and not to a stationary point of $\phi$. With the trivial model $h=\theta$, on the other hand, unconstrained least-squares calibration yields an affine interpolant of the sample means, as in ASTRO-DF with a linear model. The experiments also use three variants that the analysis of Section~\ref{sec:convergence} does not cover. The first uses quadratic interpolation of the response map in the one-dimensional newsvendor problem. The second is a pooled variant, in which $\thh_k^0$ and $J_k$ are fitted by kernel-weighted calibration over all implemented decisions near the incumbent. The third accommodates changes in the system over time by weighting observations by age or discarding them after a detected change.

\section{Convergence analysis}\label{sec:convergence}

Algorithm~\ref{alg:tr} converges almost surely to a first-order stationary point of the bilevel objective $\phi$, and of the true objective $\fs$ when calibration is mean-consistent. The analysis is pathwise, in the manner of \citet{ha2025complexity} and \citet{shashaani2026partII}. It rests on two accuracy conditions, one for the calibration estimates and one for the pooled digital twin objective. Both are assumed to hold from some random iteration on, on almost every sample path (Assumptions~\ref{A4} and~\ref{A5}). From that iteration on, the argument is the deterministic trust-region argument. See Appendix~\ref{app:convergence} for the lemmas and the proofs.

\subsection{Assumptions}\label{sec:assumptions}

The loss is squared error. The sets $\cZ\subset\R^d$ and $\Theta\subset\R^p$ are convex and compact. So that derivatives exist at boundary points, the functions below are defined on an open set that contains $\cZ\times\Theta$, and the stated properties hold on that set. In brief, \ref{A1} to \ref{A3} are conditions on the system and on the digital twin, \ref{A4} and \ref{A5} say that the two estimates on which the algorithm relies become accurate, and \ref{A6} is a standard condition on the step. 

\begin{enumerate}[label=\textbf{A\arabic*},leftmargin=2.6em]
  \item\label{A1} (Data). The pairs $(X_t,\varepsilon_t)$, $t=1,2,\dots$, are independent and identically distributed. The decision in force in epoch $t$ is determined by the observations of epochs $1,\dots,t-1$, and if that decision is $z$ the output is $Y_t=\Hs(X_t,z,\varepsilon_t)$. The estimates at a decision implemented in iteration $k$ use only the epochs of that iteration.
  \item\label{A2} (Digital twin objective). The digital twin objective $f(z,\theta)=\EX[h(X,z,\theta)]$ is continuously differentiable, its gradient $\nabla f=(\nabla_z f,\nabla_\theta f)$ is $\kLa$-Lipschitz, and $\norm{\nabla_\theta f(z,\theta)}\le\kug$. The bilevel objective $\phi$ is bounded above on $\cZ$.
  \item\label{A3} (Lower level). The calibration objective $g$ is twice continuously differentiable. For every $z$, $g(z,\cdot)$ is $\mu$-strongly convex on $\Theta$, and its minimizer $\ths(z)$ satisfies $\cB(\ths(z);r_\Theta)\subset\Theta$ for a constant $r_\Theta>0$. The matrices $\nabla^2_{\theta\theta}g$ and $\nabla^2_{\theta z}g$ are $\kLb$-Lipschitz in $(z,\theta)$.
  \item\label{A4} (Calibration estimate). For a constant $\keth>0$, let $\cC_k$ be the event that
  \[ \norm{\thh(\zeta,N)-\ths(\zeta)}\le\keth\,\Delta_k^2 \]
  at every decision $\zeta$ implemented in iteration $k$, where $N$ is the sample size at $\zeta$ given by the sampling rule~\eqref{eq:sampling}. For every $\keth>0$, the event $\cC_k$ fails for at most finitely many $k$, almost surely.
  \item\label{A5} (Pooled digital twin objective). For a constant $\kep>0$, let $\cP_k$ be the event that $\fh_k$ is differentiable on $\cB(Z_k^0;\Delta_k)\times\Theta$ and that, for all $z\in\cB(Z_k^0;\Delta_k)$ and all $\theta\in\Theta$,
  \[ \abs{\fh_k(z,\theta)-f(z,\theta)}\le\kep\,\Delta_k^2\qquad\text{and}\qquad\norm{\nabla\fh_k(z,\theta)-\nabla f(z,\theta)}\le\kep\,\Delta_k . \]
  For every $\kep>0$, the event $\cP_k$ fails for at most finitely many $k$, almost surely.
  \item\label{A6} (Trust region and step). For every $k$ the trust region $\cB(Z_k^0;\Delta_k)$ is contained in $\cZ$. There are constants $\kfcd\in(0,1]$ and $\kLH\ge1$ such that the candidate of step~3 satisfies
  \[ M_k(Z_k^{\st})-M_k(Z_k^0)\ \ge\ \tfrac12\,\kfcd\,\norm{G_k}\,\min\Big\{\frac{\norm{G_k}}{\kLH},\,\Delta_k\Big\} . \]
\end{enumerate}

\ref{A1} says that the system is stationary, that the input is exogenous, and that decisions do not anticipate the data. Its last sentence excludes the reuse of observations across iterations for calibration.

\ref{A3} is the standard assumption of the bilevel literature. For a digital twin it says that the parameter is identifiable at every decision in $\cZ$, with a uniform margin $\mu$. In the smoothed newsvendor, restricting orders to a compact interval above $\tau$ ensures a uniform positive lower bound on the smallest eigenvalue of the information matrix (Appendix~\ref{app:nv}).

\ref{A4} says that the sampling rule~\eqref{eq:sampling} makes calibration accurate to order $\Delta_k^2$ from some iteration on. It is the counterpart, for the calibration estimate, of the accuracy of the function estimates in ASTRO-DF. We state it as an assumption so that the analysis does not depend on the form of the digital twin. Proposition~\ref{prop:accuracy} in Appendix~\ref{app:accurate} gives the argument for a digital twin that is linear in the parameter and calibrated by least squares, with bounded regressors and a light-tailed residual.

\ref{A5} concerns the function $f$ of Table~\ref{tab:notation} and its average~\eqref{eq:fhat} over the pooled inputs. It says that this average is accurate uniformly over the trust region and $\Theta$, to order $\Delta_k^2$ in value and to order $\Delta_k$ in gradient. It holds trivially, with $\fh_k=f$, when the digital twin objective can be evaluated exactly under the true input law. With pooled inputs the intuition is as follows. The pool contains at least $n_k$ inputs, so at one fixed pair $(z,\theta)$ the usual Monte Carlo error scale is
\[
 W_k^{-1/2}\le
 \frac{\kappa_s\Delta_k^2}{\sigma_0\sqrt{\lambda_k}},
\]
which is small relative to $\Delta_k^2$ because $\lambda_k$ grows.  What \ref{A5} adds is uniformity over the trust region and over $\Theta$, the gradient, and the fact that $W_k$ is random. Appendix~\ref{app:accurate} establishes \ref{A5} for the stationary smoothed newsvendor under Algorithm~\ref{alg:tr}, using a uniform bound on the integrated error of the empirical demand distribution that holds along the entire sequence of observations.

\ref{A6} requires the trust region to remain within $\cZ$ and asks for the usual Cauchy increase \citep[cf.][Eq.~(10.10)]{conn2009introduction}. If $\nabla M_k$ is $\kLH$-Lipschitz on the trust region and $\norm{G_k}>0$, the step $Z_k^{\st}=Z_k^0+a_k\,G_k/\norm{G_k}$ with $a_k=\min\{\norm{G_k}/\kLH,\Delta_k\}$ satisfies it with $\kfcd=1$, because then
\[
 M_k(Z_k^0+a\,G_k/\norm{G_k})-M_k(Z_k^0)
 \ge a\norm{G_k}-\tfrac12\kLH a^2
\]
for every $a\in[0,\Delta_k]$.

\subsection{Main result}\label{sec:main}

\begin{theorem}\label{thm:main}
Let \ref{A1} to \ref{A6} hold, let the sample sizes follow~\eqref{eq:sampling} with $\lambda_k=\lambda_0(\log(k+2))^{1+\epsilon_\lambda}$, and let $(\sqrt d+1)\,\kLD\,\Delta_{\max}^2<2r_\Theta$, where $\kLD$ is the Lipschitz constant on $\cZ$ of the Jacobian $\Dth$ of the response map, which is finite under \ref{A2} and \ref{A3} (Lemma~\ref{lem:smooth}). Then the iterates of Algorithm~\ref{alg:tr} satisfy, almost surely,
\begin{equation}\label{eq:liminf}
  \sum_{k=0}^{\infty}\Delta_k^2<\infty\qquad\text{and}\qquad\lim_{k\to\infty}\norm{\nabla\phi(Z_k^0)}=0 .
\end{equation}
\end{theorem}
In words, two things happen on almost every run. The radius goes to zero, fast enough that the sum of its squares is finite, so the algorithm stops making large moves. And the slope of the bilevel objective at the incumbents goes to zero, so the incumbents approach decisions at which no small change of the decision improves $\phi$. The theorem is about $\phi$. Corollary~\ref{cor:true} adds that these decisions are stationary for the true objective when calibration is mean-consistent, as it is in the newsvendor.
\begin{idea}
See Appendix~\ref{app:convergence} for the proof that has four steps.

(i) Lemma~\ref{lem:smooth} establishes that
the response map $\ths$ is continuously differentiable with a Lipschitz Jacobian, and that the bilevel objective $\phi$ has a Lipschitz gradient.

(ii) Under the accuracy conditions of the
theorem, on almost every sample path there exists a finite random index $K$ such that $\cC_k\cap\cP_k$ holds for all $k\ge K$. On such a sample path, Lemma~\ref{lem:fl} shows that interpolating the calibration estimates on the design gives
\[
 \norm{J_k-\Dth(Z_k^0)}=O(\Delta_k),
 \qquad
 \norm{\tht_k(z)-\ths(z)}=O(\Delta_k^2)
\]
on the trust region, and the model $M_k$ is fully linear: its error is $O(\Delta_k^2)$ in value and $O(\Delta_k)$ in gradient.

(iii) Lemma~\ref{lem:est} establishes that the function estimates at the incumbent and at the candidate are accurate to $O(\Delta_k^2)$. Lemma~\ref{lem:accept} shows that a radius that is small relative to $\norm{G_k}$ forces a successful iteration, and the increase of $\phi$ at successful iterations makes $\sum_k\Delta_k^2$ finite (Lemma~\ref{lem:radius}).

(iv) If the gradient stayed away from zero, the radius would stay away from zero (Lemma~\ref{lem:radiusLB}), which contradicts (iii). Hence, $\liminf_{k\to\infty}\norm{\nabla\phi(Z_k^0)}=0$. Finally, we use the Lipschitz continuity of $\nabla\phi$ and the convergence of $\phi(Z_k^0)$ to show that $\norm{\nabla\phi(Z_k^0)}\to 0$.
\end{idea}

\begin{corollary}[Stationarity for the true objective]\label{cor:true}
Under the conditions of Theorem~\ref{thm:main}, if calibration is mean-consistent then $\lim_{k\to\infty}\norm{\nabla\fs(Z_k^0)}=0$ almost surely, although the digital twin is wrong. If in addition $\fs$ is concave on $\cZ$, as in the newsvendor with a stockout penalty, every limit point of the incumbents is an oracle decision.
\end{corollary}

\begin{proof}
By Proposition~\ref{prop:consistency}, $\phi=\fs$ on $\cZ$, so $\nabla\phi=\nabla\fs$ and the first claim is Theorem~\ref{thm:main}. Let $\bar z$ be a limit point of $\{Z_k^0\}$; it lies in the compact set $\cZ$. Since $\nabla\fs=\nabla\phi$ is continuous by Lemma~\ref{lem:smooth}, $\nabla\fs(\bar z)=0$. A concave differentiable function attains its maximum over the convex set $\cZ$ at every point where its gradient vanishes, so $\bar z$ maximizes $\fs$.
\end{proof}

\begin{corollary}[Correct digital twin]\label{cor:correct}
Under the conditions of Theorem~\ref{thm:main}, if the digital twin is correct, then $\ths(z)=\theta_0$ for every $z$, the response map is constant (so that $\kLth=\kLD=0$ in Lemma~\ref{lem:smooth}), $\phi=\fs$, and on $\cC_k$ the interpolated Jacobian satisfies $\norm{J_k}\le2\sqrt d\,\keth\,\Delta_k$. Algorithm~\ref{alg:tr} then behaves as a trust-region version of the sequential loop with a sample size that grows as the radius shrinks, and $\lim_{k\to\infty}\norm{\nabla\fs(Z_k^0)}=0$ almost surely.
\end{corollary}

\begin{proof}
By \ref{A3} the minimizer of $g(z,\cdot)$ is unique, so Proposition~\ref{prop:collapse} gives $\ths(z)=\theta_0$ and $\phi=\fs$. A constant map has zero Jacobian, so $\kLth=\kLD=0$ and $\keJ=2\sqrt d\,\keth$; the bound on $J_k$ is~\eqref{eq:Jk}. The limit is Theorem~\ref{thm:main}.
\end{proof}

\subsection{What the digital twin contributes}\label{sec:contributes}

If $\phi=\fs$, one could discard the digital twin and run a twin-free trust-region method on the real outputs. The next result says what would be lost.

\begin{proposition}\label{prop:cv}
Let $h(x,z,\theta)=\alpha_1(x,z)^\T\theta+\alpha_0(x,z)$ and fit the twin by least squares over $\Theta$ as in~\eqref{eq:thetahat}. Assume \ref{A3} and case~(a) of Proposition~\ref{prop:consistency}, so that for each $z$ there is a direction $u(z)$ with $\alpha_1(x,z)^\T u(z)=1$ for all $x$. \begin{enumerate}[label=(\alph*)] 
\item The model error constants $\kef$ and $\keg$ of Lemma~\ref{lem:fl} depend on the real system only through $\kLth$ and $\kLD$, the Lipschitz constants of the response map and of its Jacobian. A linear interpolation model of the outputs on the same design has error constants proportional to the Lipschitz constant of $\nabla\fs$.
  
  \begin{samepage}
  \item Suppose also that the offset $\alpha_0(x,z)$ does not depend on $x$, and that the expectation $f(z,\theta)=\EX[h(X,z,\theta)]$ can be evaluated exactly  for every $\theta\in\Theta$. Fix $z$, let $\Ph(z,n)=f(z,\thh(z,n))$ be the function estimate from a fixed number $n$ of i.i.d. observations at $z$, and let $\bar Y(z,n)$  be the sample mean of the $n$ outputs.  If $r$ is the residual of Lemma~\ref{lem:linear}, then
  \begin{equation}\label{eq:cv}
  n\,\Var\big(\bar Y(z,n)\big) =\Var_X\big(h(X,z,\ths(z))\big)+\E[r^2].
  \end{equation}
  If the regressors $\alpha_1(X,z)$ are bounded and $\E[r^4]<\infty$, then
  \[
  n\,\Var\big(\Ph(z,n)\big)\longrightarrow\E[r^2].
  \] 
  To leading order the variances of the two estimates are therefore $\E[r^2]/n$ and $\Var(Y)/n$. When $\Var(Y)>0$, their ratio converges  to $1-R^2(z)$, where
  \[
  R^2(z)=\frac{\Var_X(h(X,z,\ths(z)))}{\Var(Y)}
  \]
  is the share of the output variance at $z$ that the calibrated digital twin explains.
\end{samepage}
\end{enumerate}
\end{proposition}





\begin{idea}
Part~(a) follows from Lemma~\ref{lem:fl} and a first-order Taylor expansion of $\fs$ on the same design. For part~(b), the optimality conditions of population least squares make the residual $r$ mean-zero and uncorrelated with the digital twin prediction, which gives~\eqref{eq:cv}. By mean consistency and linearity in $\theta$, the error of the twin-based estimate is the sample mean of the residuals plus a remainder $D_n$ with $\E[D_n^2]=O(n^{-2})$, so only the sample mean of the residuals contributes to the variance at order $1/n$. See Appendix~\ref{app:cv} for the full proof.
\end{idea}

The digital twin is a control variate with a known mean under the exact integration assumption of part~(b). It removes from the estimate the part of the output variation that its own dependence on the input explains. A correct, noiseless twin has $R^2=1$ when $\Var(Y)>0$, which is why a calibration sample of full column rank suffices to calibrate it exactly. With a finite independent input pool of fixed size $W$, the conditional variance due to input averaging is $\Var_X(h(X,z,\thh(z,n)))/W$. In Algorithm~\ref{alg:tr}, the input pool may overlap the calibration sample and the sample sizes are adaptive.

For the misspecified newsvendor of Section~\ref{sec:newsvendor}, the calibrated digital twin explains $83.9\%$ of the profit variance at the order $0.24$. The twin-based estimate then reaches a given accuracy with about one sixth of the observations that a sample mean needs, since $1/(1-0.839)=6.2$. At the starting order $0.5$ of the experiments the share is $99.94\%$ and the factor is about $1{,}600$, which is why the digital twin methods of Section~\ref{sec:exp-tr} leave the starting order long before the twin-free methods do.

Part~(a) should not be over-read. Linear interpolation of $\ths$ gives a model with second-order error, like linear interpolation of the mean outputs, with a different constant. In one dimension, a quadratic interpolation of the mean outputs on three points has third-order error when $\fs$ is sufficiently smooth, and so does the digital twin model when $\ths$ is sufficiently smooth and interpolated quadratically. Appendix~\ref{sec:exp-checks} reports the interpolation errors for the newsvendor.

Section~\ref{sec:experiments} tests these statements on the newsvendor: that a correct digital twin gains nothing from the bilevel treatment (Corollary~\ref{cor:correct}), that under misspecification the sequential loop settles away from the best order while the bilevel methods approach it (Corollary~\ref{cor:true}), and that the digital twin reduces the variance of the function estimate (Proposition~\ref{prop:cv}).

\section{Numerical experiments}\label{sec:experiments}

The experiments use the newsvendor of Section~\ref{sec:newsvendor} and follow the order of the theory. Section~\ref{sec:exp-correct} checks that with a correct digital twin the sequential and bilevel methods perform about the same; forgetting rules for systems that change are compared in Appendix~\ref{sec:exp-forgetting}. Sections~\ref{sec:exp-small} and~\ref{sec:exp-small-changing} turn to a misspecified digital twin with a small budget, in a stationary and in a changing system. Section~\ref{sec:exp-tr} compares Algorithm~\ref{alg:tr} with trust-region methods that do not use the digital twin. 

\subsection{Test problems}\label{sec:cases}

All cases use unit cost $c=5$, starting order $z_0=0.5$, prices $(s,v)=(9,1)$ and Weibull$(2,20)$ demand unless stated (Table~\ref{tab:cases}). Both the system and the twin use the smoothed sales function of Section~\ref{sec:newsvendor} with $\tau=0.01$. We set $b=0$ in Cases~1--4. The performance of an order is its true expected profit. We report the \emph{profit gap}: the percentage of the oracle's expected profit that an order loses. 

\begin{table}[ht]
\centering
\caption{Test cases.}\label{tab:cases}\par\vspace{3pt}
\begin{tabular}{@{}lll@{}}
\toprule
Case & Real system & Oracle order\\
\midrule
1 Steady & Fixed law and prices & $0.1862$\\
2 Price change & Prices $(12,0)$ from epoch 15 & $0.1862\to0.2093$\\
3 Demand change & Weibull $(3,15)$ from epoch 10 & $0.1862\to0.3589$\\
4 Both & Demand at 10 and prices at 15 & $0.1862\to0.3589\to0.3879$\\
5 Misspecified & Twin omits penalty $b=4$ & $0.2345$\\
\bottomrule
\end{tabular}
\end{table}

Cases~1--4 have a correct digital twin and are used in Section~\ref{sec:exp-correct} and Appendix~\ref{sec:exp-forgetting}. Case~5 is the misspecified digital twin of Section~\ref{sec:newsvendor} and is used in Sections~\ref{sec:exp-small} to~\ref{sec:exp-tr}; Section~\ref{sec:exp-small-changing} keeps its penalty and lets demand and prices change.

\subsection{Correct digital twins}\label{sec:exp-correct}

In Cases~1--4 the digital twin is correct and noiseless. We compare a sequential method, a method that learns the response map by kernel-weighted calibration over implemented orders, and Algorithm~\ref{alg:tr} with linear interpolation. All three methods score each record at its own order. There is one observation per epoch, 30 epochs and 30 replications. Cases~2--4 use a forgetting factor of 0.7 per epoch for all three methods. For Algorithm~\ref{alg:tr}, we fix the sample size at one observation per design order and set the initial trust-region radius to $\Delta_0=0.08$, leaving the remaining steps unchanged.

\begin{table}[ht]
\centering
\caption{Profit gap of the recommended orders in \% over epochs 21--30, standard error in parentheses.}
\label{tab:correct}\par\vspace{3pt}
\begin{tabular}{@{}lccc@{}}
\toprule
Case & Sequential & Bilevel (response map) & Bilevel (Algorithm~\ref{alg:tr})\\
\midrule
1 & 2.49 (0.64) & 2.47 (0.64) & 2.52 (0.65)\\
2 & 2.69 (0.48) & 2.77 (0.47) & 2.20 (0.44)\\
3 & 3.72 (0.50) & 3.82 (0.51) & 5.43 (0.64)\\
4 & 3.47 (0.47) & 3.17 (0.45) & 4.05 (0.52)\\
\bottomrule
\end{tabular}
\end{table}

In Case~1, no difference among the three methods in Table~\ref{tab:correct} exceeds 0.05 percentage points. In Cases~2--4, the differences are larger but do not exceed 1.71 percentage points, and the ranking varies across cases. By Proposition~\ref{prop:collapse}, the calibrated population parameter does not depend on the order within a fixed regime, so neither the kernel-weighted response map nor the local interpolation in Algorithm~\ref{alg:tr} has anything to learn beyond a constant. The remaining gaps of 2.20\% to 5.43\% reflect in part the cost of estimating the optimal order from at most 29 past observations. The one visible difference is in Case~3, where Algorithm~\ref{alg:tr} has a gap of 5.43\% against 3.72\% for the sequential method. A likely reason is that after the demand change it needs observations at two distinct orders before it can move, and with one observation per epoch this takes a few epochs. So Algorithm~\ref{alg:tr} can be somewhat slower to react to a change.

For systems that keep changing, Appendix~\ref{sec:exp-forgetting} runs the three methods on longer schedules, one change in 120 epochs and six changes at irregular intervals in 220 epochs, under seven forgetting rules. No fixed rule is best. Among the fixed windows the 15-epoch window has the smallest gap on both schedules, and a reset at a detected change is best for a single change but not for changes in quick succession. The rule matters more than the method: under a single change Algorithm~\ref{alg:tr} differs from the sequential method by less than half a percentage point for five of the seven rules, and under irregular changes it is worse with every rule, by 0.34 to 2.55 percentage points. How much history to keep is a question for any streaming calibration method, sequential or bilevel, and is separate from the bilevel question; \citet{surer2025camp} give a dynamic calibration framework for digital twins that uses conformal prediction and active learning.

\subsection{Misspecified digital twin, small budget}\label{sec:exp-small}
We run Case~5 with 20 observations per epoch at the epoch's order, 40 epochs (800 real observations), and 50 replications. The two bilevel methods explore: from the third epoch on, the order they implement is the order they recommend plus a perturbation. We therefore report two gaps. The gap of the \emph{recommended} orders measures what a method has learned. The gap of the \emph{implemented} orders measures the profit it earned while learning. For the sequential methods the two are the same.

\begin{table}[ht]
\centering
\caption{Misspecified twin with 800 real observations. Profit gap in percent over epochs 21--40, for the recommended and for the implemented orders, and mean recommended order over the last 10 epochs. Standard errors are in parentheses.}
\label{tab:small}\par\vspace{3pt}
\begin{tabular}{@{}lccc@{}}
\toprule
 & \multicolumn{2}{c}{\% Gap} & Mean recommended\\
\cmidrule(lr){2-3}
Method & recommended & implemented & order\\
\midrule
Sequential, all data & 27.98 (1.15) & 27.98 (1.15) & 0.1695 (0.0012)\\
Sequential, 5-epoch window & 19.98 (0.65) & 19.98 (0.65) & 0.1803 (0.0012)\\
Bilevel, global kernel response map & 8.09 (0.48) & 13.69 (0.66) & 0.1988 (0.0010)\\
Bilevel, pooled trust region & 1.09 (0.19) & 6.15 (0.32) & 0.2304 (0.0014)\\
\bottomrule
\end{tabular}
\end{table}

The windowed sequential method gives a mean order of 0.1803, close to the decision-stable order 0.1808, whose population gap is 18.30\%. The pooled trust-region variant of Section~\ref{sec:remarks} gives a mean recommended order of 0.2304, compared with the oracle order 0.2345. It fits the local response map by kernel-weighted calibration over all nearby implemented orders, with $\Delta_0$ set to 0.04, a fixed sample size of 20 observations per epoch, and a Gaussian perturbation with standard deviation 0.03 chosen by hand.

The price of this exploration shows when the methods are scored on the orders actually implemented. The pooled trust-region variant then loses 6.15\% over epochs 21--40, which is about five percentage points more than the gap of its recommended orders. It is still less than a third of the 19.98\% that the windowed sequential method loses. Over the whole run, epochs 2 to 40, the two methods lose 9.26\% and 20.44\%. So the bilevel variant earns more while it learns, and what it has learned is an order within about 1\% of the oracle profit.

Two settings of this experiment were fixed by hand, namely the omitted penalty $b=4$ and the perturbation $0.03$. To see how much the conclusions depend on them, Table~\ref{tab:sensitivity} varies each, with the seeds and all other settings of Table~\ref{tab:small}.

The penalty measures how wrong the digital twin is. With a nearly correct twin ($b=1$) the sequential method loses less than 2\%, and within 800 observations exploration costs more than it gains: 3.64\% against 1.73\% on the implemented orders. The two are about equal at $b=2$, and at $b=4$ the bilevel variant is clearly ahead. Its recommended order is the better one at every penalty in the table. At $b=6$ the sequential methods break down. The population loss is already 52.54\%, and with sampling error the calibrated selling price often falls below the calibrated salvage price or below the cost. The frozen twin then recommends an end of the order interval, where the expected profit is negative and the gap exceeds 100\%; with the five-epoch window this happens in 75\% of the epochs scored. The pooled variant has a median gap of 0.99\% at $b=6$, but 2 of its 50 runs fail in the same way, which gives the mean of 15.96\% and its large standard error.

The perturbation shows a trade-off between information and profit. A larger perturbation gives a better recommendation: the mean gap of the recommended orders falls from 13.78\% to 0.62\%, and the median from 9.41\% to 0.32\%, as the standard deviation goes from $0.005$ to $0.05$. A larger perturbation also costs more, and the gap of the implemented orders is smallest at $0.03$. With a perturbation of $0.02$ or less, one run of the 50 fails, which explains the large standard errors in those rows. Section~\ref{sec:design} returns to this trade-off.

\begin{table}[ht]
\centering
\caption{Sensitivity of the experiment of Table~\ref{tab:small} to the omitted penalty $b$ (top, perturbation $0.03$) and to the standard deviation of the perturbation (bottom, $b=4$). Profit gap in percent over epochs 21--40, 50 replications, standard errors in parentheses. The population column is the loss at the decision-stable order.}
\label{tab:sensitivity}\par\vspace{3pt}
\begin{tabular}{@{}lcccc@{}}
\toprule
 & Sequential loop, & Sequential, & \multicolumn{2}{c}{Bilevel, pooled trust region}\\
\cmidrule(lr){4-5}
 & population & 5-epoch window & recommended & implemented\\
\midrule
Penalty $b=1$ & 1.02 & 1.73 (0.13) & 0.32 (0.04) & 3.64 (0.17)\\
Penalty $b=2$ & 4.17 & 5.11 (0.26) & 0.62 (0.09) & 4.55 (0.21)\\
Penalty $b=4$ & 18.30 & 19.98 (0.65) & 1.09 (0.19) & 6.15 (0.32)\\
Penalty $b=6$ & 52.54 & 334.39 (18.92) & 15.96 (10.06) & 20.40 (8.82)\\
\midrule
Perturbation $0.005$ & & & 13.78 (4.42) & 13.81 (4.34)\\
Perturbation $0.01$ & & & 10.53 (4.46) & 10.90 (4.30)\\
Perturbation $0.02$ & & & 6.72 (4.50) & 8.67 (4.17)\\
Perturbation $0.03$ & & & 1.09 (0.19) & 6.15 (0.32)\\
Perturbation $0.05$ & & & 0.62 (0.11) & 14.56 (0.68)\\
\bottomrule
\end{tabular}
\end{table}

\subsection{Misspecified digital twin in a changing system}\label{sec:exp-small-changing}

We next consider a nonstationary system with a misspecified digital twin. The demand distribution and prices change over time, while the digital twin omits the stockout penalty $b=4$ throughout, as in Section~\ref{sec:exp-small}. We compare the sequential method and the two bilevel methods of Section~\ref{sec:exp-small} under the forgetting rules of Appendix~\ref{sec:exp-forgetting}. We consider two schedules: one change in demand and prices at epoch 20, and five changes at irregular intervals at epochs 5, 8, 20, 23 and 35. There are 20 observations per epoch, 40 epochs and 50 replications.

\begin{table}[htbp]
\centering
\caption{Misspecified twin with changes in demand and prices. Mean profit gap of recommended orders in percent over epochs 2--40, with standard errors in parentheses over 50 replications. Bilevel (RM) and Bilevel (TR) denote the global response-map method and the pooled trust-region method, respectively, as described in Section~\ref{sec:exp-small}.}
\label{tab:small-changing}\par\vspace{3pt}
\resizebox{\linewidth}{!}{%
\setlength{\tabcolsep}{4pt}
\begin{tabular}{@{}lcccccc@{}}
\toprule
& \multicolumn{3}{c}{One change} & \multicolumn{3}{c}{Five irregular changes}\\
\cmidrule(lr){2-4}\cmidrule(lr){5-7}
Forgetting rule & Sequential & Bilevel (RM) & Bilevel (TR) & Sequential & Bilevel (RM) & Bilevel (TR)\\
\midrule
Full history & 40.47 (1.14) & 18.76 (1.62) & 9.21 (0.44) & 48.88 (5.61) & 25.68 (0.58) & 24.53 (0.75)\\
Window of 5 epochs & 15.23 (0.41) & 10.95 (1.09) & 10.07 (0.36) & 27.18 (2.33) & 20.69 (0.52) & 21.71 (0.98)\\
Window of 15 epochs & 23.58 (0.66) & 14.49 (1.54) & 8.71 (0.43) & 39.83 (6.06) & 23.90 (0.65) & 25.32 (0.59)\\
Exponential, factor 0.7 & 23.07 (0.93) & 16.34 (1.91) & 17.62 (3.31) & 93.55 (8.46) & 23.27 (0.53) & 23.19 (1.32)\\
Exponential, factor 0.9 & 33.32 (1.02) & 20.40 (3.25) & 12.23 (0.51) & 64.69 (8.37) & 25.89 (0.54) & 26.58 (3.00)\\
Reset at a detected change & 23.51 (1.08) & 13.37 (1.58) & 7.66 (0.40) & 46.99 (5.71) & 25.00 (0.61) & 24.25 (0.77)\\
\bottomrule
\end{tabular}}
\end{table}

\begin{figure}[htbp]
\centering
\includegraphics[width=0.94\linewidth]{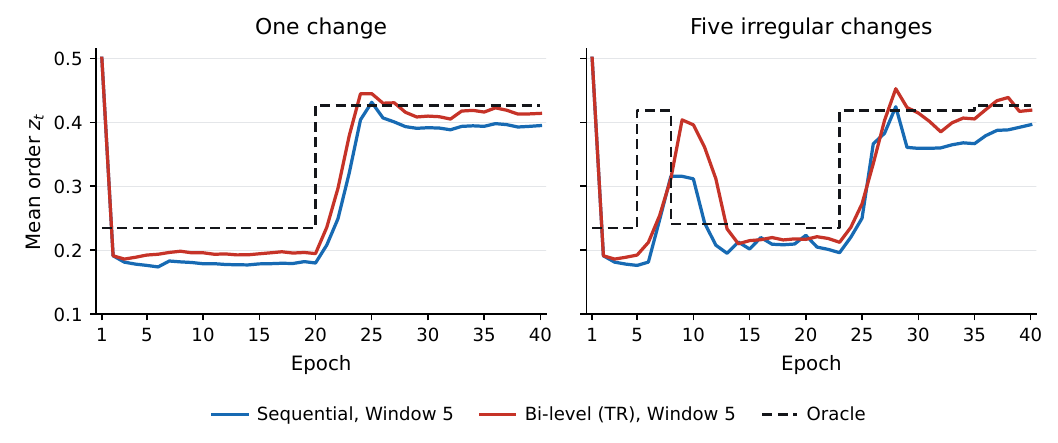}
\caption{Misspecified twin. Both methods use a five-epoch window. The solid lines show mean recommended orders over 50 replications, before perturbation for Bilevel (TR). The dashed line shows the oracle order. Left: one change at epoch 20. Right: five changes at irregular intervals.}
\label{fig:changing-window5}
\end{figure}

In Table~\ref{tab:small-changing}, both bilevel methods have smaller mean profit gaps than the sequential method under every forgetting rule on both schedules. Under a single change, Bilevel (TR) outperforms Bilevel (RM) under five of the six forgetting rules. Under irregular changes, neither bilevel method consistently outperforms the other. The choice of forgetting rule also matters. Figure~\ref{fig:changing-window5} compares the mean recommended orders of the sequential method and Bilevel (TR) when both use a five-epoch window. The changes at epochs 20 and 35 are less visible because only the prices change at these epochs, and the stockout penalty makes the oracle order less sensitive to these price changes.

Three remarks help in reading Table~\ref{tab:small-changing}. First, with five changes in 40 epochs none of the methods have time to settle, and every gap under the irregular schedule is above 20\%. Second, some gaps of the sequential method are very large and have large standard errors, for example 93.55 (8.46) with the factor 0.7. In these runs the loop does not settle. With a short effective memory the calibrated selling price falls below the calibrated salvage price or below the cost, and the frozen digital twin then recommends an end of the order interval, where the expected profit is negative. With the factor 0.7 this happens in 39\% of the epochs under the irregular schedule. Third, the gaps in the table are for recommended orders. Scored on the orders actually implemented, perturbation included, both bilevel methods still have smaller gaps than the sequential method under every forgetting rule on both schedules: for the pooled trust-region variant, 10.30\% to 19.86\% under one change and 22.90\% to 27.64\% under irregular changes.

\subsection{Algorithm~\ref{alg:tr} against twin-free trust regions}\label{sec:exp-tr}

We run four methods on Case~5 inside one trust-region loop with one sampling rule, so that only the model and the function estimate differ. The first is Algorithm~\ref{alg:tr} with two design orders, the incumbent and one at distance $\Delta$ (digital twin, linear). The second uses three design orders and quadratic interpolation of the calibrated parameter (digital twin, quadratic). The other two use the same two designs with the sample mean of profit as the function estimate and interpolation of those means as the model (twin-free, linear and quadratic). We set $\Delta_0=0.08$ and $\Delta_{\max}=0.16$, accept a candidate at $\rho\ge0.1$, expand the radius by 1.5 at $\rho\ge0.8$, and halve it on rejection. Sampling continues at a decision until the standard error of its function estimate is at most $5\Delta^2$, with at least 40 observations. The budget is 50,000 real observations and there are 30 replications. The implementation differs from Algorithm~\ref{alg:tr} as analyzed in four main ways: the rule uses the standard error of the function estimate, a fixed minimum sample size replaces the floor~\eqref{eq:floor}, there is no criticality step, and the observations of an order that is implemented again are reused.

\begin{table}[ht]
\centering
\caption{Misspecified twin. Profit gap of the last confirmed incumbent in percent, standard error in parentheses, 30 replications. A gap of 231.40\% corresponds to the starting order 0.5, whose expected profit is negative. The operating mean includes rejected and unfinished trials.}\label{tab:tr}\par\vspace{3pt}
\small\setlength{\tabcolsep}{4.5pt}\begin{tabular}{@{}lcccc@{}}
\toprule
 & \multicolumn{2}{c}{Digital twin} & \multicolumn{2}{c}{Twin-free}\\
\cmidrule(lr){2-3}\cmidrule(lr){4-5}
Real observations & linear & quadratic & linear & quadratic\\
\midrule
1,000 & 3.21 (1.00) & 1.50 (0.31) & 231.40 (0.00) & 231.40 (0.00)\\
2,000 & 2.94 (0.79) & 1.49 (0.31) & 148.43 (6.04) & 145.23 (5.33)\\
5,000 & 1.26 (0.31) & 0.67 (0.18) & 8.29 (2.33) & 1.73 (0.80)\\
10,000 & 0.85 (0.23) & 0.66 (0.18) & 1.75 (0.80) & 1.58 (0.75)\\
50,000 & 0.67 (0.22) & 0.21 (0.07) & 1.14 (0.37) & 0.43 (0.12)\\
\midrule
Operating mean & 2.51 (0.23) & 3.44 (0.14) & 14.52 (0.71) & 15.75 (0.54)\\
\bottomrule
\end{tabular}
\end{table}

Table~\ref{tab:tr} shows first that the digital twin methods move early. At the starting order, the digital twin explains almost all of the profit variance (Section~\ref{sec:contributes}), so the sampling rule is met with the minimum sample, whereas the twin-free methods need more than 1,000 observations to complete their first iteration because the profit variance there is large: none of their runs has left the starting order at 1,000 observations, and at 2,000 it is still there in 4 of 30 linear runs and 3 of 30 quadratic runs. As a result, the digital twin reduces the cost of learning. Recall that every observation is one epoch of real operation and that one iteration of the algorithm spans many epochs. Averaged over all 50,000 epochs, the digital twin methods lose 2.51\% and 3.44\%, and the twin-free methods 14.52\% and 15.75\%. The quadratic versions have the better incumbents and the worse operating means, which is consistent with their third design order (one more order away from the incumbent is implemented in every iteration).

With a large budget, however, the incumbents are close: at 50,000 observations the linear twin method and the quadratic twin-free method have mean gaps of 0.67\% and 0.43\%, respectively (standard errors 0.22 and 0.12 percentage points). This is because the twin's advantage at a fixed order $z$ (Appendix~\ref{sec:exp-checks}) is in variance, and it is largest where the digital twin fits well. We also observe that quadratic interpolation of the parameter helps. At 1,000 observations the mean gap falls from 3.21\% with linear interpolation to 1.50\% with quadratic interpolation, and the quadratic twin has the smallest final mean gap (0.21\%); the worst of its 30 runs ended 2.17\% from the optimum, compared with 5.74\% for the linear twin's worst run.

Two implementation choices deserve a comment. First, the minimum sample size matters. With a minimum of 10 observations, 2 of 30 linear and 3 of 30 quadratic twin runs ended more than 5\% from the optimum, while with a minimum of 40 the corresponding counts were 1 and 0. The residual variance of a two-parameter fit can be badly underestimated from 10 points, allowing the algorithm to accept steps that reduce expected profit; the floor~\eqref{eq:floor} of the sampling rule exists for this reason. Second, the analyzed algorithm is conservative. The pooled variant of Section~\ref{sec:exp-small} averaged a 1.09\% gap over epochs 21--40 with 800 observations, with an initial radius of 0.04 and 20 observations per epoch, whereas Algorithm~\ref{alg:tr} with linear interpolation needed several thousand observations to bring the mean incumbent gap below 1\% (0.85\% at 10,000), in part because it samples separately at each design order and samples at the rate $\Delta^{-4}$ for fixed residual variance (Section~\ref{sec:alg}). For this reason, we space the later checkpoints farther apart.

\section{Discussion}\label{sec:discussion}

\subsection{Decisions are experiments}\label{sec:design}

With limited data, how well the parameter is learned depends on which decisions were implemented. The information matrix of calibration at $z$,
\begin{equation}\label{eq:info}
  I_h(z)=\EX\big[\nabla_\theta h(X,z,\theta)\,\nabla_\theta h(X,z,\theta)^{\T}\big],
\end{equation}
governs the precision of the calibration estimate after $n$ observations at $z$, and it is the same matrix that is inverted in the hypergradient. In the newsvendor it is nearly singular for small orders. Algorithm~\ref{alg:tr} varies the implemented decisions through its design set, which is a simple space-filling choice inside the trust region. Choosing the design to trade profit against information, in the spirit of optimal experimental design, is open. Even a correct twin has this design problem, although it has no bilevel problem. Table~\ref{tab:sensitivity} shows the trade-off in its simplest form: a larger perturbation of the implemented orders improved the recommendation and lowered the profit earned, and the best balance was at an intermediate value that we found by hand.

A related practical question is how to tell whether the misspecification matters for the decision. Data collected at one decision cannot show that the sequential loop has settled at a poor decision (Section~\ref{sec:newsvendor}). Data collected at two decisions can. With a correct digital twin the calibrated parameter is the same at every decision (Proposition~\ref{prop:collapse}), so the calibration estimates at two design decisions differ only by their sampling error, and the interpolated Jacobian $J_k$ is of the order of that error (Corollary~\ref{cor:correct}). A difference between the two estimates that is large relative to their standard errors~\eqref{eq:se} therefore signals that the best-fitting parameter moves with the decision. This is the case in which the bilevel treatment has something to gain. In the newsvendor the population calibrated prices at the orders $0.1808$ and $0.2208$ are $(7.31,2.49)$ and $(7.93,1.90)$. The first iteration of Algorithm~\ref{alg:tr} produces these two estimates at no extra cost. We have not studied the power of such a test.

\subsection{The real system offers no common random numbers}\label{sec:nocrn}

A simulation optimizer compares two decisions on the same random inputs, and common random numbers improve the sample complexity of adaptive-sampling trust-region methods \citep{ha2025complexity}. The real system does not allow this. Each epoch has its own demand, and two orders are never tried on the same demand. Three features of this paper follow from this one fact. The sampling rule~\eqref{eq:sampling} compares the standard error with $\Delta_k^2$ and not with $\Delta_k$, so that sample sizes grow like $\Delta_k^{-4}$. The analyzed algorithm needs several thousand observations to bring the gap below 1\% (Section~\ref{sec:exp-tr}). And the digital twin earns its place as a variance-reduction device. The pooled digital twin objective~\eqref{eq:fhat} is evaluated at every decision on the same inputs, so common random numbers are recovered on the digital twin side, and the calibrated digital twin removes from the function estimate the share $R^2$ of the output variance that it explains (Proposition~\ref{prop:cv}). What is left is the residual variance, which only more real observations reduce. Whether post-stratifying the real observations on the observed inputs can reduce it further is a question we leave open.

\subsection{Extensions}\label{sec:extensions}

Several extensions are left for future work. Two neighboring formulations couple calibration and decision differently: a robust one, which calibrates a single parameter for the worst decision within a radius of the decision in force, and a constrained one, which maximizes the digital twin objective over the decision and the parameter jointly, subject to a bound on the calibration error; both lead to saddle problems \citep{lin2025two,zheng2023universal,shugart2026negative,jin2026minmax}. Calibrating a parameter per input, $\ths(z,x)$, is the right model when the best-fitting parameter varies across operating regimes of $X$, and it needs identifiability input by input. For a stochastic digital twin, whose mean must itself be estimated, the calibration loss needs nested simulation or the root-finding criterion of Section~\ref{sec:consistency}, which is mean-consistent by construction. For high-dimensional decisions the design needs $d+1$ decisions per iteration and the Jacobian estimate has $p\times d$ entries; structure in the response map or models in random subspaces \citep{shashaani2026partII,dzahini2026sample} are natural remedies.

\subsection{Limitations}\label{sec:limitations}

\begin{itemize}
  \item The decision is static within an epoch and the input is exogenous. Systems with state, where today's decision changes tomorrow's input law, need a dynamic formulation.
  
  \item The method must implement decisions other than the current best. A deployment has to accept that. In the experiment of Section~\ref{sec:exp-small} this exploration cost about five percentage points of the oracle profit, and within 800 observations it paid for itself only when the misspecification was large enough (Table~\ref{tab:sensitivity}).
  
  \item The convergence result assumes that calibration and the pooled digital twin objective are accurate from some iteration on (Assumptions~\ref{A4} and~\ref{A5}). The first is proved only for digital twins that are linear in the parameter, with bounded regressors and light-tailed residuals. The second is proved only for the stationary smoothed newsvendor under the sampling floor~\eqref{eq:floor} and the stated radius updates. See Appendix~\ref{app:accurate} for both proofs. Extending the first to digital twins that are not linear in the parameter needs a local version of Lemma~\ref{lem:linear} around $\ths(z)$, and extending the second needs a uniform bound for the pooled objective at a random sample size for other digital twins; we leave both for future work. The result is also restricted to stationary systems and to digital twins that are smooth in the decision. It does not cover the pooled variant of Section~\ref{sec:remarks}, which reuses observations across iterations and is excluded by~\ref{A1}, although that variant performs best with a small budget.

  \item The experiments use a one-dimensional decision and a twin with two parameters. They do not cover observation noise in the correct-twin cases, or a twin that is nearly correct, where part~(a) of Proposition~\ref{prop:cv} predicts a bias advantage as well. The small-budget results also depend on a perturbation size that we set by hand (Table~\ref{tab:sensitivity}).
  
  \item Without mean consistency the bilevel solution has no guarantee of improving on the sequential one. And with a strongly misspecified digital twin the sequential loop itself need not settle (Section~\ref{sec:newsvendor}).
  \end{itemize}

Looking ahead, calibration and decision-making are usually studied apart, and the results above suggest treating them as one problem whenever a model is recalibrated on data that its own recommendations generate, as in inventory and pricing, wind-farm control, and maintenance planning. The bilevel view also gives a place to questions that the sequential view cannot pose: which decisions to implement for the sake of calibration, how much misspecification a decision can tolerate, and when a calibrated digital twin can be trusted away from the decisions at which it was fitted.

\section{Conclusion}\label{sec:conclusion}

Calibrating a digital twin and optimizing with it are coupled through the data, because outputs are generated under decisions the digital twin recommended. Writing the coupling as a bilevel problem makes three things precise. A correct twin needs no integration beyond scoring each record at its own decision. A wrong digital twin run sequentially settles at a decision where it fits its own data and recommends no change, and the distance to the best decision is governed by how differently the digital twin and the system respond to the decision. A twin calibrated by a mean-consistent criterion at each candidate decision evaluates decisions without bias even when it is wrong, so the bilevel solution is the oracle decision. Computing that solution requires implementing decisions other than the current best, because the lower level of this bilevel problem can be sampled only on the real system. A trust-region method with adaptive sampling does this at a controlled cost, with the digital twin serving as the model and as a control variate. In the newsvendor experiments, exploration cost about five percentage points of profit with a small budget, and it paid off when the misspecification was large enough to matter. The main open problems are the accuracy of calibration and of the pooled digital twin objective for general digital twins, the complexity in real observations, the use of all past decisions in the model, and the design of the implemented decisions.

\section*{Acknowledgements} This research was partially supported by National Science Foundation Grants CMMI-2226347 and OAC-2410949, and the Office of Naval Research Grant N000142412398.

\section*{Declaration of generative AI use}
During the preparation of this manuscript, the authors used OpenAI ChatGPT (GPT-6.3) and Anthropic Claude (Opus 5) to assist with scientific writing, mathematical verification, and the implementation of numerical experiments. The authors reviewed and validated the AI-assisted content and take full responsibility for the accuracy and integrity of the manuscript.




\bibliographystyle{apalike}
\bibliography{refs}

\appendix
\section{Proofs for Section~\ref{sec:structure}}\label{app:proofs}

Throughout this appendix the loss is squared error, $\ell(a,y)=\tfrac12(a-y)^2$, the input $X$ is exogenous, so that expectations over $X$ do not depend on $z$, second moments are finite, and $$\delta(x,z,\theta):=h(x,z,\theta)-\hs(x,z).$$ 

\subsection{The decomposition~\texorpdfstring{\eqref{eq:gsq}}{of the squared loss}}\label{app:gsq}

Fix $z$, $\theta$ and an input value $x$. Given $X=x$ and the decision $z$, the output $Y$ has mean $\hs(x,z)$ and variance $\Var(Y\mid X=x,z)$. Expanding the square around $\hs(x,z)$,
\[ \big(h(x,z,\theta)-Y\big)^2=\delta(x,z,\theta)^2+2\,\delta(x,z,\theta)\,\big(\hs(x,z)-Y\big)+\big(\hs(x,z)-Y\big)^2 . \]
Take the conditional expectation given $X=x$. The middle term vanishes because $\E[Y\mid X=x,z]=\hs(x,z)$, and the last term becomes $\Var(Y\mid X=x,z)$:
\[ \E_{Y\mid X=x,z}\big[\big(h(x,z,\theta)-Y\big)^2\big]=\delta(x,z,\theta)^2+\Var(Y\mid X=x,z) . \]
Taking the expectation over $X$ and multiplying by $\tfrac12$ gives~\eqref{eq:gsq}, which we write as
\begin{equation}\label{eq:gdecomp}
  g(z,\theta)=\tfrac12\,\EX\big[\delta(X,z,\theta)^2\big]+g_0(z),\qquad g_0(z):=\tfrac12\,\EX\big[\Var(Y\mid X,z)\big] .
\end{equation}
The term $g_0(z)$ does not depend on $\theta$.

\subsection{Proof of Proposition~\ref{prop:collapse}}

\emph{Step 1: $\theta_0$ is a minimizer.} Fix $z\in\cZ$. Correct specification means $\delta(x,z,\theta_0)=0$ for all $x$, so~\eqref{eq:gdecomp} gives $g(z,\theta_0)=g_0(z)$. For every other $\theta$ the first term of~\eqref{eq:gdecomp} is nonnegative, so $g(z,\theta)\ge g_0(z)=g(z,\theta_0)$. Hence $\theta_0$ minimizes $g(z,\cdot)$.

\emph{Step 2: $\phi=\fs$.} Fix $z\in\cZ$ and let $\theta'$ be any minimizer of $g(z,\cdot)$. By Step~1, $g(z,\theta')=g(z,\theta_0)=g_0(z)$, so~\eqref{eq:gdecomp} gives $\EX[\delta(X,z,\theta')^2]=0$. Hence $h(X,z,\theta')=\hs(X,z)$ with probability one, and
\[ f(z,\theta')=\EX\big[h(X,z,\theta')\big]=\EX\big[\hs(X,z)\big]=\fs(z) . \]
Taking $\theta'=\ths(z)$ gives $\phi(z)=f(z,\ths(z))=\fs(z)$. This holds for every $z\in\cZ$, so $\phi$ and $\fs$ have the same maximizers over $\cZ$: the decision-optimal points are the oracle decisions.

\emph{Step 3: the response map.} If $\theta_0$ is the unique minimizer of $g(z,\cdot)$, then $\ths(z)=\theta_0$ by the definition~\eqref{eq:g} of $\ths(z)$. On the interior of the set of such decisions, $\ths$ is constant, so $\Dth(z)=0$.

\emph{Step 4: the oracle decision is decision-stable.} Correct specification holds for all $z$, so $$f(z',\theta_0)=\EX[h(X,z',\theta_0)]=\EX[\hs(X,z')]=\fs(z')$$ for every $z'\in\cZ$. Let $\zs$ be an oracle decision at which $\theta_0$ is the unique minimizer. By Step~3, $\ths(\zs)=\theta_0$, so
\[ \argmax_{z'\in\cZ}f\big(z',\ths(\zs)\big)=\argmax_{z'\in\cZ}f(z',\theta_0)=\argmax_{z'\in\cZ}\fs(z')\ni\zs . \]
This is the definition~\eqref{eq:zs} of a decision-stable point with $\zS=\zs$. \qed

\subsection{Anatomy of the cross-derivative}\label{app:anatomy}

\begin{proposition}[Anatomy of the cross-derivative]\label{prop:anatomy}
Suppose that for every $x$, $h$ is differentiable in $\theta$
and $h$, $\hs$ and $\nabla_\theta h$ are differentiable in $z$
in a neighborhood of $(z,\theta)$.
Assume that a single integrable function of $X$ bounds the
norms of $\delta\,\nabla_\theta h$, $\delta\,\nabla^2_{\theta z}h$
and $\nabla_\theta h\,(\nabla_z\delta)^{\T}$ throughout this
neighbourhood. Then
\begin{equation}\label{eq:cross}
  \nabla^2_{\theta z}\,g(z,\theta)
  =\EX\big[\nabla^2_{\theta z}h(X,z,\theta)\;
  \delta(X,z,\theta)\big]
  +\EX\Big[\nabla_\theta h(X,z,\theta)\,
  \underbrace{\nabla_z\delta(X,z,\theta)^{\T}}
  _{(\nabla_z h-\nabla_z\hs)^{\T}}\Big].
\end{equation}
\end{proposition}


\paragraph{Proof.}
Here $\nabla^2_{\theta z}h\in\R^{p\times d}$ is the Jacobian
of $\nabla_\theta h$ with respect to $z$.

\emph{Step 1: the gradient in $\theta$.}
Fix $x$. Since $\hs$ does not depend on $\theta$,
$\nabla_\theta\delta(x,z,\theta)=\nabla_\theta h(x,z,\theta)$,
so
\[
 \nabla_\theta\big[\tfrac12\,\delta(x,z,\theta)^2\big]
 =\delta(x,z,\theta)\,\nabla_\theta h(x,z,\theta).
\]
By the first bound in the condition and dominated convergence,
the gradient can be taken inside the expectation
in~\eqref{eq:gdecomp}. Since $g_0$ does not depend on $\theta$,
\[
 \nabla_\theta g(z,\theta)
 =\EX\big[\nabla_\theta h(X,z,\theta)\,\delta(X,z,\theta)\big].
\]

\emph{Step 2: the derivative in $z$.}
Fix $x$. By the product rule, the derivative of the vector
$\nabla_\theta h(x,z,\theta)\,\delta(x,z,\theta)\in\R^p$
with respect to the coordinate $z_j$ is
$\partial_{z_j}\nabla_\theta h\,\delta
+\nabla_\theta h\,\partial_{z_j}\delta$.
Collecting the $d$ coordinates as columns, its Jacobian
with respect to $z$ is the $p\times d$ matrix
\[
 \nabla^2_{\theta z}h(x,z,\theta)\,\delta(x,z,\theta)
 +\nabla_\theta h(x,z,\theta)\,
 \nabla_z\delta(x,z,\theta)^{\T},
 \qquad
 \nabla_z\delta(x,z,\theta)
 =\nabla_z h(x,z,\theta)-\nabla_z\hs(x,z).
\]
By the remaining two bounds in the condition
and dominated convergence, the derivative can be taken inside
the expectation of Step~1, which gives~\eqref{eq:cross}.
\qed

For the smoothed newsvendor, $\nabla_\theta h=(q_\tau,z-q_\tau)^{\T}$ and $\nabla^2_{\theta z}h=(\partial_z q_\tau,1-\partial_z q_\tau)^{\T}$.
Since $0\le q_\tau\le z$ and $0\le\partial_z q_\tau\le1$, it follows from~\eqref{eq:nv} and~\eqref{eq:nvreal} that all three norms are locally bounded by $C(1+X)$ for some $C>0$. Thus, the required domination condition holds for any demand distribution with a finite first moment.

\subsection{Proof of Proposition~\ref{prop:consistency}}

By definition $\phi(z)=f(z,\ths(z))$. Under mean consistency this equals $\fs(z)$ for every $z\in\cZ$, so $\phi=\fs$ on $\cZ$ and the two functions have the same maximizers. It remains to show mean consistency in the two cases. In both, note that
\begin{equation}\label{eq:meandelta}
  f(z,\theta)-\fs(z)=\EX\big[h(X,z,\theta)\big]-\EX\big[\hs(X,z)\big]=\EX\big[\delta(X,z,\theta)\big] .
\end{equation}

\emph{Case (a).} Since $\ths(z)$ is a minimizer of $g(z,\cdot)$ in the interior of $\Theta$, $\nabla_\theta g(z,\ths(z))=0$. By Step~1 of the proof of Proposition~\ref{prop:anatomy},
\[ \EX\big[\nabla_\theta h\big(X,z,\ths(z)\big)\,\delta\big(X,z,\ths(z)\big)\big]=0 . \]
Take the inner product of this vector with $u(z)$. Since $\nabla_\theta h(x,z,\theta)^{\T}u(z)=1$ for all $x$ and $\theta$,
\[ 0=\EX\big[u(z)^{\T}\nabla_\theta h\big(X,z,\ths(z)\big)\,\delta\big(X,z,\ths(z)\big)\big]=\EX\big[\delta\big(X,z,\ths(z)\big)\big] . \]
By~\eqref{eq:meandelta} this is $f(z,\ths(z))=\fs(z)$.

\emph{Case (b).} Here $\ths(z)$ denotes the parameter that calibration returns, and it satisfies $\EX\big[\EYX[h(X,z,\ths(z))-Y]\big]=0$. Since $\EYX[Y]=\hs(X,z)$, the left side is $\EX[\delta(X,z,\ths(z))]$, and~\eqref{eq:meandelta} gives $f(z,\ths(z))=\fs(z)$. \qed

\subsection{How far the stable point can be}\label{app:distance}

Let $T(z)=\argmax_{z'\in\cZ} f\big(z',\ths(z)\big)$ be the population calibrate-then-optimize map, assumed single-valued.

\begin{proposition}\label{prop:distance}
Suppose $\ths(\cdot)$ is $\kappa_{L\theta}$-Lipschitz and the map $\theta\mapsto\argmax_{z} f(z,\theta)$ is $\kappa_{Lz}$-Lipschitz, with $\kappa_{L\theta} \kappa_{Lz}<1$. Then $T$ has a unique fixed point $\zS$ and the loop converges to it linearly. If $\theta^\dagger$ is a parameter for which the frozen twin would choose $\zB$, then
\begin{equation}\label{eq:distance}
  \norm{\zS-\zB}\;\le\;\frac{\kappa_{Lz}}{1-\kappa_{L\theta} \kappa_{Lz}}\,\big\lVert\ths(\zB)-\theta^\dagger\big\rVert .
\end{equation}
\end{proposition}

The stable and optimal decisions are close when the parameter calibrated at $\zB$ is close to one that would make the frozen twin choose $\zB$. By Proposition~\ref{prop:anatomy}, $\kappa_{L\theta}$ is small when the sensitivity mismatch is small.

\paragraph{Proof.} Write $\pi(\theta)=\argmax_{z\in\cZ}f(z,\theta)$ for the decision that the digital twin frozen at $\theta$ chooses. By assumption $\pi$ is single-valued and $\kappa_{Lz}$-Lipschitz, and $T(z)=\pi(\ths(z))$.

\emph{Step 1: contraction.} For $z,z'\in\cZ$,
\[ \norm{T(z)-T(z')}=\norm{\pi(\ths(z))-\pi(\ths(z'))}\le\kappa_{Lz}\,\norm{\ths(z)-\ths(z')}\le\kappa_{Lz}\,\kappa_{L\theta}\,\norm{z-z'} . \]
Since $\kappa_{Lz}\kappa_{L\theta}<1$, $T$ is a contraction of the compact set $\cZ$ into itself. By Banach's fixed-point theorem $T$ has a unique fixed point, and the iterates $z_t=T(z_{t-1})$ of the loop~\eqref{eq:seq} satisfy $$\norm{z_t-z^\circ}\le(\kappa_{Lz}\kappa_{L\theta})^t\,\norm{z_0-z^\circ},$$ where $z^\circ$ is the fixed point. A fixed point of $T$ is a decision $z$ with $z=\argmax_{z'}f(z',\ths(z))$, which is the definition~\eqref{eq:zs}. So the fixed point is $\zS$.

\emph{Step 2: the bound.} By Step~1, $\zS=\pi(\ths(\zS))$. By the definition of $\theta^\dagger$, $\zB=\pi(\theta^\dagger)$. Hence, by the triangle inequality,
\[
\begin{aligned}
\norm{\zS-\zB}&\le\kappa_{Lz}\,\norm{\ths(\zS)-\theta^\dagger}\le\kappa_{Lz}\,\norm{\ths(\zS)-\ths(\zB)}+\kappa_{Lz}\,\norm{\ths(\zB)-\theta^\dagger}\\
&\le\kappa_{Lz}\,\kappa_{L\theta}\,\norm{\zS-\zB}+\kappa_{Lz}\,\norm{\ths(\zB)-\theta^\dagger} .
\end{aligned}
\]
Moving the first term on the right to the left and dividing by $1-\kappa_{Lz}\kappa_{L\theta}>0$ gives~\eqref{eq:distance}. \qed

\subsection{Newsvendor facts}\label{app:nv}

Demand is nonnegative and $z>\tau>0$.
The regressors are
$\alpha_1(x,z)=(q_\tau(x,z),\,
z-q_\tau(x,z))^{\T}$ and the offset is
$\alpha_0(x,z)=-c\,z$.

\emph{The regressors sum to the order.}
For every $x$, the sum of the quantities sold and left
unsold equals the order quantity,
\[
 q_\tau(x,z)+(z-q_\tau(x,z))=z.
\]
So with $u(z)=(1/z,\,1/z)^{\T}$,
\[
 \alpha_1(x,z)^{\T}u(z)
  =\frac{q_\tau(x,z)}{z}
 +\frac{z-q_\tau(x,z)}{z}
 =1.
\]
Thus, the condition in Proposition~\ref{prop:consistency}(a)
is satisfied.

\emph{The regressors are bounded.}
Since both the quantities sold and left unsold are
nonnegative and sum to the order quantity,
\[
 \norm{\alpha_1(x,z)}^2
 =q_\tau(x,z)^2+(z-q_\tau(x,z))^2
 \le(q_\tau(x,z)+(z-q_\tau(x,z)))^2
 =z^2.
\]
So $\norm{\alpha_1(x,z)}\le z$.
Since $\cZ$ is compact, the regressors are uniformly
bounded over all $x$ and $z\in\cZ$, satisfying
condition~(ii) of Appendix~\ref{app:accurate}.

\emph{Identifiability.}
Write $q=q_\tau(X,z)$.
The second diagonal entry of
\[
 \Ih(z)=\EX[\alpha_1(X,z)\,\alpha_1(X,z)^{\T}]
  =\begin{pmatrix}
  \EX[q^2] & \EX[q(z-q)]\\
  \EX[q(z-q)] & \EX[(z-q)^2]
 \end{pmatrix}
\]
is $\EX[(z-q)^2]$, which is zero if
and only if $\PP(X<z+\tau)=0$.
In this case, all inventory is sold almost surely,
and the salvage price cannot be identified. Since the two regressors sum to $z$, the sample information
matrix is rank deficient if and only if all observations
yield the same quantity sold. Sales increase strictly
with demand up to $x=z+\tau$ and are constant thereafter.
With $n$ independent observations
at $z$ and a continuous demand distribution $\PP_X$,
the probability of rank deficiency is
therefore equal to the probability that all observations
satisfy $x\ge z+\tau$, namely
$(1-\PP_X(z+\tau))^n$.

At the population level,
\[
\begin{aligned}
 \det(\Ih(z))
 =\EX[q^2]\EX[(z-q)^2]-(\EX[q(z-q)])^2
 =z^2\big(\EX[q^2]-(\EX[q])^2\big)
 =z^2\Var(q)>0,
\end{aligned}
\]
since sales have positive variance under either Weibull
demand distribution considered in Section~\ref{sec:cases}.
By continuity of $\Ih(z)$ and compactness of $\cZ$,
\[
 \inf_{z\in\cZ}\lambda_{\min}(\Ih(z))>0,
\]
which establishes the uniform strong convexity condition
in \ref{A3}.

\emph{Oracle order with a stockout penalty.}
Write $m_\tau(z)=\EX[q_\tau(X,z)]$.
The true objective is
\[
 \fs(z)=  (s-v+b)m_\tau(z)+(v-c)z-b\EX[X].
\]
Since $q_\tau(x,z)=(2\tau)^{-1}
\int_{z-\tau}^{z+\tau}\min(x,u)\,du$, we have
\[
  m_\tau'(z)=\frac1{2\tau}
 \int_{z-\tau}^{z+\tau}(1-\PP_X(u))\,du
 \quad\Longrightarrow\quad
 \frac{d}{dz}\fs(z)
 =(s-v+b)m_\tau'(z)+v-c.
\]
For $s+b>v$ this is nonincreasing in $z$, so $\fs$
is concave and its interior maximizer solves
\[
 (s-v+b)m_\tau'(\zs)=c-v.
\]
As $\tau\downarrow0$, we recover the classical
critical fractile formula
$\PP_X(\zs)=(s-c+b)/(s-v+b)$.
For the Weibull distribution with
shape $k$ and coefficient $a$,
\[
 \PP_X(x)=1-\exp(-ax^k),\qquad x\ge0.
\]

\emph{Smoothness.}
We show that the smoothed newsvendor satisfies the
smoothness conditions in \ref{A2} and \ref{A3}.
The derivative of the sales function is
\[
 \partial_z q_\tau(x,z)=
 \begin{cases}
  1, & x\ge z+\tau,\\
  \dfrac{x-z+\tau}{2\tau}, & |x-z|<\tau,\\
  0, & x\le z-\tau .
 \end{cases}
\]
This derivative is continuous and $1/(2\tau)$-Lipschitz.
Thus, by~\eqref{eq:nv} and compactness of $\cZ$ and $\Theta$,
$\nabla f$ is Lipschitz and $\nabla_\theta f$ is bounded,
as required by \ref{A2}.

Moreover, for $x\ne z\pm\tau$,
\[
 \partial_z^2q_\tau(x,z)
 =-\frac{1}{2\tau}\mathbf{1}_{\{|x-z|<\tau\}}.
\]
Since $X$ has a continuous distribution,
$\PP(X=z\pm\tau)=0$ for every $z$.
By~\eqref{eq:nv} and~\eqref{eq:nvreal}, the first and
second derivatives of the squared loss, wherever they
exist, are uniformly bounded by $\kappa(1+X)$ for some
constant $\kappa>0$. The same bound holds for the
difference quotients of the first derivatives, increasing
$\kappa$ if necessary. Since $\EX[X]<\infty$ and the
second derivatives are almost surely continuous at each
fixed $(z,\theta)$, dominated convergence gives $g\in C^2$.

Finally, since $q_\tau$ and $\partial_z q_\tau$ are
Lipschitz in $z$, the integrands defining
$\nabla^2_{\theta\theta}g$ and $\nabla^2_{\theta z}g$
are Lipschitz in $(z,\theta)$ with Lipschitz constants
bounded by $\kappa(1+X)$, by~\eqref{eq:nv}, \eqref{eq:nvreal}
and~\eqref{eq:cross}. Taking expectations establishes
the Lipschitz conditions in \ref{A3}.

\section{Proof of Theorem~\ref{thm:main}}\label{app:convergence}

This appendix proves Theorem~\ref{thm:main} under Assumptions~\ref{A1} to~\ref{A6} of Section~\ref{sec:assumptions}. The response map is smooth (Lemma~\ref{lem:smooth}). On the accuracy events of \ref{A4} and \ref{A5}, the digital twin with the interpolated parameter is a fully linear model of $\phi$ (Lemma~\ref{lem:fl}). The rest is the trust-region argument (Lemmas~\ref{lem:est} to~\ref{lem:radiusLB}).

\subsection{The response map is smooth}\label{sec:smooth}

\begin{lemma}\label{lem:smooth}
Under \ref{A2} and \ref{A3}, $\ths$ is continuously differentiable on $\cZ$ with Jacobian~\eqref{eq:ift}, and $\phi$ is continuously differentiable on $\cZ$ with gradient~\eqref{eq:hypergrad}. Let $\kLth:=\sup_{z\in\cZ}\norm{\Dth(z)}$, let $\kLD$ be the smallest Lipschitz constant of $\Dth$ on $\cZ$, and let $\kLphi$ be the smallest Lipschitz constant of $\nabla\phi$ on $\cZ$. Then $\ths$ is $\kLth$-Lipschitz on $\cZ$ and
\begin{equation}\label{eq:smooth}
  \kLth\le\frac1\mu\,\sup_{z\in\cZ}\big\lVert\nabla^2_{\theta z}g\big(z,\ths(z)\big)\big\rVert,\qquad \kLD\le\frac{\kLb}{\mu}\,(1+\kLth)^2,\qquad \kLphi\le\kLa\,(1+\kLth)^2+\kug\,\kLD .
\end{equation}
\end{lemma}

\begin{proof}
Write $g_{\theta\theta}(z)=\nabla^2_{\theta\theta}g(z,\ths(z))\in\R^{p\times p}$ and $g_{\theta z}(z)=\nabla^2_{\theta z}g(z,\ths(z))\in\R^{p\times d}$.

\emph{Step 1: $\ths$ is continuously differentiable.} Fix $z$. Because $\ths(z)$ is a minimizer of $g(z,\cdot)$ in the interior of $\Theta$,
\[ \nabla_\theta g\big(z,\ths(z)\big)=0 . \]
Because $g(z,\cdot)$ is $\mu$-strongly convex, $\nabla^2_{\theta\theta}g(z,\theta)\succeq\mu\,\sI_p$ for every $\theta$. So $g_{\theta\theta}(z)$ is invertible and
\[ \norm{g_{\theta\theta}(z)^{-1}}\le\frac1\mu . \]
The map $(z,\theta)\mapsto\nabla_\theta g(z,\theta)$ is continuously differentiable because $g$ is twice continuously differentiable. The implicit function theorem gives a neighborhood of $z$ and a continuously differentiable map $\vartheta$ on it with $\vartheta(z)=\ths(z)$ and $\nabla_\theta g(z',\vartheta(z'))=0$ for every $z'$ in the neighborhood. By continuity, $\vartheta(z')\in\cB(\ths(z);r_\Theta)\subset\Theta$ for $z'$ close to $z$. A strongly convex function has at most one stationary point in the convex set $\Theta$, and that point is its minimizer. Hence $\vartheta(z')=\ths(z')$ for $z'$ close to $z$, and $\ths$ is continuously differentiable near $z$. Differentiating the identity $\nabla_\theta g(z,\ths(z))=0$ with respect to $z$ gives
\[ g_{\theta\theta}(z)\,\Dth(z)+g_{\theta z}(z)=0,\qquad\text{that is,}\qquad\Dth(z)=-g_{\theta\theta}(z)^{-1}\,g_{\theta z}(z), \]
which is~\eqref{eq:ift}.

\emph{Step 2: the first bound.} From the last display and $\norm{g_{\theta\theta}(z)^{-1}}\le1/\mu$,
\[ \norm{\Dth(z)}\le\frac1\mu\,\norm{g_{\theta z}(z)}\qquad\text{for every }z\in\cZ . \]
Taking the supremum over $z$ gives the first bound in~\eqref{eq:smooth}. The supremum is finite because $\nabla^2_{\theta z}g$ is continuous on the compact set $\cZ\times\Theta$. For $z,z'\in\cZ$ the segment between them lies in the convex set $\cZ$, so
\[ \ths(z')-\ths(z)=\int_0^1\Dth\big(z+a(z'-z)\big)\,(z'-z)\,da,\qquad\text{hence}\qquad\norm{\ths(z')-\ths(z)}\le\kLth\,\norm{z'-z} . \]

\emph{Step 3: the second bound.} Fix $z,z'\in\cZ$. By Step~2,
\[ \big\lVert\big(z',\ths(z')\big)-\big(z,\ths(z)\big)\big\rVert\le\norm{z'-z}+\norm{\ths(z')-\ths(z)}\le(1+\kLth)\,\norm{z'-z} . \]
By \ref{A3} the matrices $\nabla^2_{\theta\theta}g$ and $\nabla^2_{\theta z}g$ are $\kLb$-Lipschitz, so
\[ \norm{g_{\theta\theta}(z')-g_{\theta\theta}(z)}\le\kLb\,(1+\kLth)\,\norm{z'-z},\qquad\norm{g_{\theta z}(z')-g_{\theta z}(z)}\le\kLb\,(1+\kLth)\,\norm{z'-z} . \]
Using $\Dth=-g_{\theta\theta}^{-1}g_{\theta z}$ at $z$ and at $z'$, and since $$g_{\theta\theta}(z')^{-1}-g_{\theta\theta}(z)^{-1}=g_{\theta\theta}(z)^{-1}\big[g_{\theta\theta}(z)-g_{\theta\theta}(z')\big]g_{\theta\theta}(z')^{-1},$$ we get 
\[
\begin{aligned}
\Dth(z')-\Dth(z)&=-g_{\theta\theta}(z)^{-1}\big[g_{\theta z}(z')-g_{\theta z}(z)\big]-\big[g_{\theta\theta}(z')^{-1}-g_{\theta\theta}(z)^{-1}\big]\,g_{\theta z}(z')\\
&=-g_{\theta\theta}(z)^{-1}\big[g_{\theta z}(z')-g_{\theta z}(z)\big]+g_{\theta\theta}(z)^{-1}\big[g_{\theta\theta}(z)-g_{\theta\theta}(z')\big]\,\Dth(z') .
\end{aligned}
\]
Taking norms, with $\norm{g_{\theta\theta}(z)^{-1}}\le1/\mu$ and $\norm{\Dth(z')}\le\kLth$,
\[ \norm{\Dth(z')-\Dth(z)}\le\frac{\kLb}{\mu}\,(1+\kLth)\,\norm{z'-z}+\frac{\kLb}{\mu}\,(1+\kLth)\,\kLth\,\norm{z'-z}=\frac{\kLb}{\mu}\,(1+\kLth)^2\,\norm{z'-z} . \]

\emph{Step 4: the third bound.} The function $\phi(z)=f(z,\ths(z))$ is a composition of continuously differentiable maps, and the chain rule gives~\eqref{eq:hypergrad}. Fix $z,z'\in\cZ$ and write $w=(z,\ths(z))$ and $w'=(z',\ths(z'))$, so that $\norm{w'-w}\le(1+\kLth)\norm{z'-z}$ by Step~3. Then
\[
\begin{aligned}
\nabla\phi(z')-\nabla\phi(z)=&\ \big[\nabla_z f(w')-\nabla_z f(w)\big]+\Dth(z')^{\T}\big[\nabla_\theta f(w')-\nabla_\theta f(w)\big]\\
&+\big[\Dth(z')-\Dth(z)\big]^{\T}\nabla_\theta f(w) .
\end{aligned}
\]
By \ref{A2}, $\norm{\nabla_z f(w')-\nabla_z f(w)}\le\kLa\norm{w'-w}$, $\norm{\nabla_\theta f(w')-\nabla_\theta f(w)}\le\kLa\norm{w'-w}$ and $\norm{\nabla_\theta f(w)}\le\kug$. With $\norm{\Dth(z')}\le\kLth$ and the definition of $\kLD$,
\[
\begin{aligned}
\norm{\nabla\phi(z')-\nabla\phi(z)}&\le\kLa\,(1+\kLth)\,\norm{z'-z}+\kLth\,\kLa\,(1+\kLth)\,\norm{z'-z}+\kLD\,\kug\,\norm{z'-z}\\
&=\big[\kLa\,(1+\kLth)^2+\kug\,\kLD\big]\,\norm{z'-z} .
\end{aligned}\qedhere
\]
\end{proof}

The constants $\kLth$ and $\kLD$ measure misspecification. By Proposition~\ref{prop:anatomy} the first is controlled by the sensitivity mismatch, and by Proposition~\ref{prop:collapse} both are zero for a correct twin. The constant $\kLth$ is also the Lipschitz constant of the response map in Proposition~\ref{prop:distance}.

\subsection{The digital twin with the interpolated parameter is a fully linear model}\label{sec:fl}

\paragraph{Accuracy constants.} Two constants are free in what follows: $\keth>0$, the accuracy of calibration in \ref{A4}, and $\kep>0$, the accuracy of the pooled digital twin objective in \ref{A5}. They belong to the analysis and not to the algorithm. From them, and from the constant $\kLD$ of Lemma~\ref{lem:smooth}, define
\[ \keJ:=\sqrt d\,\big(\tfrac12\kLD+2\keth\big),\qquad\ketil:=\keth+\keJ+\tfrac12\kLD,\qquad\kePhi:=\kep+\kug\,\keth , \]
and from the parameters of the algorithm and the constants of \ref{A6} define
\[ \ksi:=\frac{\eta_1\,\kfcd}{2\eta_2}\,\min\Big\{1,\,\frac{1}{\eta_2\,\kLH}\Big\} . \]
We assume that $\Delta_{\max}$ is small enough that $(\sqrt d+1)\,\kLD\,\Delta_{\max}^2<2r_\Theta$, and we fix $\keth$ and $\kep$ small enough that
\begin{equation}\label{eq:standing}
  \ketil\,\Delta_{\max}^2\le r_\Theta\qquad\text{and}\qquad2\,\kePhi<\ksi .
\end{equation}
The first condition keeps the estimated parameters inside $\Theta$. The second says that the estimation error is smaller than the increase that a successful iteration guarantees. With these constants fixed, $\cC_k$ is the event of \ref{A4} and $\cP_k$ the event of \ref{A5}, and
\[ K:=K_{\cC}\vee K_{\cP} \]
is an almost surely finite random index such that $\cC_k\cap\cP_k$ holds for all $k\ge K$, where $K_{\cC}$ and $K_{\cP}$ are the indices from which $\cC_k$ and $\cP_k$ hold.

\begin{lemma}\label{lem:fl}
Let \ref{A2}, \ref{A3} and \ref{A6} hold, with constants that satisfy~\eqref{eq:standing}. On $\cC_k\cap\cP_k$,
\begin{equation}\label{eq:Jk}
  \norm{J_k-\Dth(Z_k^0)}\le\keJ\,\Delta_k ,
\end{equation}
and for every $z\in\cB(Z_k^0;\Delta_k)$,
\begin{equation}\label{eq:interp}
  \norm{\tht_k(z)-\ths(z)}\le\ketil\,\Delta_k^2 ,
\end{equation}
\begin{equation}\label{eq:fl}
  \abs{M_k(z)-\phi(z)}\le\kef\,\Delta_k^2,\qquad\norm{\nabla M_k(z)-\nabla\phi(z)}\le\keg\,\Delta_k ,
\end{equation}
where
\[ \kef:=\kep+\kug\,\ketil,\qquad\keg:=\big(1+\kLth+\keJ\,\Delta_{\max}\big)\big(\kep+\kLa\,\ketil\,\Delta_{\max}\big)+\kug\,\big(\keJ+\kLD\big) . \]
In particular $\norm{G_k-\nabla\phi(Z_k^0)}\le\keg\,\Delta_k$.
\end{lemma}

\begin{proof}
All points below lie in the trust region, which is contained in $\cZ$ by \ref{A6}, so Lemma~\ref{lem:smooth} applies along every segment used. We use repeatedly that, for $z,z'$ in the trust region,
\begin{equation}\label{eq:taylor}
\begin{aligned}
\big\lVert\ths(z')-\ths(z)-\Dth(z)\,(z'-z)\big\rVert&=\Big\lVert\int_0^1\big[\Dth\big(z+a(z'-z)\big)-\Dth(z)\big]\,(z'-z)\,da\Big\rVert\\
&\le\int_0^1\kLD\,a\,\norm{z'-z}^2\,da=\tfrac12\,\kLD\,\norm{z'-z}^2 .
\end{aligned}
\end{equation}

\emph{Step 1: the Jacobian.} Fix $j\in\{1,\dots,d\}$. Since $Z_k^j-Z_k^0=\Delta_k e_j$, the $j$-th column of $J_k-\Dth(Z_k^0)$ is
\[ \frac{\thh_k^j-\thh_k^0}{\Delta_k}-\Dth(Z_k^0)\,e_j=\frac1{\Delta_k}\Big(\big[\thh_k^j-\ths(Z_k^j)\big]-\big[\thh_k^0-\ths(Z_k^0)\big]+\big[\ths(Z_k^j)-\ths(Z_k^0)-\Delta_k\,\Dth(Z_k^0)\,e_j\big]\Big) . \]
On $\cC_k$ the first two brackets have norm at most $\keth\Delta_k^2$, and by~\eqref{eq:taylor} the third has norm at most $\tfrac12\kLD\Delta_k^2$. So each column has norm at most $(2\keth+\tfrac12\kLD)\Delta_k$. The spectral norm is at most the Frobenius norm, which is the square root of the sum of the squared column norms, so
\[ \norm{J_k-\Dth(Z_k^0)}\le\sqrt d\,\big(2\keth+\tfrac12\kLD\big)\,\Delta_k=\keJ\,\Delta_k . \]
This is~\eqref{eq:Jk}. Two consequences follow. First, $$\norm{J_k}\le\norm{\Dth(Z_k^0)}+\keJ\Delta_k\le\kLth+\keJ\Delta_{\max}.$$ Second, for $z$ in the trust region, $$\norm{J_k-\Dth(z)}\le\norm{J_k-\Dth(Z_k^0)}+\norm{\Dth(Z_k^0)-\Dth(z)}\le(\keJ+\kLD)\Delta_k.$$

\emph{Step 2: the parameter.} Fix $z$ in the trust region. By the definition of $\tht_k$,
\[ \tht_k(z)-\ths(z)=\big[\thh_k^0-\ths(Z_k^0)\big]+\big[J_k-\Dth(Z_k^0)\big]\,(z-Z_k^0)-\big[\ths(z)-\ths(Z_k^0)-\Dth(Z_k^0)\,(z-Z_k^0)\big] . \]
On $\cC_k$ the first bracket has norm at most $\keth\Delta_k^2$. By~\eqref{eq:Jk} and $\norm{z-Z_k^0}\le\Delta_k$ the second term has norm at most $\keJ\Delta_k^2$. By~\eqref{eq:taylor} the third has norm at most $\tfrac12\kLD\Delta_k^2$. Adding the three gives~\eqref{eq:interp}. By~\eqref{eq:standing}, $\ketil\Delta_k^2\le\ketil\Delta_{\max}^2\le r_\Theta$, so $\tht_k(z)$ and the segment that joins it to $\ths(z)$ lie in $\cB(\ths(z);r_\Theta)\subset\Theta$.

\emph{Step 3: the value.} Fix $z$ in the trust region. Since $M_k(z)=\fh_k(z,\tht_k(z))$ and $\phi(z)=f(z,\ths(z))$,
\[ M_k(z)-\phi(z)=\big[\fh_k\big(z,\tht_k(z)\big)-f\big(z,\tht_k(z)\big)\big]+\big[f\big(z,\tht_k(z)\big)-f\big(z,\ths(z)\big)\big] . \]
On $\cP_k$ the first bracket is at most $\kep\Delta_k^2$ in absolute value, because $\tht_k(z)\in\Theta$. For the second, $$f(z,\tht_k(z))-f(z,\ths(z))=\int_0^1\nabla_\theta f\big(z,\ths(z)+a(\tht_k(z)-\ths(z))\big)^{\T}(\tht_k(z)-\ths(z))\,da,$$ which by \ref{A2} and~\eqref{eq:interp} is at most $\kug\,\ketil\,\Delta_k^2$ in absolute value. Adding the two gives the first bound in~\eqref{eq:fl}.

\emph{Step 4: the gradient.} Fix $z$ in the trust region and abbreviate $\tht=\tht_k(z)$ and $\theta^*=\ths(z)$. The map $\tht_k$ is affine with Jacobian $J_k$, and $\fh_k$ is differentiable on $\cP_k$, so the chain rule gives $$\nabla M_k(z)=\nabla_z\fh_k(z,\tht)+J_k^{\T}\nabla_\theta\fh_k(z,\tht).$$ By~\eqref{eq:hypergrad}, $$\nabla\phi(z)=\nabla_z f(z,\theta^*)+\Dth(z)^{\T}\nabla_\theta f(z,\theta^*).$$ Hence $\nabla M_k(z)-\nabla\phi(z)=E_1+E_2+E_3$ with
\[
\begin{aligned}
E_1&=\big[\nabla_z\fh_k(z,\tht)-\nabla_z f(z,\tht)\big]+J_k^{\T}\big[\nabla_\theta\fh_k(z,\tht)-\nabla_\theta f(z,\tht)\big],\\
E_2&=\big[\nabla_z f(z,\tht)-\nabla_z f(z,\theta^*)\big]+J_k^{\T}\big[\nabla_\theta f(z,\tht)-\nabla_\theta f(z,\theta^*)\big],\\
E_3&=\big[J_k-\Dth(z)\big]^{\T}\nabla_\theta f(z,\theta^*) .
\end{aligned}
\]
On $\cP_k$ each bracket of $E_1$ has norm at most $\kep\Delta_k$, so $\norm{E_1}\le(1+\norm{J_k})\,\kep\,\Delta_k$. By \ref{A2} and~\eqref{eq:interp} each bracket of $E_2$ has norm at most $\kLa\ketil\Delta_k^2\le\kLa\ketil\Delta_{\max}\Delta_k$, so $\norm{E_2}\le(1+\norm{J_k})\,\kLa\,\ketil\,\Delta_{\max}\,\Delta_k$. By Step~1 and \ref{A2}, $\norm{E_3}\le(\keJ+\kLD)\,\kug\,\Delta_k$. With $\norm{J_k}\le\kLth+\keJ\Delta_{\max}$ from Step~1,
\[
\begin{aligned}
\norm{\nabla M_k(z)-\nabla\phi(z)}&\le\big(1+\kLth+\keJ\Delta_{\max}\big)\big(\kep+\kLa\,\ketil\,\Delta_{\max}\big)\,\Delta_k+\kug\,\big(\keJ+\kLD\big)\,\Delta_k\\
&=\keg\,\Delta_k .
\end{aligned}
\]
The last claim is this bound at $z=Z_k^0$, because $G_k=\nabla M_k(Z_k^0)$.
\end{proof}

For a correct twin $\kLth=\kLD=0$, and only the accuracy constants $\keth$ and $\kep$ remain in $\kef$ and $\keg$.

\subsection{The trust-region argument}\label{sec:conv}

\begin{lemma}[Function estimates]\label{lem:est}
Let \ref{A2} and \ref{A6} hold, with constants that satisfy~\eqref{eq:standing}. On $\cC_k\cap\cP_k$,
\[ \abs{\Ph_k^0-\phi(Z_k^0)}\le\kePhi\,\Delta_k^2\qquad\text{and, if the candidate is evaluated,}\qquad\abs{\Ph_k^{\st}-\phi(Z_k^{\st})}\le\kePhi\,\Delta_k^2 . \]
\end{lemma}

\begin{proof}
Let $(\zeta,\thh)$ be $(Z_k^0,\thh_k^0)$ or $(Z_k^{\st},\thh_k^{\st})$, so that the function estimate is $\fh_k(\zeta,\thh)$ and $\phi(\zeta)=f(\zeta,\ths(\zeta))$. On $\cC_k$, $$\norm{\thh-\ths(\zeta)}\le\keth\Delta_k^2\le\ketil\Delta_{\max}^2\le r_\Theta$$ by~\eqref{eq:standing}, so $\thh$ and the segment that joins it to $\ths(\zeta)$ lie in $\Theta$. Write
\[ \fh_k(\zeta,\thh)-\phi(\zeta)=\big[\fh_k(\zeta,\thh)-f(\zeta,\thh)\big]+\big[f(\zeta,\thh)-f\big(\zeta,\ths(\zeta)\big)\big] . \]
The decision $\zeta$ is in the trust region, so on $\cP_k$ the first bracket is at most $\kep\Delta_k^2$ in absolute value. The second is at most $\kug\norm{\thh-\ths(\zeta)}\le\kug\,\keth\,\Delta_k^2$ in absolute value, by \ref{A2} and the same integral as in Step~3 of the proof of Lemma~\ref{lem:fl}. Adding the two gives $\kePhi\Delta_k^2$.
\end{proof}

\begin{lemma}[A small radius forces success]\label{lem:accept}
Let \ref{A2}, \ref{A3} and \ref{A6} hold, with constants that satisfy~\eqref{eq:standing}, and set
\[ \ksuc:=\min\Big\{\eta_2,\ \frac1{\kLH},\ \frac{\kfcd\,(1-\eta_1)}{4\,(\kef+\kePhi)}\Big\} . \]
On $\cC_k\cap\cP_k$, if $\Delta_k\le\ksuc\norm{G_k}$ then iteration $k$ is successful.
\end{lemma}

\begin{proof}
Since $\Delta_k>0$, the hypothesis gives $\norm{G_k}>0$. Step~3 computes the candidate and step~4 evaluates it. Since $\ksuc\le\eta_2$, $\Delta_k\le\eta_2\norm{G_k}$, so the criticality condition in step~5 holds. Since $\ksuc\le1/\kLH$, $\Delta_k\le\norm{G_k}/\kLH$, so \ref{A6} gives
\[ M_k(Z_k^{\st})-M_k(Z_k^0)\ge\tfrac12\,\kfcd\,\norm{G_k}\,\Delta_k\ge\frac{\kfcd}{2\,\ksuc}\,\Delta_k^2>0 . \]
By the definition of $\rhoh_k$,
\[ \rhoh_k-1=\frac{\big[\Ph_k^{\st}-\Ph_k^0\big]-\big[M_k(Z_k^{\st})-M_k(Z_k^0)\big]}{M_k(Z_k^{\st})-M_k(Z_k^0)} . \]
Adding and subtracting $\phi(Z_k^{\st})$ and $\phi(Z_k^0)$, the numerator is at most
\[ \abs{\Ph_k^{\st}-\phi(Z_k^{\st})}+\abs{\Ph_k^0-\phi(Z_k^0)}+\abs{M_k(Z_k^{\st})-\phi(Z_k^{\st})}+\abs{M_k(Z_k^0)-\phi(Z_k^0)}\le2\,(\kePhi+\kef)\,\Delta_k^2 \]
in absolute value, by Lemma~\ref{lem:est} and Lemma~\ref{lem:fl}. Dividing by the lower bound on the denominator and using the third term in the definition of $\ksuc$,
\[ \abs{\rhoh_k-1}\le\frac{4\,\ksuc\,(\kePhi+\kef)}{\kfcd}\le1-\eta_1 . \]
So $\rhoh_k\ge\eta_1$ and the iteration is successful.
\end{proof}

\begin{lemma}[The radii are square summable]\label{lem:radius}
Let \ref{A1} to \ref{A6} hold, with constants that satisfy~\eqref{eq:standing}. Almost surely, $\sum_{k\ge0}\Delta_k^2<\infty$, and in particular $\Delta_k\to0$. Moreover, almost surely, $\phi(Z_k^0)$ is nondecreasing in $k$ for $k\ge K$ and converges.
\end{lemma}

\begin{proof}
Fix a sample path on which $K<\infty$. Let $k\ge K$ be a successful iteration. Then the criticality test was passed, so $\norm{G_k}\ge\Delta_k/\eta_2$, and $\rhoh_k\ge\eta_1$. By \ref{A6} the denominator of $\rhoh_k$ is positive, so
\[
\begin{aligned}
\Ph_k^{\st}-\Ph_k^0&\ge\eta_1\big[M_k(Z_k^{\st})-M_k(Z_k^0)\big]\ge\frac{\eta_1\,\kfcd}{2}\,\norm{G_k}\,\min\Big\{\frac{\norm{G_k}}{\kLH},\,\Delta_k\Big\}\\
&\ge\frac{\eta_1\,\kfcd}{2}\cdot\frac{\Delta_k}{\eta_2}\,\min\Big\{\frac{\Delta_k}{\eta_2\,\kLH},\,\Delta_k\Big\}=\ksi\,\Delta_k^2 .
\end{aligned}
\]
By Lemma~\ref{lem:est}, $\phi(Z_k^{\st})\ge\Ph_k^{\st}-\kePhi\Delta_k^2$ and $\phi(Z_k^0)\le\Ph_k^0+\kePhi\Delta_k^2$. Since $Z_{k+1}^0=Z_k^{\st}$,
\begin{equation}\label{eq:increase}
  \phi(Z_{k+1}^0)-\phi(Z_k^0)\ge(\ksi-2\,\kePhi)\,\Delta_k^2\qquad\text{for every successful }k\ge K ,
\end{equation}
and $\ksi-2\kePhi>0$ by~\eqref{eq:standing}. On an unsuccessful iteration the incumbent does not move. So $\phi(Z_k^0)$ is nondecreasing for $k\ge K$. It is bounded above by \ref{A2}, hence it converges. Summing~\eqref{eq:increase} over the successful iterations $k\ge K$,
\[ (\ksi-2\,\kePhi)\sum_{\substack{k\ge K\\k\ \text{successful}}}\Delta_k^2\le\sup_{z\in\cZ}\phi(z)-\phi(Z_K^0)<\infty . \]
It remains to bound the radii of the unsuccessful iterations. If there are finitely many successful iterations, the radius is multiplied by $\gamma_2$ at every iteration after the last of them, and $\sum_k\Delta_k^2$ is a finite sum plus a geometric series. Otherwise, let $k_1<k_2<\cdots$ be the successful iterations with $k_1\ge K$. After the success at $k_i$ the radius is at most $\gamma_1\Delta_{k_i}$, and it is then multiplied by $\gamma_2$ at each unsuccessful iteration until $k_{i+1}$. Hence
\[ \sum_{k=k_i+1}^{k_{i+1}}\Delta_k^2\le\gamma_1^2\,\Delta_{k_i}^2\sum_{m\ge0}\gamma_2^{2m}=\frac{\gamma_1^2}{1-\gamma_2^2}\,\Delta_{k_i}^2 . \]
Summing over $i$ and adding the finitely many iterations up to $k_1$ gives $\sum_k\Delta_k^2<\infty$.
\end{proof}

\begin{lemma}[The radius is bounded below while the gradient is large]\label{lem:radiusLB}
Let \ref{A2}, \ref{A3} and \ref{A6} hold, with constants that satisfy~\eqref{eq:standing}, and set
\[ \klD:=\frac{\gamma_2\,\ksuc}{1+\ksuc\,\keg} . \]
Fix a sample path on which $K<\infty$, a number $\tau>0$ and integers $\bar k\ge k'\ge K$. If $\Delta_{k'}\ge\klD\,\tau$ and $\norm{\nabla\phi(Z_k^0)}\ge\tau$ for all $k'\le k\le\bar k$, then $\Delta_k\ge\klD\,\tau$ for all $k'\le k\le\bar k$.
\end{lemma}

\begin{proof}
The claim holds at $k=k'$ by hypothesis. Suppose it holds at $k-1$ for some $k'<k\le\bar k$ and fails at $k$, that is, $\Delta_{k-1}\ge\klD\tau>\Delta_k$. Then the radius decreased, so iteration $k-1$ was unsuccessful and $\Delta_k=\gamma_2\Delta_{k-1}$. Since $k-1\ge K$, the event $\cC_{k-1}\cap\cP_{k-1}$ holds, and the contrapositive of Lemma~\ref{lem:accept} gives $\Delta_{k-1}>\ksuc\norm{G_{k-1}}$. By Lemma~\ref{lem:fl} and the hypothesis on the gradient,
\[ \norm{G_{k-1}}\ge\norm{\nabla\phi(Z_{k-1}^0)}-\keg\,\Delta_{k-1}\ge\tau-\keg\,\Delta_{k-1} . \]
Combining the two, $\Delta_{k-1}\,(1+\ksuc\,\keg)>\ksuc\,\tau$, that is, $\Delta_{k-1}>\klD\,\tau/\gamma_2$. Then $\Delta_k=\gamma_2\Delta_{k-1}>\klD\,\tau$, a contradiction.
\end{proof}

\subsection{Proof of Theorem~\ref{thm:main}}\label{app:thmproof}

\begin{proof}
Fix $\keth$ and $\kep$ so that~\eqref{eq:standing} holds; this is possible by the condition on $\Delta_{\max}$. Fix a sample path on which $K<\infty$ and on which the conclusions of Lemma~\ref{lem:radius} hold. Almost every path is of this kind. The first claim is Lemma~\ref{lem:radius}.

\emph{Step 1: the lower limit is zero.} Suppose that $\norm{\nabla\phi(Z_k^0)}\ge\tau$ for all $k\ge k'$, for some $\tau>0$ and some $k'\ge K$. Decreasing $\tau$ keeps this true, so we may assume $\tau\le\Delta_{k'}/\klD$. Lemma~\ref{lem:radiusLB}, applied with every $\bar k\ge k'$, gives $\Delta_k\ge\klD\,\tau$ for all $k\ge k'$. Then $\sum_k\Delta_k^2=\infty$, which contradicts Lemma~\ref{lem:radius}. Hence $\liminf_{k\to\infty}\norm{\nabla\phi(Z_k^0)}=0$.

\emph{Step 2: the limit is zero.} Suppose that $\limsup_{k\to\infty}\norm{\nabla\phi(Z_k^0)}>2\tau$ for some $\tau>0$. Then there are infinitely many indices $t_1<t_2<\cdots$ with $\norm{\nabla\phi(Z_{t_i}^0)}>2\tau$. By Step~1, for each $i$ there is a first index $l_i>t_i$ with $\norm{\nabla\phi(Z_{l_i}^0)}\le\tau$, so that
\begin{equation}\label{eq:window}
  \norm{\nabla\phi(Z_k^0)}>\tau\qquad\text{for all }t_i\le k<l_i .
\end{equation}
Set $\omega_\tau:=\eta_1\kfcd\tau/8$. Since $\Delta_k\to0$, for all large $i$ we have $t_i\ge K$ and
\begin{equation}\label{eq:smallradius}
  \Delta_k\le\min\Big\{\frac{\tau}{2\,\keg},\ \frac{\tau}{2\,\kLH},\ \frac{\omega_\tau}{2\,\kePhi}\Big\}\qquad\text{for all }k\ge t_i .
\end{equation}
Fix such an $i$ and a successful iteration $k$ with $t_i\le k<l_i$. By Lemma~\ref{lem:fl}, \eqref{eq:window} and the first term of~\eqref{eq:smallradius}, $\norm{G_k}\ge\norm{\nabla\phi(Z_k^0)}-\keg\Delta_k\ge\tau/2$. By Lemma~\ref{lem:est}, $\rhoh_k\ge\eta_1$ and \ref{A6},
\[ \phi(Z_{k+1}^0)-\phi(Z_k^0)\ge\Ph_k^{\st}-\Ph_k^0-2\,\kePhi\,\Delta_k^2\ge\frac{\eta_1\,\kfcd}{2}\,\norm{G_k}\,\min\Big\{\frac{\norm{G_k}}{\kLH},\,\Delta_k\Big\}-2\,\kePhi\,\Delta_k^2 . \]
Since $\norm{G_k}\ge\tau/2$ and, by the second term of~\eqref{eq:smallradius}, $\Delta_k\le\tau/(2\kLH)\le\norm{G_k}/\kLH$, the minimum equals $\Delta_k$, and the right side is at least $2\omega_\tau\Delta_k-2\kePhi\Delta_k^2$. By the third term of~\eqref{eq:smallradius}, $2\kePhi\Delta_k^2\le\omega_\tau\Delta_k$. Therefore
\[ \phi(Z_{k+1}^0)-\phi(Z_k^0)\ge\omega_\tau\,\Delta_k\qquad\text{for every successful }k\text{ with }t_i\le k<l_i . \]
The incumbent moves only at successful iterations, and then by $\norm{Z_k^{\st}-Z_k^0}\le\Delta_k$. On unsuccessful iterations $\phi(Z_k^0)$ does not change. Hence
\[ \norm{Z_{l_i}^0-Z_{t_i}^0}\le\sum_{\substack{t_i\le k<l_i\\k\ \text{successful}}}\Delta_k\le\frac1{\omega_\tau}\sum_{\substack{t_i\le k<l_i\\k\ \text{successful}}}\big[\phi(Z_{k+1}^0)-\phi(Z_k^0)\big]=\frac{\phi(Z_{l_i}^0)-\phi(Z_{t_i}^0)}{\omega_\tau} . \]
By Lemma~\ref{lem:radius}, $\phi(Z_k^0)$ converges, so the right side tends to zero as $i\to\infty$. On the other hand $\norm{\nabla\phi(Z_{t_i}^0)-\nabla\phi(Z_{l_i}^0)}>2\tau-\tau=\tau$, and $\nabla\phi$ is $\kLphi$-Lipschitz by Lemma~\ref{lem:smooth}, so $\norm{Z_{l_i}^0-Z_{t_i}^0}>\tau/\kLphi$ for every $i$. This is a contradiction. Hence $\limsup_{k\to\infty}\norm{\nabla\phi(Z_k^0)}=0$.
\end{proof}

\section{Verification of the accuracy assumptions}\label{app:accurate}
\subsection*{Calibration accuracy (\ref{A4})}

We give sufficient conditions for \ref{A4} under the sampling rule~\eqref{eq:sampling}. Suppose that \ref{A1} and \ref{A3} hold, together with the following three conditions.
\begin{enumerate}[label=(\roman*)]
  \item The digital twin is linear in the parameter, $h(x,z,\theta)=\alpha_1(x,z)^{\T}\theta+\alpha_0(x,z)$ with $\alpha_1(x,z)\in\R^p$ and $\alpha_0(x,z)\in\R$, and the calibration estimate is the least-squares estimate over $\Theta$ in~\eqref{eq:thetahat}.
  \item The regressors are bounded: $\norm{\alpha_1(x,z)}\le\kug$ for all $x$ and $z$.
  \item The residual at the best-fitting parameter, $r=Y-h(X,z,\ths(z))$ with $Y=\Hs(X,z,\varepsilon)$, satisfies a Bernstein moment condition uniformly in $z$: there are constants $\beta_r,\sigma_r>0$ such that $\E\big[\abs{r}^m\big]\le\frac{m!}{2}\,\beta_r^{m-2}\,\sigma_r^2$ for every integer $m\ge2$ and every $z$.
\end{enumerate}
Under (i) and (ii), $\nabla_\theta f(z,\theta)=\EX[\alpha_1(X,z)]$, so the bound on the regressors implies the bound on $\nabla_\theta f$ in \ref{A2} with the same constant $\kug$. Condition~(iii) holds when the residual is bounded or has an exponential moment in absolute value uniformly in $z$.

\emph{The smoothed newsvendor.}
Condition~(ii) follows from the boundedness of the regressors established in Appendix~\ref{app:nv}. To verify (iii), write $q=q_\tau(X,z)$. By~\eqref{eq:nv} and~\eqref{eq:nvreal},
\[
 r=\alpha_1(X,z)^\T\big((s,v)^\T-\ths(z)\big)-b(X-q).
\]
Since the regressors are bounded, $\Theta$ is compact and $0\le X-q\le X$, we have $|r|\le\kappa+bX$ for some constant $\kappa>0$ independent of $z$. Under either Weibull demand distribution considered in Section~\ref{sec:cases}, the shape parameter $k>1$, so $\E[\exp(bX)]<\infty$. Hence, we obtain
\[
 \sup_{z\in\cZ}\E[\exp(|r|)]
 \le\exp(\kappa)\E[\exp(bX)]<\infty.
\]
Since $|r|^m\le m!\exp(|r|)$ for every integer $m\ge2$, condition~(iii) follows by taking $\beta_r=1$ and $\sigma_r^2=2\exp(\kappa)\E[\exp(bX)]$.

Under~(i) the calibration objective is $g(z,\theta)=\tfrac12\,\E\big[(\alpha_1(X,z)^{\T}\theta+\alpha_0(X,z)-Y)^2\big]$ with $Y=\Hs(X,z,\varepsilon)$. It is a quadratic function of $\theta$, so
\[ \nabla_\theta g(z,\theta)=\E\big[\alpha_1(X,z)\,\big(h(X,z,\theta)-Y\big)\big],\qquad\nabla^2_{\theta\theta}g(z,\theta)=\Ih(z):=\EX\big[\alpha_1(X,z)\,\alpha_1(X,z)^{\T}\big] . \]
The matrix $\Ih(z)$ is the information matrix of calibration at $z$, and the strong convexity in \ref{A3} reads $\Ih(z)\succeq\mu\,\sI_p$.

\begin{lemma}\label{lem:linear}
Let \ref{A3} and condition~(i) hold. Fix a decision $z$ and let $(X_t,Y_t)$, $t\in\cE(z,n)$, be $n$ observations at $z$ for which $\Ihat(z,n)$ is invertible. Write $r_t=Y_t-h(X_t,z,\ths(z))$ for the residual of epoch $t$ at the best-fitting parameter. If the right side of~\eqref{eq:ls} belongs to $\Theta$, then
\begin{equation}\label{eq:linear}
  \thh(z,n)-\ths(z)=\Ihat(z,n)^{-1}\,\frac1n\sum_{t\in\cE(z,n)}\alpha_1(X_t,z)\,r_t .
\end{equation}
Moreover, with $r=Y-h(X,z,\ths(z))$ and $Y=\Hs(X,z,\varepsilon)$,
\begin{equation}\label{eq:scorezero}
  \E\big[\alpha_1(X,z)\,r\big]=0 .
\end{equation}
If the smallest eigenvalue of $\Ihat(z,n)$ is at least $\mu/2$, then
\[ \norm{\thh(z,n)-\ths(z)}\le\frac2\mu\,\Big\lVert\frac1n\sum_{t\in\cE(z,n)}\alpha_1(X_t,z)\,r_t\Big\rVert . \]
\end{lemma}

\begin{proof}
By the definition of $r_t$ and the linearity of $h$ in the parameter,
\[ Y_t-\alpha_0(X_t,z)=\alpha_1(X_t,z)^{\T}\ths(z)+r_t . \]
When the right side of~\eqref{eq:ls} belongs to $\Theta$, strict convexity of the sample loss makes it the unique minimizer in~\eqref{eq:thetahat}. Substituting this into~\eqref{eq:ls} and using the definition of $\Ihat(z,n)$,
\[
\begin{aligned}
\thh(z,n)&=\Ihat(z,n)^{-1}\,\frac1n\sum_{t\in\cE(z,n)}\alpha_1(X_t,z)\,\big(\alpha_1(X_t,z)^{\T}\ths(z)+r_t\big)\\
&=\ths(z)+\Ihat(z,n)^{-1}\,\frac1n\sum_{t\in\cE(z,n)}\alpha_1(X_t,z)\,r_t ,
\end{aligned}
\]
which is~\eqref{eq:linear}. For~\eqref{eq:scorezero}, $\ths(z)$ is a minimizer of $g(z,\cdot)$ in the interior of $\Theta$ by \ref{A3}, so $\nabla_\theta g(z,\ths(z))=0$. By the formula for $\nabla_\theta g$ above,
\[ 0=\nabla_\theta g\big(z,\ths(z)\big)=\E\big[\alpha_1(X,z)\,\big(h(X,z,\ths(z))-Y\big)\big]=-\E\big[\alpha_1(X,z)\,r\big] . \]
For the last claim, take the directional derivative of the sample loss at $\thh(z,n)$ towards $\ths(z)$. The segment lies in the convex set $\Theta$, so optimality in~\eqref{eq:thetahat} gives
\[
 0\le\big(\ths(z)-\thh(z,n)\big)^{\T}
 \Big[\Ihat(z,n)\big(\thh(z,n)-\ths(z)\big)
 -\frac1n\sum_{t\in\cE(z,n)}\alpha_1(X_t,z)\,r_t\Big].
\]
The bracket is the sample gradient, since
$h(X_t,z,\thh(z,n))-Y_t=\alpha_1(X_t,z)^{\T}(\thh(z,n)-\ths(z))-r_t$.
If $\Ihat(z,n)\succeq(\mu/2)\sI_p$, the preceding inequality and Cauchy--Schwarz give
\[
\begin{aligned}
 \tfrac{\mu}{2}\norm{\thh(z,n)-\ths(z)}^2
 &\le \big(\thh(z,n)-\ths(z)\big)^{\T}\Ihat(z,n)\big(\thh(z,n)-\ths(z)\big)\\
 &\le \big(\thh(z,n)-\ths(z)\big)^{\T}
          \frac1n\sum_{t\in\cE(z,n)}\alpha_1(X_t,z)\,r_t\\
 &\le \norm{\thh(z,n)-\ths(z)}
          \Big\lVert\frac1n\sum_{t\in\cE(z,n)}\alpha_1(X_t,z)\,r_t\Big\rVert .
\end{aligned}
\]
If the error is zero the bound holds. Otherwise divide by its norm and multiply by $2/\mu$.
\end{proof}

The residual $r$ contains both the noise $\varepsilon$ and the misspecification $\hs-h$. Its mean given $X$ can be nonzero, but $\alpha_1(X,z)\,r$ still has mean zero. Lemma~\ref{lem:linear} controls the calibration error by the norm of the mean score when the sample information matrix is well conditioned. No independence between $r$ and $X$ is needed. The sample size, however, is random: it is the stopping time~\eqref{eq:sampling}. The next lemma is Bernstein's inequality at a stopping time. 

\begin{lemma}[Bernstein's inequality at a stopping time; \citealp{shashaani2026partII}]\label{lem:stopped}
Let $\{\cG_n\}_{n\ge0}$ be a filtration and let $\{U_t\}_{t\ge1}$ be adapted to it, with $\E[U_t\mid\cG_{t-1}]=0$ and, for every integer $m\ge2$,
\[ \E\big[\abs{U_t}^m\mid\cG_{t-1}\big]\le\frac{m!}{2}\,\beta^{m-2}\,\nu^2\qquad\text{almost surely}, \]
where $\beta>0$ and $\nu>0$ are $\cG_0$-measurable. Let $a>0$ and a positive integer $n_0$ be $\cG_0$-measurable, and let $N$ be a stopping time for $\{\cG_n\}$ with $n_0\le N<\infty$ almost surely. Then, almost surely,
\begin{equation}\label{eq:stopped}
  \PP\Big(\frac1N\Big\lvert\sum_{t=1}^{N}U_t\Big\rvert\ge a\ \Big|\ \cG_0\Big)\le2\exp\Big(-\frac{n_0\,a^2}{2(\nu^2+\beta a)}\Big) .
\end{equation}
\end{lemma}

The bound is the usual Bernstein bound at the smallest value $n_0$ that the stopping time can take. No sum over sample sizes appears.
We now use Lemmas~\ref{lem:linear} and~\ref{lem:stopped} to establish the following result on calibration accuracy under the sampling rule~\eqref{eq:sampling}, which implies~\ref{A4}.

\begin{proposition}[Accuracy of calibration]\label{prop:accuracy}
Suppose that \ref{A1}, \ref{A3} and conditions~(i)--(iii) hold. Let $0<\Delta_k\le\Delta_{\max}$ and let all implemented decisions lie in $\cZ$. Use the sampling rule~\eqref{eq:sampling} with $\lambda_k=\lambda_0(\log(k+2))^{1+\epsilon_\lambda}$, where $\lambda_0>0$ and $\epsilon_\lambda\in(0,1)$. Then, for every $\keth>0$ and
$j\in\{0,1,\ldots,d,\st\}$,
\[
  \PP\Big(\limsup_{k\to\infty}
  \big\{\norm{\thh_k^j-\ths(Z_k^j)}
  >\keth\Delta_k^2\big\}\Big)=0.
\]
\end{proposition}

\begin{proof}
Fix $\keth>0$ and an iteration $k$. For each block reached, condition on its history $\cG_0$ just before sampling. This fixes $\zeta$, $\Delta_k$ and hence $n_k$ in~\eqref{eq:floor}. For the candidate, $\cG_0$ includes the design data used to select it. By \ref{A1}, conditional on $\cG_0$, the sequence of observations obtained by continuing to operate at $\zeta$ is i.i.d. Let $\cG_n$ denote the filtration generated by $\cG_0$ and the first $n$ such observations.
For finite $N$, Lemma~\ref{lem:linear} gives $\norm{\thh(\zeta,N)-\ths(\zeta)}\le\keth\Delta_k^2$ whenever
\[
 \Big\lVert\frac1N\sum_{t=1}^N\alpha_1(X_t,\zeta)\,r_t\Big\rVert
 \le\frac{\mu\keth\Delta_k^2}{2}
 \qquad\text{and}\qquad
 \Ihat(\zeta,N)\succeq\frac\mu2\sI_p .
\]
We first show that sampling stops almost surely. We then bound the probability that either inequality fails.

\emph{(1) Sampling stops.}
By~\eqref{eq:sampling}, $N$ is a stopping time with
$N\ge n_k$. By \ref{A3}, (ii) and the conditional strong
law, $\Ihat(\zeta,n)\to\Ih(\zeta)\succeq\mu\sI_p$
almost surely. Hence, eventually,
$\norm{\Ihat(\zeta,n)^{-1}}\le2/\mu$.
By optimality in~\eqref{eq:thetahat} and (ii), we obtain,
almost surely for all sufficiently large $n$,
\[
 \sth^2(\zeta,n)
 \le\frac{4\kug^2}{\mu^2}\frac1n\sum_{t=1}^n\hat r_t^2
 \le\frac{4\kug^2}{\mu^2}\frac1n\sum_{t=1}^n r_t^2
 =O(1),
\]
where the last bound follows from (iii) and the conditional
strong law. Thus $(\sigma_0\vee\sth(\zeta,n))/\sqrt n\to0$
almost surely. Since the threshold in~\eqref{eq:sampling}
is fixed and positive, $N<\infty$ almost surely.

\emph{(2) The mean score.}
For each $i=1,\ldots,p$, we apply Lemma~\ref{lem:stopped}
to the $i$-th component of $\alpha_1(X_t,\zeta)r_t$.
By~\eqref{eq:scorezero} and (ii)--(iii),
\[
\begin{aligned}
 \E\big[[\alpha_1(X_t,\zeta)]_i r_t\mid\cG_{t-1}\big]&=0,\\
 \E\big[\abs{[\alpha_1(X_t,\zeta)]_i r_t}^m
 \mid\cG_{t-1}\big]
 &\le\kug^m\E[\abs{r_t}^m\mid\cG_{t-1}]
 \le\frac{m!}{2}(\kug\beta_r)^{m-2}
 \kug^2\sigma_r^2,\qquad m\ge2 .
\end{aligned}
\]
Take $\beta=\kug\beta_r$, $\nu=\kug\sigma_r$ and
$a=\mu\keth\Delta_k^2/(2\sqrt p)$.
Since $a/\Delta_k^2$ is constant and
$\Delta_k\le\Delta_{\max}$,
\[
 \frac{n_k a^2}{2(\nu^2+\beta a)}
 \ge\omega_r\lambda_k,\text{ where }\omega_r:=
 \frac{\sigma_0^2\mu^2\keth^2}
 {8p\kappa_s^2\big(\kug^2\sigma_r^2+
 \kug\beta_r\mu\keth\Delta_{\max}^2/(2\sqrt p)\big)}>0 .
\]
A norm greater than $\sqrt p\,a$ requires some coordinate
to exceed $a$ in absolute value. Thus a union bound
and~\eqref{eq:stopped} give
\[
\begin{aligned}
 \PP\Big(\Big\lVert\frac1N\sum_{t=1}^N
 \alpha_1(X_t,\zeta)\,r_t\Big\rVert
 >\frac{\mu\keth\Delta_k^2}{2}\,\Big|\,\cG_0\Big)
 &\le \sum_{i=1}^p
 \PP\Big(\Big\lvert\frac1N\sum_{t=1}^N
 [\alpha_1(X_t,\zeta)]_i\,r_t\Big\rvert
 >a\,\Big|\,\cG_0\Big)\\
 &\le 2p\exp\Big(-\frac{n_k a^2}
 {2(\nu^2+\beta a)}\Big)
 \le 2p\,e^{-\omega_r\lambda_k}.
\end{aligned}
\]

\emph{(3) The information matrix.}
By the definitions of $\Ihat(\zeta,N)$ and $\Ih(\zeta)$,
\[
 \Ihat(\zeta,N)-\Ih(\zeta)
 =\frac1N\sum_{t=1}^N
 \Big(\alpha_1(X_t,\zeta)\alpha_1(X_t,\zeta)^\T
 -\Ih(\zeta)\Big).
\]
Each entry of the summand has conditional mean zero given $\cG_{t-1}$ and is bounded in absolute value by $2\kug^2$ by (ii). Hence the moment condition of Lemma~\ref{lem:stopped} holds with $\beta=\nu=2\kug^2$ since $m!/2\ge1$ for every integer $m\ge2$. Then, we apply Lemma~\ref{lem:stopped} to each entry with
$a=\mu/(2p)$. Since $\Delta_k\le\Delta_{\max}$, we obtain
\[
 \frac{n_k a^2}{2(\nu^2+\beta a)}
 \ge\omega_I\lambda_k,\text{ where }
 \omega_I:=
 \frac{\sigma_0^2\mu^2}
 {8p^2\kappa_s^2\Delta_{\max}^4
 \big(4\kug^4+\kug^2\mu/p\big)}>0 .
\]
If every entry of $\Ihat(\zeta,N)-\Ih(\zeta)$ has
absolute value at most $a$, then
\[
 \norm{\Ihat(\zeta,N)-\Ih(\zeta)}
 \le\norm{\Ihat(\zeta,N)-\Ih(\zeta)}_F
 \le p a=\mu/2 .
\]
Hence $\Ihat(\zeta,N)\succeq\Ih(\zeta)-(\mu/2)\sI_p
\succeq(\mu/2)\sI_p$ by \ref{A3}.
A union bound over the $p^2$ entries and~\eqref{eq:stopped}
therefore give
\[
 \PP\Big(\min_{\norm{u}=1}
 u^{\T}\Ihat(\zeta,N)u<\mu/2\,\Big|\,\cG_0\Big)
 \le 2p^2\exp\Big(-\frac{n_k a^2}
 {2(\nu^2+\beta a)}\Big)
 \le 2p^2 e^{-\omega_I\lambda_k}.
\]

\emph{(4) All implemented decisions.}
Combining (2) and (3) gives
\[
 \PP\big(\norm{\thh(\zeta,N)-\ths(\zeta)}
 >\keth\Delta_k^2\mid\cG_0\big)
 \le2p\,e^{-\omega_r\lambda_k}
 +2p^2 e^{-\omega_I\lambda_k}.
\]
For fixed $\keth$, both constants are uniform over histories,
decisions and iterations. Fix $j\in\{0,1,\ldots,d,\st\}$
and take $\zeta=Z_k^j$ and $N=N_k^j$.
Taking expectations over the history of the corresponding
block gives
\[
 \PP\Big\{\norm{\thh_k^j-\ths(Z_k^j)}
 >\keth\Delta_k^2\Big\}
 \le 2p\,e^{-\omega_r\lambda_k}
 +2p^2 e^{-\omega_I\lambda_k}.
\]
For $\omega=\omega_r$ or $\omega_I$,
$e^{-\omega\lambda_k}
=(k+2)^{-\omega\lambda_0(\log(k+2))^{\epsilon_\lambda}}
\le(k+2)^{-2}$ eventually.
Thus the bound is summable, and the first
Borel--Cantelli lemma gives
\[
  \PP\Big(\limsup_{k\to\infty}
  \big\{\norm{\thh_k^j-\ths(Z_k^j)}
  >\keth\Delta_k^2\big\}\Big)=0.
\]
\end{proof}

\subsection*{Objective accuracy (\ref{A5})}

We next verify~\ref{A5} by controlling the error in the empirical demand distribution at the random sample size $W_k$.

\begin{lemma}[Objective accuracy]
\label{lem:pooled-accuracy}
Suppose that~\ref{A1}, \ref{A3} and~\ref{A6} hold.
Consider Algorithm~\ref{alg:tr} with the sampling
rule~\eqref{eq:sampling} for the stationary smoothed
newsvendor.
Then, for every $\kappa_{ep}>0$, 
\[
 \mathbb P\left(
 \limsup_{k\to\infty}\mathcal P_k^c
 \right)=0,
\]
as required by~\ref{A5}.
\end{lemma}

\begin{proof}
Let $\PP_X^n$ be the empirical distribution function of
$X_1,\ldots,X_n$ and define
\[
 d_n=\frac{1}{\max\mathcal Z+\tau}
 \int_0^{\max\mathcal Z+\tau}
 |\PP_X^n(u)-\PP_X(u)|\,du.
\]
By~\eqref{eq:nv} and~\eqref{eq:fhat}, the common term
$(v-c)z$ cancels, giving
\[
 \hat f_k(z,\theta)-f(z,\theta)
 =(s-v)\left(
 \frac{1}{W_k}\sum_{t=1}^{W_k}q_\tau(X_t,z)
 -\mathbb E[q_\tau(X,z)]
 \right).
\]
Recall from Appendix~\ref{app:nv} that
\[
 q_\tau(x,z)=\frac{1}{2\tau}
 \int_{z-\tau}^{z+\tau}\min(x,w)\,dw.
\]
Using the identity
$\min(x,w)=\int_0^w\mathbf{1}_{\{x>u\}}\,du$,
we obtain
\[
 \begin{aligned}
 \frac{1}{W_k}\sum_{t=1}^{W_k}\min(X_t,w)
 =\int_0^w\frac{1}{W_k}
 \sum_{t=1}^{W_k}\mathbf{1}_{\{X_t>u\}}\,du
 =\int_0^w(1-\PP_X^{W_k}(u))\,du.
 \end{aligned}
\]
Similarly, by Fubini's theorem,
\[
 \mathbb E[\min(X,w)]
 =\int_0^w(1-\PP_X(u))\,du.
\]
Substituting these expressions gives
\[
 \hat f_k(z,\theta)-f(z,\theta)
 =
 \frac{s-v}{2\tau}
 \int_{z-\tau}^{z+\tau}
 \int_0^w
 (\PP_X(u)-\PP_X^{W_k}(u))\,du\,dw.
\]
Since $|\PP_X(u)-\PP_X^{W_k}(u)|\leq 1$, the inner integral
is Lipschitz continuous in $w$. Writing the outer integral
as the difference of two integrals with lower limit zero
and applying the fundamental theorem of calculus to each,
we obtain
\[
\begin{aligned}
\nabla_z\hat f_k(z,\theta)-\nabla_z f(z,\theta)
&=\frac{s-v}{2\tau}
\left[
\int_0^{z+\tau}(\PP_X(u)-\PP_X^{W_k}(u))\,du
-\int_0^{z-\tau}(\PP_X(u)-\PP_X^{W_k}(u))\,du
\right]\\
&=\frac{s-v}{2\tau}
\int_{z-\tau}^{z+\tau}(\PP_X(u)-\PP_X^{W_k}(u))\,du.
\end{aligned}
\]
Since the double integral is independent of $\theta=(s,v)^\top$, we have
\[
 \nabla_\theta\hat f_k(z,\theta)-\nabla_\theta f(z,\theta)
 =
 \frac{1}{2\tau}
 \begin{pmatrix}1\\-1\end{pmatrix}
 \int_{z-\tau}^{z+\tau}
 \int_0^w(\PP_X(u)-\PP_X^{W_k}(u))\,du\,dw.
\]
For any interval $I\subseteq[0,\max\mathcal Z+\tau]$,
the definition of $d_{W_k}$ gives
\[
 \int_I |\PP_X(u)-\PP_X^{W_k}(u)|\,du
 \leq (\max\mathcal Z+\tau)d_{W_k}.
\]
Applying this bound to $[0,w]$ and $[z-\tau,z+\tau]$
in the preceding expressions and noting that
the outer integral has length $2\tau$, we obtain,
by compactness of $\mathcal Z$ and $\Theta$ and
fixed $\tau>0$,
\[
 \sup_{\mathcal Z\times\Theta}
 \max\big\{|\hat f_k-f|,
 \|\nabla\hat f_k-\nabla f\|\big\}
 \leq \kappa_{\mathrm{cdf}} d_{W_k}
\]
for some constant $\kappa_{\mathrm{cdf}}>0$
independent of $k$.
By~\ref{A6}, the preceding bound holds uniformly over
$\mathcal B(Z_k^0;\Delta_k)\times\Theta$.
For any $\kappa_{ep}>0$, let
\[
 \eta=\frac{\kappa_{ep}}
 {\kappa_{\mathrm{cdf}}\max\{1,\Delta_{\max}\}},
\]
which is independent of $k$. Since $\Delta_k\leq\Delta_{\max}$, whenever $d_{W_k}\leq\eta\Delta_k^2$, we have
\[
 \kappa_{\mathrm{cdf}}d_{W_k}
 \leq\frac{\kappa_{ep}\Delta_k^2}
 {\max\{1,\Delta_{\max}\}}
 \leq\kappa_{ep}\min\{\Delta_k^2,\Delta_k\}.
\]
Consequently, we obtain
\[
 |\hat f_k(z,\theta)-f(z,\theta)|
 \leq\kappa_{ep}\Delta_k^2 
\]
and
\[
 \|\nabla\hat f_k(z,\theta)-\nabla f(z,\theta)\|
 \leq\kappa_{ep}\Delta_k
\]
for all $z\in\mathcal B(Z_k^0;\Delta_k)$ and $\theta\in\Theta$.
Together with the differentiability of $\hat f_k$, these bounds imply that $\mathcal P_k^c\subseteq\{d_{W_k}>\eta\Delta_k^2\}$ by the definition of $\mathcal P_k$ in~\ref{A5}.
Hence, it suffices to show that
\[
 \mathbb P\left(
 \limsup_{k\to\infty}
 \{d_{W_k}>\eta\Delta_k^2\}
 \right)=0.
\]
Fix any $\delta > 0$ and let
\[
 m=\left\lceil
 \sigma_0^2\lambda_k/\kappa_s^2\delta^4
 \right\rceil
\]
and
\[
 M=\max\{W_k,m\}.
\]
Since $W_k$ is determined by the observations collected
up to the completion of step~1 of Algorithm~\ref{alg:tr},
it is a stopping time with respect to the filtration
generated by $(X_t,\varepsilon_t)_{t\geq1}$.
Sampling stops almost surely by part~(1) of the proof
of Proposition~\ref{prop:accuracy} and the verification
of conditions~(i)--(iii) above.
Thus $M$ is a stopping time with $m\leq M<\infty$
almost surely, and $M=W_k$ on $\{\Delta_k=\delta\}$
by~\eqref{eq:floor}.

For each fixed $u$, the random variables
$\mathbf{1}_{\{X_t\leq u\}}-\PP_X(u)$ have conditional
mean zero by~\ref{A1} and are bounded in absolute
value by one. Thus, for every integer $\ell\geq2$,
\[
 \mathbb E\left[
 |\mathbf{1}_{\{X_t\leq u\}}-\PP_X(u)|^\ell
 \mid (X_i,\varepsilon_i)_{i<t}
 \right]
 \leq 1\leq\frac{\ell!}{2},
\]
so the moment condition of Lemma~\ref{lem:stopped}
holds with $\beta=\nu=1$. Hence, applying Lemma~\ref{lem:stopped} gives, for any $y > 0$
\[
 \mathbb P(|\PP_X^{M}(u)-\PP_X(u)|>y)
 \leq 2e^{-my^2/4},
\]
since $2(1+y)\leq4$ for $y\leq1$ and the probability is zero for $y>1$.
For each fixed $u\geq0$, applying the tail integral
formula and noting that the exponential is at least
one, we obtain
\[
\begin{aligned}
 \mathbb E\left[
 \exp\left(\frac{m|\PP_X^{M}(u)-\PP_X(u)|^2}{8}\right)
 \right]
 &=\int_0^\infty
 \mathbb P\left(
 \exp\left(\frac{m|\PP_X^{M}(u)-\PP_X(u)|^2}{8}\right)>t
 \right)\,dt\\
&=1+\int_1^\infty
 \mathbb P\left(
 |\PP_X^{M}(u)-\PP_X(u)|>\sqrt{\frac{8\log t}{m}}
 \right)\,dt\\
&\leq1+\int_1^\infty 2t^{-2}\,dt=3,
\end{aligned}
\]
where the inequality follows from the preceding tail bound with $y=\sqrt{8\log t/m}$.
Since $x\mapsto\exp(mx^2/8)$ is convex, Jensen's
inequality and Fubini's theorem yield
\[
\begin{aligned}
 \mathbb E\left[\exp\left(\frac{md_M^2}{8}\right)\right]
 \leq
 \frac{1}{\max\mathcal Z+\tau}
 \int_0^{\max\mathcal Z+\tau}
 \mathbb E\left[
 \exp\left(\frac{m|\PP_X^{M}(u)-\PP_X(u)|^2}{8}\right)
 \right]\,du
 \leq3.
\end{aligned}
\]
Consequently, by Markov's inequality,
\[
 \begin{aligned}
 \mathbb P(\mathcal P_k^c\cap\{\Delta_k=\delta\})
 \leq\mathbb P(d_{M}>\eta\delta^2)
 \leq3\exp\left(-\frac{m\eta^2\delta^4}{8}\right)
 \leq3\exp\left(
 -\frac{\sigma_0^2\eta^2}{8\kappa_s^2}\lambda_k
 \right).
 \end{aligned}
\]

By step~5 of Algorithm~\ref{alg:tr}, each possible
radius is of the form $r\gamma_1^i\gamma_2^j$,
where $r\in\{\Delta_0,\Delta_{\max}\}$ and
$i,j$ are nonnegative integers with $i+j\leq k$.
Taking a union bound over at most $(k+1)(k+2)$
possible radii gives
\[
 \mathbb P(\mathcal P_k^c)
 \leq3(k+1)(k+2)
 \exp\left(
 -\frac{\sigma_0^2\eta^2}{8\kappa_s^2}\lambda_k
 \right).
\]
Since $\lambda_k/\log(k+2)\to\infty$,
the right-hand side is summable.
The first Borel--Cantelli lemma therefore gives
\[
 \mathbb P\left(
 \limsup_{k\to\infty}\mathcal P_k^c
 \right)=0.
\]
\end{proof}

\section{Proof of Proposition~\ref{prop:cv}(b)}\label{app:cv}
\begin{proof}[Proof of part~(b)]
Fix $z$ and index the observations at $z$ by $t=1,\ldots,n$.
Let $u(z)$ be the direction in Proposition~\ref{prop:consistency}(a).
Since the digital twin is linear in $\theta$, the condition in that
proposition reduces to $\alpha_1(x,z)^\T u(z)=1$ for every $x$.
In particular, $\alpha_1(X,z)^\T u(z)=1$ and
$\alpha_1(X_t,z)^\T u(z)=1$ for every $t$.
The residuals $r=Y-h(X,z,\ths(z))$ and
$r_t=Y_t-h(X_t,z,\ths(z))$ are evaluated at the population
minimizer $\ths(z)$, as in Lemma~\ref{lem:linear}.

\emph{Variance of the observed mean.}
By \ref{A3}, the expected squared loss is finite at
$\ths(z)$ and $\ths(z)+r_\Theta e_j$ for each coordinate vector
$e_j$ of $\R^p$. The corresponding residuals are $r$ and
$r-r_\Theta[\alpha_1(X,z)]_j$. Since both are square integrable,
so is their difference $r_\Theta[\alpha_1(X,z)]_j$.
Hence each component of $\alpha_1(X,z)$, and consequently
$h(X,z,\ths(z))$ and $Y=h(X,z,\ths(z))+r$, are square integrable.

The population normal equation~\eqref{eq:scorezero} gives
$\E[\alpha_1(X,z)r]=0$.
Since $\alpha_1(X,z)^\T u(z)=1$ and the offset $\alpha_0(z)$
is constant at a fixed $z$,
\[
\begin{aligned}
  \E[r]
  &=\E[(u(z)^\T\alpha_1(X,z))r]
    =u(z)^\T\E[\alpha_1(X,z)r]=0,\\
  \E[h(X,z,\ths(z))r]
  &=\ths(z)^\T\E[\alpha_1(X,z)r]+\alpha_0(z)\E[r]=0.
\end{aligned}
\]
Thus $\operatorname{Cov}(h(X,z,\ths(z)),r)=0$ and $\Var(r)=\E[r^2]$.
Independence across observations now gives~\eqref{eq:cv},
\[
  n\Var(\bar Y(z,n))=\Var(Y)=\Var(h(X,z,\ths(z))+r)
  =\Var_X(h(X,z,\ths(z)))+\E[r^2].
\]
\emph{Decomposition of the estimation error.}
By linearity in the parameter and mean consistency,
\[
  \Ph(z,n)-\fs(z)
  =\EX[\alpha_1(X,z)]^\T\big(\thh(z,n)-\ths(z)\big).
\]
Recall that the fitted residuals satisfy
\[
  \hat r_t=r_t-\alpha_1(X_t,z)^\T
  \big(\thh(z,n)-\ths(z)\big).
\]
Averaging this identity and substituting into the
estimation error gives
\[
\begin{aligned}
  \Ph(z,n)-\fs(z)
  &=\frac1n\sum_{t=1}^n r_t+\underbrace{
  \left(\EX[\alpha_1(X,z)]
  -\frac1n\sum_{t=1}^n\alpha_1(X_t,z)\right)^\T
  \big(\thh(z,n)-\ths(z)\big)
  -\frac1n\sum_{t=1}^n\hat r_t
  }_{=:D_n}.
\end{aligned}
\]
Since the residuals $r_t$ are i.i.d. with zero mean,
the first term has variance $\E[r^2]/n$.

\emph{Mean-square bound on the remainder.}
We first show that $\E[D_n^2]=O(n^{-2})$. To control both the error in
the information matrix and the mean score, set
\[
  T_n=\norm{\Ihat(z,n)-\Ih(z)}
      +\Big\lVert\frac1n\sum_{t=1}^n\alpha_1(X_t,z)r_t\Big\rVert .
\]
For centered i.i.d.\ scalar random variables $U_t$ with
$\E[U_1^4]<\infty$, expanding the fourth power gives
\[
  \E\left[\left(\frac1n\sum_{t=1}^n U_t\right)^4\right]
  =\frac{n\E[U_1^4]+3n(n-1)(\E[U_1^2])^2}{n^4}
  =O(n^{-2}).
\]
Apply this identity to each entry of
$\alpha_1(X_t,z)\alpha_1(X_t,z)^\T-\Ih(z)$ and each coordinate of
$\alpha_1(X_t,z)r_t$. These variables are centred by the definition
of $\Ih(z)$ and~\eqref{eq:scorezero}, respectively. They have finite
fourth moments because $\alpha_1(X,z)$ is bounded and $\E[r^4]<\infty$.
Since $p$ is fixed, the fourth power of each norm in $T_n$ is bounded
by a constant times the sum of the fourth powers of the entries,
using the Frobenius norm to bound the spectral norm. Thus
$\E[T_n^4]=O(n^{-2})$.

It remains to show that $\abs{D_n}\le C T_n^2$ on every sample.
To see which terms we need to bound, average the identity relating
$\hat r_t$ to $r_t$ and rearrange it to obtain
\[
  \frac1n\sum_{t=1}^n r_t
  =\left(\frac1n\sum_{t=1}^n\alpha_1(X_t,z)\right)^\T
    \big(\thh(z,n)-\ths(z)\big)+\frac1n\sum_{t=1}^n\hat r_t .
\]
Subtracting this from the expression for $\Ph(z,n)-\fs(z)$ above gives
\[
  D_n=
  \left(\EX[\alpha_1(X,z)]-\frac1n\sum_{t=1}^n\alpha_1(X_t,z)\right)^\T
  \big(\thh(z,n)-\ths(z)\big)-\frac1n\sum_{t=1}^n\hat r_t .
\]
The first term is a product of two estimation errors. The second is
the negative of the mean fitted residual, which can be nonzero when
the constraint is active.

The definition of $T_n$ already controls one factor in the first term. Indeed, multiplying each information matrix by $u(z)$ and using
$\alpha_1(x,z)^\T u(z)=1$ gives
\[
  \Ih(z)u(z)=\EX[\alpha_1(X,z)]
\]
and
\[
  \Ihat(z,n)u(z)=\frac1n\sum_{t=1}^n\alpha_1(X_t,z).
\]
The difference of the two regressor means therefore has norm at most
$\norm{\Ih(z)-\Ihat(z,n)}\norm{u(z)}\le T_n\norm{u(z)}$. It follows that
\[
  \abs{D_n}
  \le \norm{u(z)}T_n\norm{\thh(z,n)-\ths(z)}
     +\Big\lvert\frac1n\sum_{t=1}^n\hat r_t\Big\rvert .
\]
It thus suffices to bound the calibration error by a constant times
$T_n$ and the mean fitted residual in absolute value by a constant
times $T_n^2$. We obtain both bounds from the same optimality condition.

As in the proof of Lemma~\ref{lem:linear}, consider the segment from $\thh(z,n)$ to any $\theta\in\Theta$. Convexity of $\Theta$ makes the entire segment feasible. Since $\thh(z,n)$ minimizes the sample
loss in~\eqref{eq:thetahat}, the directional derivative at $\thh(z,n)$ towards $\theta$ is nonnegative. The gradient of the sample loss is $-\frac1n\sum_{t=1}^n\alpha_1(X_t,z)\hat r_t$ at the fit, since
$h(X_t,z,\thh(z,n))-Y_t=-\hat r_t$. Thus
\[
  \big(\theta-\thh(z,n)\big)^\T
  \frac1n\sum_{t=1}^n\alpha_1(X_t,z)\hat r_t\le0
  \qquad\text{for every }\theta\in\Theta .
\]
First take $\theta=\ths(z)$. Reversing the sign of the direction gives
\[
  0\le\big(\thh(z,n)-\ths(z)\big)^\T
       \frac1n\sum_{t=1}^n\alpha_1(X_t,z)\hat r_t .
\]
To relate this quantity to $T_n$, multiply the identity for $\hat r_t$
by $\alpha_1(X_t,z)$ and average over $t$. This gives
\[
  \frac1n\sum_{t=1}^n\alpha_1(X_t,z)\hat r_t
  =\frac1n\sum_{t=1}^n\alpha_1(X_t,z)r_t
    -\Ihat(z,n)\big(\thh(z,n)-\ths(z)\big).
\]
Taking the inner product with $\thh(z,n)-\ths(z)$ and moving the
quadratic term to the left yields
\[
\begin{aligned}
  &\underbrace{\big(\thh(z,n)-\ths(z)\big)^\T
    \frac1n\sum_{t=1}^n\alpha_1(X_t,z)\hat r_t}_{\ge0\ \text{by optimality}}
  +\underbrace{\big(\thh(z,n)-\ths(z)\big)^\T\Ihat(z,n)
    \big(\thh(z,n)-\ths(z)\big)}_{\ge0\ \text{since }\Ihat(z,n)\succeq0}\\
  &\qquad=\big(\thh(z,n)-\ths(z)\big)^\T
       \frac1n\sum_{t=1}^n\alpha_1(X_t,z)r_t
    \le \norm{\thh(z,n)-\ths(z)}T_n .
\end{aligned}
\]
The last inequality follows from Cauchy--Schwarz and the definition of
$T_n$. Since both terms on the left are nonnegative, the same upper
bound holds for each term separately.

\emph{Calibration error.}
The sample matrix $\Ihat(z,n)$ may be singular. To bound the calibration
error, we use $\Ih(z)\succeq\mu\sI_p$ from \ref{A3} and write
$\Ih(z)=\Ihat(z,n)+(\Ih(z)-\Ihat(z,n))$. The bound on the quadratic
term above gives
\[
\begin{aligned}
  \mu\norm{\thh(z,n)-\ths(z)}^2
  &\le \big(\thh(z,n)-\ths(z)\big)^\T\Ih(z)\big(\thh(z,n)-\ths(z)\big)\\
  &\le \norm{\thh(z,n)-\ths(z)}T_n
     +\norm{\Ih(z)-\Ihat(z,n)}\norm{\thh(z,n)-\ths(z)}^2\\
  &\le \norm{\thh(z,n)-\ths(z)}T_n
       \big(1+\norm{\thh(z,n)-\ths(z)}\big).
\end{aligned}
\]
Both parameters lie in the compact set $\Theta$, so their distance is at most $\operatorname{diam}(\Theta)$. Dividing by the distance when it is positive gives
\[
  \norm{\thh(z,n)-\ths(z)}
  \le \frac{1+\operatorname{diam}(\Theta)}{\mu}\,T_n .
\]

\emph{Mean fitted residual.}
We now use the interior margin in \ref{A3}. Moving the parameter by a multiple of $u(z)$ shifts every fitted output by the same amount.
This lets us isolate the mean fitted residual in the optimality condition. Since $u(z)\ne0$ and $\cB(\ths(z);r_\Theta)\subset\Theta$, both choices
\[
  \theta=\ths(z)\pm r_\Theta u(z)/\norm{u(z)}
\]
are feasible. Substituting each choice into the optimality condition and using $u(z)^\T\alpha_1(X_t,z)=1$ gives
\[
  \pm\frac{r_\Theta}{\norm{u(z)}}\,\frac1n\sum_{t=1}^n\hat r_t
  \le \big(\thh(z,n)-\ths(z)\big)^\T
      \frac1n\sum_{t=1}^n\alpha_1(X_t,z)\hat r_t
  \le \norm{\thh(z,n)-\ths(z)}T_n .
\]
The second inequality is the bound on the first nonnegative term above.
Since the two signs give the same upper bound, we obtain
\[
  \Big\lvert\frac1n\sum_{t=1}^n\hat r_t\Big\rvert
  \le\frac{\norm{u(z)}}{r_\Theta}\norm{\thh(z,n)-\ths(z)}T_n .
\]

Returning to the bound on $\abs{D_n}$ and applying the two estimates gives
\[
\begin{aligned}
  \abs{D_n}
  \le \norm{u(z)}T_n\norm{\thh(z,n)-\ths(z)}
       +\Big\lvert\frac1n\sum_{t=1}^n\hat r_t\Big\rvert
    \le \norm{u(z)}\big(1+r_\Theta^{-1}\big)
       \norm{\thh(z,n)-\ths(z)}T_n
   \le C T_n^2 ,
\end{aligned}
\]
where $C=\norm{u(z)}(1+r_\Theta^{-1})(1+\operatorname{diam}(\Theta))/\mu$
is independent of $n$ and the sample. The fourth-moment bound for $T_n$
therefore yields
\[
  \E[D_n^2]\le C^2\E[T_n^4]=O(n^{-2}),
  \qquad n\E[D_n^2]\longrightarrow0 .
\]

\emph{Variance limit.}
By the definition of $D_n$ and $\E[r_t]=0$, centering the estimator gives
\[
  \Ph(z,n)-\E[\Ph(z,n)]
  =\frac1n\sum_{t=1}^n r_t+\big(D_n-\E[D_n]\big).
\]
The $L^2$ norm of a centered random variable is its standard deviation.
Independence across observations gives
$\Var(\frac1n\sum_{t=1}^n r_t)=\E[r^2]/n$.
Applying the reverse triangle inequality in $L^2$ to the preceding
identity and multiplying by $\sqrt n$ gives
\[
  \left|\sqrt{n\Var(\Ph(z,n))}-\sqrt{\E[r^2]}\right|
  \le \sqrt{n\Var(D_n)}
  \le \sqrt{n\E[D_n^2]}\longrightarrow0.
\]
This step allows the residual mean and $D_n$ to be dependent.
Thus $n\Var(\Ph(z,n))\to\E[r^2]$. When $\Var(Y)>0$, dividing by
$n\Var(\bar Y(z,n))=\Var(Y)$ and using~\eqref{eq:cv} gives
\[
  \lim_{n\to\infty}
  \frac{\Var(\Ph(z,n))}{\Var(\bar Y(z,n))}
  =\frac{\E[r^2]}{\Var(Y)}
  =1-\frac{\Var_X(h(X,z,\ths(z)))}{\Var(Y)}
  =1-R^2(z).
  \qedhere
\]
\end{proof}

\section{Numerical checks of Proposition~\ref{prop:cv} and Lemma~\ref{lem:fl}}
\label{app:extra}
\label{sec:exp-checks}

\paragraph{Variance.} The share of profit variance explained by the calibrated twin in Case~5 rises with the order (Table~\ref{tab:r2}). At $z=0.24$ Proposition~\ref{prop:cv} predicts a limiting variance ratio of $1-R^2=0.16144$ between the twin-based function estimate and the sample mean. Two independent runs of 4,000 simulated samples of size 100 yield variance ratios of 0.15873 and 0.16439, respectively.

\begin{table}[ht]
\centering
\caption{Share of profit variance explained by the calibrated twin, Case~5.}
\label{tab:r2}\par\vspace{3pt}
\begin{tabular}{@{}lcccccc@{}}
\toprule
Order $z$ & 0.15 & 0.20 & 0.24 & 0.30 & 0.40 & 0.50\\
\midrule
$R^2(z)$ & 0.1310 & 0.6057 & 0.8386 & 0.9568 & 0.9945 & 0.9994\\
\bottomrule
\end{tabular}
\end{table}

\paragraph{Model error.} Table~\ref{tab:modelerror} gives the largest absolute error of each model over the trust region centered at 0.24, computed without sampling noise. For $z=0.24$ both linear models interpolate at $z$ and $z+\Delta$. Both quadratic models also use $z-\Delta$. The twin interpolates the calibrated prices and the twin-free method interpolates expected profits.

\begin{table}[ht]
\centering
\caption{Largest model error over the trust region centered at $z=0.24$, without sampling noise.}\label{tab:modelerror}\par\vspace{3pt}
\begin{tabular}{@{}lrrrr@{}}
\toprule
 & \multicolumn{2}{c}{Digital twin} & \multicolumn{2}{c}{Twin-free}\\
\cmidrule(lr){2-3}\cmidrule(lr){4-5}
Radius $\Delta$ & linear & quadratic & linear & quadratic\\
\midrule
0.16 & 0.367 & 0.12 & 0.870 & 0.0453\\
0.08 & 0.0851 & 0.00715 & 0.229 & 0.00642\\
0.04 & 0.0195 & 0.00069 & 0.0580 & 0.00082\\
0.02 & 0.00460 & 0.0000769 & 0.0145 & 0.000102\\
0.01 & 0.00111 & 0.00000912 & 0.00364 & 0.0000127\\
\bottomrule
\end{tabular}
\end{table}

The digital twin model with a linearly interpolated parameter has second-order error, as Lemma~\ref{lem:fl} states. Its maximum error is 30.58\% to 42.13\% of the error from linear interpolation of the outputs. Quadratic interpolation of the outputs has third-order error and is far more accurate than either linear model here in the absence of noise. Its error is smaller than that of the quadratic twin at $\Delta=0.16$ and $0.08$ and larger at the three smaller radii. In this case the digital twin is far from correct, the parameter changes quickly with the order, and the digital twin does not reduce bias much. Its benefit in Section~\ref{sec:exp-tr} comes from variance.

\section{Forgetting rules with a correct digital twin}\label{sec:exp-forgetting}

This appendix compares forgetting rules when the digital twin is correct and the system changes. Section~\ref{sec:exp-correct} summarizes the results.

\begin{figure}[ht]
\centering
\includegraphics[width=0.94\linewidth]{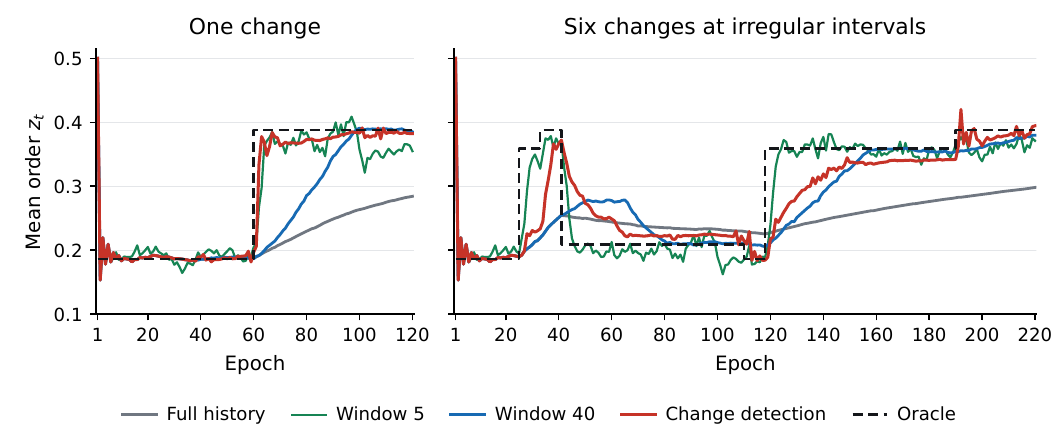}
\caption{Mean order of the sequential method over 30 replications under four forgetting rules, against the oracle order (dashed). Left: one change at epoch 60. Right: six changes at irregular intervals.}
\label{fig:forgetting}
\end{figure}

\begin{figure}[htbp]
\centering
\includegraphics[width=0.94\linewidth]{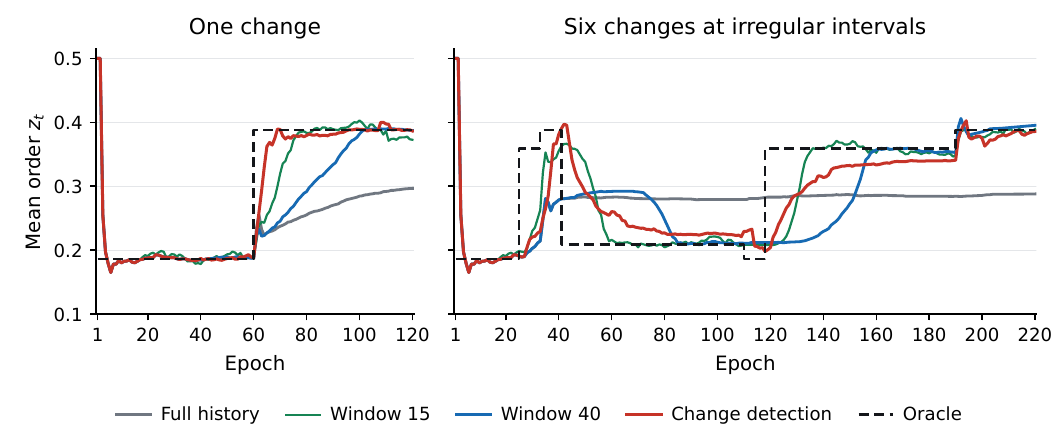}
\caption{Mean incumbent order for Algorithm~\ref{alg:tr} over 30 replications under four forgetting rules, against the oracle order (dashed). Left: one change at epoch 60. Right: six changes at irregular intervals.}
\label{fig:forgetting-tr}
\end{figure}

We run the sequential method, the response-map method, and a variant of Algorithm~\ref{alg:tr} with a correct twin on two schedules: one change of demand and prices at epoch 60 of 120, and six changes at irregular intervals over 220 epochs, some only 8 epochs apart. All three methods collect one observation per epoch. We exclude the first nine epochs from evaluation to reduce the effect of the starting order. Table~\ref{tab:forgetting} gives the profit gap of the recommended orders averaged from epoch 10 onward, and Figures~\ref{fig:forgetting} and~\ref{fig:forgetting-tr} show the orders for the sequential method and Algorithm~\ref{alg:tr}, respectively.

\begin{table}[ht]
\centering
\caption{Forgetting rules. Profit gap of recommended orders in percent averaged from epoch 10 through epoch 120 or 220, 30 replications, standard errors in parentheses. Bilevel (RM) uses the global kernel-weighted response map, and Bilevel (Alg.~\ref{alg:tr}) uses local linear interpolation within a trust region.}\label{tab:forgetting}\par\vspace{3pt}
\resizebox{\linewidth}{!}{%
\setlength{\tabcolsep}{3.5pt}
\begin{tabular}{@{}lcccccc@{}}
\toprule
& \multicolumn{3}{c}{One change} & \multicolumn{3}{c}{Irregular changes}\\
\cmidrule(lr){2-4}\cmidrule(lr){5-7}
Forgetting rule & Sequential & Bilevel (RM) & Bilevel (Alg.~\ref{alg:tr}) & Sequential & Bilevel (RM) & Bilevel (Alg.~\ref{alg:tr})\\
\midrule
Full history & 11.54 (0.49) & 8.37 (0.60) & 8.70 (0.43) & 8.40 (0.19) & 10.33 (0.23) & 10.54 (0.30)\\
Window of 5 epochs & 7.91 (0.29) & 7.88 (0.29) & 7.90 (0.28) & 7.88 (0.22) & 7.91 (0.21) & 8.22 (0.22)\\
Window of 15 epochs & 4.73 (0.22) & 4.50 (0.25) & 4.62 (0.23) & 5.55 (0.19) & 6.08 (0.17) & 6.93 (0.30)\\
Window of 40 epochs & 6.21 (0.33) & 4.98 (0.38) & 5.34 (0.29) & 5.65 (0.18) & 8.74 (0.21) & 8.20 (0.28)\\
Exponential, factor 0.7 & 4.54 (0.23) & 4.49 (0.23) & 4.59 (0.25) & 5.88 (0.19) & 5.91 (0.18) & 6.75 (0.26)\\
Exponential, factor 0.9 & 7.86 (0.41) & 7.25 (0.44) & 7.92 (0.45) & 6.70 (0.17) & 7.29 (0.16) & 8.51 (0.38)\\
Reset at a detected change & 3.34 (0.42) & 2.95 (0.29) & 2.89 (0.27) & 6.22 (0.30) & 6.42 (0.32) & 7.39 (0.48)\\
\bottomrule
\end{tabular}}
\end{table}

Without forgetting the sequential method loses 31.31\% in the ten epochs beginning at the single change and still 16.84\% afterwards. Among the fixed windows, the 15-epoch window gives the smallest mean gap for all three methods on both schedules. A reset triggered by a simple conformal change detector is best for an isolated change and not for changes in quick succession.  Under a single change, Algorithm~\ref{alg:tr} differs from the sequential method by less than half a percentage point for five of the seven rules and is better with the full history and the 40-epoch window (8.70\% against 11.54\%, and 5.34\% against 6.21\%). Under irregular changes it is worse with every rule, by 0.34 to 2.55 percentage points, possibly because the local interpolation model needs observations at distinct design orders before the incumbent can be updated.

\section{Experiment settings}\label{app:settings}

The change detector in Appendix~\ref{sec:exp-forgetting} is a simplified one written for this experiment. It is not the method of \citet{surer2025camp}. 

\begin{table}[ht]
\centering
\caption{Settings of the experiments in Section~\ref{sec:experiments} and Appendix~\ref{app:extra}.}
\label{tab:settings}\par\vspace{3pt}
\small
\begin{tabular}{@{}p{0.10\linewidth}p{0.75\linewidth}r@{}}
\toprule
Section & Methods and settings & Runs\\
\midrule
\ref{sec:exp-correct} & Sequential: weighted least squares with each record at its own order, order chosen to maximize empirical profit with smoothed sales. Response-map method:
  Gaussian kernel in the order with bandwidth 0.06, ridge 0.02 toward the pooled
  estimate, grid of 119 orders & 30\\[2pt]
\ref{sec:exp-forgetting} & Sequential method as in Section~\ref{sec:exp-correct} with
the stated forgetting rule. Change detection: a power-martingale-based detector on conformal p-values of the absolute digital twin residual and of demand, threshold 20, keeping the two latest observations after an alarm. & 30\\[2pt]
\ref{sec:exp-small} & Pooled trust-region variant: local-linear calibration in the order with bandwidth 0.08, initial radius 0.04 and smallest radius 0.004 (0.04 in Section~\ref{sec:exp-small-changing}), perturbation standard deviation 0.03, two initial sequential epochs, warm start from the sequential order, 17 candidate orders. Table~\ref{tab:sensitivity} uses the same seeds and settings, with the penalty or the perturbation changed as stated. & 50\\[2pt]
\ref{sec:exp-tr} & As described in the section. Candidate: maximizer of the model on 81 feasible orders in the trust region, including the incumbent. Smallest radius 0.004. Observations at a revisited order are reused & 30\\[2pt]
\ref{sec:exp-checks} & Population quantities by integration under Weibull demand (Appendix~\ref{app:nv}) & n/a\\
 & Variance ratio at $z=0.24$ with samples of size 100, per seed (two seeds) & 4,000\\
\bottomrule
\end{tabular}
\end{table}

\end{document}